\documentclass[10pt]{article}
\usepackage[a4paper,left=26mm,right=26mm,top=20mm,bottom=22mm]{geometry}
\usepackage{amsmath,amsthm,amssymb,mathtools,microtype,xcolor}
\ifdefined\pdfinfoomitdate\pdfinfoomitdate=1\fi
\ifdefined\pdftrailerid\pdftrailerid{independence-2026-12-22}\fi
\ifdefined\pdfglyphtounicode
  \pdfglyphtounicode{parenleftbig}{0028}
  \pdfglyphtounicode{parenrightbig}{0029}
  \pdfglyphtounicode{bracketleftbig}{005B}
  \pdfglyphtounicode{bracketrightbig}{005D}
  \pdfglyphtounicode{braceleftbig}{007B}
  \pdfglyphtounicode{bracerightbig}{007D}
  \pdfglyphtounicode{slashbig}{002F}
  \pdfglyphtounicode{backslashbig}{005C}
  \pdfglyphtounicode{angbracketleftbig}{27E8}
  \pdfglyphtounicode{angbracketrightbig}{27E9}
  \pdfglyphtounicode{floorleftbig}{230A}
  \pdfglyphtounicode{floorrightbig}{230B}
  \pdfglyphtounicode{ceilingleftbig}{2308}
  \pdfglyphtounicode{ceilingrightbig}{2309}
  \pdfglyphtounicode{parenleftBig}{0028}
  \pdfglyphtounicode{parenrightBig}{0029}
  \pdfglyphtounicode{bracketleftBig}{005B}
  \pdfglyphtounicode{bracketrightBig}{005D}
  \pdfglyphtounicode{braceleftBig}{007B}
  \pdfglyphtounicode{bracerightBig}{007D}
  \pdfglyphtounicode{slashBig}{002F}
  \pdfglyphtounicode{backslashBig}{005C}
  \pdfglyphtounicode{angbracketleftBig}{27E8}
  \pdfglyphtounicode{angbracketrightBig}{27E9}
  \pdfglyphtounicode{floorleftBig}{230A}
  \pdfglyphtounicode{floorrightBig}{230B}
  \pdfglyphtounicode{ceilingleftBig}{2308}
  \pdfglyphtounicode{ceilingrightBig}{2309}
  \pdfglyphtounicode{parenleftbigg}{0028}
  \pdfglyphtounicode{parenrightbigg}{0029}
  \pdfglyphtounicode{bracketleftbigg}{005B}
  \pdfglyphtounicode{bracketrightbigg}{005D}
  \pdfglyphtounicode{braceleftbigg}{007B}
  \pdfglyphtounicode{bracerightbigg}{007D}
  \pdfglyphtounicode{slashbigg}{002F}
  \pdfglyphtounicode{backslashbigg}{005C}
  \pdfglyphtounicode{angbracketleftbigg}{27E8}
  \pdfglyphtounicode{angbracketrightbigg}{27E9}
  \pdfglyphtounicode{floorleftbigg}{230A}
  \pdfglyphtounicode{floorrightbigg}{230B}
  \pdfglyphtounicode{ceilingleftbigg}{2308}
  \pdfglyphtounicode{ceilingrightbigg}{2309}
  \pdfglyphtounicode{parenleftBigg}{0028}
  \pdfglyphtounicode{parenrightBigg}{0029}
  \pdfglyphtounicode{bracketleftBigg}{005B}
  \pdfglyphtounicode{bracketrightBigg}{005D}
  \pdfglyphtounicode{braceleftBigg}{007B}
  \pdfglyphtounicode{bracerightBigg}{007D}
  \pdfglyphtounicode{slashBigg}{002F}
  \pdfglyphtounicode{backslashBigg}{005C}
  \pdfglyphtounicode{angbracketleftBigg}{27E8}
  \pdfglyphtounicode{angbracketrightBigg}{27E9}
  \pdfglyphtounicode{floorleftBigg}{230A}
  \pdfglyphtounicode{floorrightBigg}{230B}
  \pdfglyphtounicode{ceilingleftBigg}{2308}
  \pdfglyphtounicode{ceilingrightBigg}{2309}
  \pdfglyphtounicode{summationtext}{2211}
  \pdfglyphtounicode{productdisplay}{220F}
  \pdfglyphtounicode{summationdisplay}{2211}
  \pdfglyphtounicode{producttext}{220F}
\fi

\usepackage{hyperref}
\definecolor{sea}{HTML}{006A63}
\hypersetup{colorlinks=true,allcolors=sea,pdfauthor={Nikita Lebedev},
pdftitle={Independent sets in hypergraphs with forbidden intersections and degree bounds}}
\newtheorem{theorem}{Theorem}[section]
\newtheorem{lemma}[theorem]{Lemma}
\newtheorem{corollary}[theorem]{Corollary}
\newtheorem{proposition}[theorem]{Proposition}
\numberwithin{equation}{section}
\newcommand{\DD}{\mathcal D}
\newcommand{\cl}{\operatorname{cl}}
\newcommand{\rk}{\operatorname{rk}}
\newcommand{\om}{\setminus}
\newcommand{\spn}[1]{\overline{#1}}
\newcommand{\EE}{\mathbb E}
\newcommand{\PP}{\mathbb P}
\newcommand{\HH}{\mathcal H}
\newcommand{\GG}{\mathcal G}
\newcommand{\FF}{\mathcal F}

\newcommand{\ind}[1]{\mathbf 1_{\{#1\}}}
\newcommand{\eps}{\varepsilon}

\newcommand{\one}{\mathbf 1}
\newcommand{\tr}{\operatorname{tr}}
\newcommand{\op}{\mathrm{op}}
\newcommand{\hs}{\mathrm{F}}
\newcommand{\la}{\langle}
\newcommand{\ra}{\rangle}

\newcommand{\fD}{\mathcal D}

\newcommand{\EEo}{\mathbb E_0}

\title{Independent sets in hypergraphs with forbidden\\intersections and degree bounds}
\author{Nikita Lebedev}
\date{December 22, 2026}
\begin{document}
\maketitle
\setlength{\abovedisplayskip}{9pt plus 2pt minus 3pt}
\setlength{\belowdisplayskip}{9pt plus 2pt minus 3pt}

\begin{abstract}
If every edge of an $n$-vertex hypergraph has size $k$ and
no two edges meet in exactly $\ell$ vertices, how large an
independent set must it contain? We determine the exponent
of $n$ for every $1\le\ell<k$. For $k=6$ and $\ell=2$ the
sharp order is $n^{5/7}(\log n)^{2/7}$. For odd $\ell\ge3$
and $k=2\ell$ we disprove a conjecture of Bohman, Liu and
Mubayi by attaining order $n^{\ell/(2\ell-1)}$.

When the forbidden sizes form an interval, the exponent
is given by an optimization over binary subspaces, and
relaxing to polymatroids leaves the value unchanged.
For every interval of at least two sizes we determine the
order up to constants, including the logarithmic factor.
An entropy formula covers arbitrary lists, simultaneous
degree bounds and forbidden sunflower kernels. Without degree
bounds, every list containing two but not one gives a logarithmic
gain over the power bound. Two examples
on thirteen positions separate the three optima. One disproves
a conjecture of Kupavskii and Terekhov on the number of edges.

With only a maximum $j$-degree bound $D$, the sharp order
is $(y\log(\mathrm e y))^{1/(k-1)}$ for $y=n^{k-j}/D$,
$2\le j<k$ and $1\le D\le n^{k-j}$. We also show that
the normalized minimum $j$-degree threshold for partitioning
the vertices into $q$-cliques is $1-\Theta_k((\log q)/q^{k-1})$
as $q\to\infty$.
\end{abstract}

\section{Independent sets under intersection restrictions}\label{intro}

A set of vertices of a hypergraph is independent if it contains no
edge. Write $\alpha(H)$ for the largest size of such a set.
Let $n\ge1$, $E=[k]$, $k\ge2$, and let $L$ be a nonempty subset of
$\{1,\ldots,k-1\}$. Write $g_L(n,k)$ for the minimum of $\alpha(H)$
over $k$-uniform hypergraphs on $n$ vertices in which
$|e\cap f|\notin L$ for distinct edges $e,f$.
Bohman, Liu and Mubayi~\cite{blm} studied the case
$L=\{\ell\}$ and also noted the extension to lists. Their Problem~1.5 asks for the order
when $k>2\ell+1$. Even the first case, $k=6$ and $\ell=2$,
illustrates the gap. Their lower and upper bounds have powers
$2/3$ and $3/4$, respectively. We obtain
\[
           g_{\{2\}}(n,6)=\Theta\big(n^{5/7}(\log n)^{2/7}\big).
\]
The method gives all the powers in their problem. Some logarithmic
factors for single forbidden sizes remain open.

For $p\ge2$ let $g_{p,L}(n,k)$ denote the analogous minimum
when we forbid $p$ distinct edges whose pairwise intersections
are all the same set of a size in $L$. These are sunflowers with a
prescribed kernel size. For $L=\{\ell\}$, Bohman, Liu and
Mubayi~\cite[Section~1.4]{blm} write this minimum as
$g(n,k,\ell,p-1)$. Thus $g_{2,L}=g_L$. Write
\[
                    P=p-1,\qquad N=\lceil n/P\rceil .
\]
All orders below are uniform in $p$ as $N\to\infty$ for fixed $k$.
One may equivalently use $\lfloor n/p\rfloor$ in asymptotic
estimates, since this is between $N/4$ and $N$ for $n\ge p$.
We use the ceiling in degree constraints.

\subsection{One optimization for every interval}

The rank problem takes place on $k$ positions, regardless of $n$.
Give each position $i\in E$ a $d$-dimensional subspace $V_i$,
$d\ge1$, of a common finite-dimensional space over $\mathbb F_2$. The
constraint is that whenever $|S|\in L$, the sum of the spaces
at the positions of $S$ contains a further space $V_i$, $i\notin S$.
For $h(S)=\dim(\sum_{i\in S}V_i)/d$ put
\[
             \rho(h)=\min_{|S|\ge2}
                      \frac{h(S)-1}{|S|-1}.
\]
This is the least average gain per position after the first.
Write $\rho_2$ for the supremum of this quantity over all
such binary representations.

A polymatroid here is a nondecreasing submodular function
on subsets of $E$ with $h(\varnothing)=0$. We require
$h(\{i\})=1$ for all $i$ and
\begin{equation}\label{forbid}
 \text{for every } S\text{ with } |S|\in L,\quad
         h(S+i)=h(S) \text{ for some }i\notin S ,
\end{equation}
where $S+i=S\cup\{i\}$. Call such a function feasible.
Let $\rho_{\rm P}$ be the maximum of $\rho(h)$ over all
feasible polymatroids. Restricting instead to almost entropic
ones gives $\rho_{\rm E}$. An almost entropic function is a
limit of positive multiples of joint entropy functions of
finite random vectors. Both maxima exist by compactness. All coordinates are
bounded by $k$ and~\eqref{forbid} imposes finitely many
closed alternatives.
A linear functional chosen uniformly on the ambient binary
space gives joint entropy $\dim(\sum_{i\in S}V_i)$ in bits
by restriction. Thus $\rho_2\le\rho_{\rm E}\le\rho_{\rm P}$.

\begin{theorem}\label{principle}
For every $L$ and $n\ge1$ we have $g_{p,L}(n,k)\ge c_k N^{1-\rho_{\rm E}}$.
As $N\to\infty$ the minimum equals $N^{1-\rho_{\rm E}+o(1)}$.
If $L$ is an interval, including a singleton, then
\[
            \rho_2=\rho_{\rm E}=\rho_{\rm P},
\]
and the binary optimum is attained. For $L=[\ell,u]$
with $\ell\ge2$ and common value $\rho$, for all sufficiently large $N$,
\begin{equation}\label{orders}
 c_k N^{1-\rho}\le g_{p,L}(n,k)\le
         C_k N^{1-\rho}(\log N)^{\rho/(\ell-1)} .
\end{equation}
If $1\in L$ then $g_{p,L}(n,k)=\Theta_k(N)$.
\end{theorem}

The relaxation is a finite list of linear programs. Choose one
witness $i$ in~\eqref{forbid} for each $S$, and maximize $\rho$
subject to the resulting linear constraints, submodularity,
monotonicity and $h(A)\ge1+\rho(|A|-1)$ for $A\ne\varnothing$.
The theorem says that the best value for an interval can always
be realized over a single field, even though the relaxation
uses only monotonicity and submodularity as rank inequalities.

\begin{theorem}\label{values}
For $L=[\ell,u]$ with $\ell\ge2$ let
\[
              \rho_0=\frac{\ell-1}{\min(k-1,\ell+u)} .
\]
The common value is $\rho_0$ except for the following cases.
\[
\begin{array}{llc}
\hline
\text{Forbidden sizes}&\text{Edge size}&\rho\\ \hline
\{\ell\},\ \ell\text{ odd}& k\ge2\ell+4\text{ even}
                              &(\ell-1)/(2\ell-1)\\
\{\ell\},\ \ell\text{ odd}& k=2\ell+2
                              &\ell/(2\ell+1)\\
\{2r\}& k=4r+2 &(2r-1)(r+1)/(4r^2+3r)\\
\{\ell\},\ \ell\text{ even}& k=2\ell+3
                              &\ell/(2\ell+2)\\
{[2t-1,2t]},\ t\ge2& k=4t+2 &2t(t-1)/(4t^2-t-1)\\ \hline
\end{array}
\]
\end{theorem}

For example, forbidding intersection size two at $k=6$
gives $\rho=2/7$. Seven dimensions per position suffice
over a finite extension of $\mathbb F_2$. Six positions
together span dimension seventeen. The ratio for the full
set is $(17/7-1)/5=2/7$ and no subcollection gives a
smaller ratio. Thus the independence exponent is $5/7$.

For the single forbidden size three, the powers at
$k=6,\ldots,12$ are $3/5,2/3,4/7,2/3,3/5,2/3,3/5$.

\paragraph{The role of entropy.}
Kupavskii and Terekhov~\cite{kt} characterize the exponent of
the largest number of edges using the \emph{total} entropy of
a compatible profile. Independence requires a bound on
\emph{every} projection. We give a direct translation between
the entropy objective and finite arrays. The proof combines
this with random matchings and the homogeneous family method of
F\"uredi and Frankl--F\"uredi~\cite{fur,ff}. For intervals one can derive the lower bound
on independence using just the polymatroid constraints. The upper bound is witnessed by
explicit types of binary subspaces. On thirteen positions, allowing intersection sizes
$\{0,1,4\}$ separates binary spaces from entropy, while
$\{0,1,3\}$ separates entropy from polymatroids
(Section~\ref{noninterval}).

\subsection{Which logarithms are necessary?}

The same slope that determines the power of $N$ also gives
the logarithm for every interval with at least two sizes.

\begin{theorem}\label{intervals}
If $2\le\ell<u<k$, the upper bound in~\eqref{orders} is sharp as $N\to\infty$,
\[
         g_{p,[\ell,u]}(n,k)=
         \Theta_k\big(N^{1-\rho}(\log N)^{\rho/(\ell-1)}\big).
\]
\end{theorem}

For example, forbidding both three and four gives order
$N^{5/7}(\log N)^{1/7}$ for $k\ge8$ except at $k=10$,
where the order is $N^{9/13}(\log N)^{2/13}$.
For a single forbidden size the logarithm can disappear.
At $k=2\ell$ it occurs precisely for even $\ell$.

\begin{theorem}\label{singlelog}
Let $L=\{\ell\}$, $2\le\ell<k$. Put $B=\rho/(\ell-1)$.
For $a,b$ as in Table~\ref{logtable}, as $N\to\infty$,
\[
 N^{1-\rho}(\log N)^a\ll_k g_{p,L}(n,k)
                  \ll_k N^{1-\rho}(\log N)^b .
\]
\end{theorem}

\begin{table}[ht]
\centering
\caption{Logarithmic exponents for one forbidden intersection.
Use the first applicable row. Equal entries give the order
up to constants.}\label{logtable}
\smallskip
\renewcommand{\arraystretch}{1.19}
\begin{tabular*}{.96\linewidth}{@{\extracolsep{\fill}}llcc@{}}
\hline
Forbidden size & Edge size & $a$ & $b$\\ \hline
$\ell=2$ & $k=7$ or $9$ & $1/(k-1)$ & $B$\\
$\ell=2$ & all other $k$ & $B$ & $B$\\
$\ell\ge3$ & $k<2\ell$ & $B$ & $B$\\
even $\ell$ & $k=2\ell$ or $2\ell+2$ & $B$ & $B$\\
odd $\ell$ & even $k\ge2\ell$ except $2\ell+2$ & $0$ & $0$\\
odd $\ell$ & $k=2\ell+2$ & $1/(k-1)$ & $B$\\
even $\ell$ & $k=2\ell+3$ & $1/(k-1)$ & $B$\\
all & remaining cases & $0$ & $B$\\\hline
\end{tabular*}
\end{table}

At $k=2\ell$ and odd $\ell\ge3$, the order is therefore
$N^{\ell/(2\ell-1)}$. For two petals this disproves
\cite[Conjecture~1.3]{blm}, which predicts a gain by a
factor tending to infinity. We use the numbering of the arXiv
version. For $k=2\ell+1$ and $\ell\ge3$, even the existence of
such a gain remains open here.

The bounds also give Ramsey numbers. For instance the smallest
order forcing a six-uniform sunflower of $p$ petals with kernel
size two or an independent $t$-set is
$\Theta(p\,t^{7/5}/(\log t)^{2/5})$ as $t\to\infty$, uniformly
in $p\ge2$. Substitute constant multiples
of this order above and use monotonicity under restriction.

\subsection{Degrees and forbidden intersections}
The same formula handles upper bounds on every degree
at once. For $1\le j<k$ write $\Delta_j$ for the maximum
number of edges containing a specified $j$-set. We allow
$L=\varnothing$ in the next statement.

\begin{theorem}\label{mixed}
Let $0\le\gamma_j\le k-j$ be nonincreasing in $j$ and $n\ge1$.
Forbid the $p$-petal sunflowers defined above and impose
$\Delta_j\le P^{k-j}N^{\gamma_j}$ for all $j$, where
$P=p-1$ and $N=\lceil n/P\rceil$.
Let $\rho$ be the maximum of $\rho(h)$ over the feasible
almost entropic profiles subject also to
\[
              h(E)-h(S)\le\gamma_{|S|}
                         \qquad(\varnothing\ne S\subsetneq E).
\]
Then the minimum independence number is at least $c_k N^{1-\rho}$
and equals $N^{1-\rho+o(1)}$ as $N\to\infty$, uniformly in $p\ge2$
and these degree exponents for fixed $k$.
For $L=\varnothing$ we have
$1-\rho=\max_{1\le j<k}(k-j-\gamma_j)/(k-1)$.
\end{theorem}

At $p=2$ the caps are $n^{\gamma_j}$. Taking $\gamma_j=k-j$
removes them all. The empty-list formula follows since
$h(E)\le\min_j(j+\gamma_j)$, with equality and optimal
slope for $h(S)=\min\{|S|,\min_j(j+\gamma_j)\}$.
For integer truncation levels this is the rank of a Vandermonde
configuration. Interpolation between consecutive levels is
almost entropic by taking independent copies in rational ratios
and passing to a limit.

\paragraph{A formula using only finite arrays.}
Write $s\ge2$ for the alphabet size and take a nonempty
array $\DD\subseteq [s]^k$. For $J\subseteq E$ let $d_J$
be the largest number of rows with prescribed entries on $J$.
A set $J$ determines position $i$ if any two rows agreeing on
$J$ agree at $i$. For every $|J|\in L$ require that $J$ determine
some position outside it.

\begin{proposition}\label{finite}
The optimum $\rho$ of Theorem~\ref{mixed} is
\begin{equation}\label{arrayformula}
     \sup_{s,m,\DD}\ \log_s\left(\frac{|\DD|}{s m^{k-2}}\right),
  \qquad
  d_J\le\min\{m^{k-|J|},s^{\gamma_{|J|}}\}
        \quad(\varnothing\ne J\subsetneq E),
\end{equation}
where $m\ge1$ is an integer. When the degree bounds are
unrestricted and $L$ is a nonempty interval, the supremum
is attained.
\end{proposition}
The arrays need not have uniform fibres. In particular,
one can certify a lower bound on $\rho$ by exhibiting a
single finite array.

\paragraph{A smallest optimal array for $k=6$ and $L=\{2\}$.}
Take $\gamma_j=6-j$, so only the bounds involving $m$ in
\eqref{arrayformula} matter. The optimum $2/7$ is attained with
$s=128$, $m=4$ and $|\DD|=2^{17}$. All three parameters are
as small as possible among arrays attaining this score.

Combine two polynomial evaluation codes with a repetition code.
Choose distinct $a_1,\ldots,a_6\in\mathbb F_{16}$ and distinct
$b_4,b_5,b_6\in\mathbb F_8$. The alphabet is
$\mathbb F_{16}\times\mathbb F_8$. For polynomials $f,g$ of
degree at most one over the respective fields, including constants,
and $x\in\mathbb F_8$, take the row whose $i$th entry is
\[
   (f(a_i),x)\quad (i\le3),\qquad
   (f(a_i),g(b_i))\quad (i\ge4).
\]
The $16^2\cdot 8^3$ rows are distinct. Any two entries determine
$f$. If one lies on the left, the pair determines all three left
entries. Otherwise the pair determines the third right entry.
Fixing one entry leaves $16\cdot8^2$ possibilities. For two
or three entries there are at most $8^2$, for four at most
eight and for five just one. Thus the fibre bounds hold and
the score is $\log_{128}4=2/7$.

Conversely this score forces $|\DD|^7=s^9m^{28}$, so every
prime exponent in $s$ is divisible by seven. Hence $s\ge128$.
Counting by one coordinate gives $|\DD|\le sm^5$ and therefore
$s^9m^{28}\le s^7m^{35}$. Thus $m^7\ge s^2$, giving $m\ge4$
and $|\DD|\ge2^{17}$. This minimality argument uses only the
score, integrality and the singleton fibre bound.

There is also a single optimization domain for \emph{all}
degree schedules. Over feasible almost entropic profiles
without the deficit restrictions one has
\begin{equation}\label{envelope}
 \rho(\gamma)=\max_h\min\left\{\rho(h),\
     \min_{\varnothing\ne J\subsetneq E}
              \frac{h(J)-1+\gamma_{|J|}}{k-1}\right\}.
\end{equation}
Consequently
$|\rho(\gamma)-\rho(\gamma')|\le
\|\gamma-\gamma'\|_\infty/(k-1)$.
The constant is best possible already for $L=\varnothing$
and $\gamma_j=\min\{t,k-j\}$, where
$\rho=t/(k-1)$ for $0\le t\le k-1$.

\paragraph{When pairs have slack.}
Even for a list with gaps, the equality cases of the optimization
can force a logarithmic factor. For example, if $2\in L$ and
$1\notin L$, then
\[
       g_{p,L}(n,k)\gg_k
          N^{1-\rho_{\rm E}}(\log N)^{1/(k-1)} .
\]
Indeed, every pair must determine another position, so no
pair can attain the minimum slope at a positive optimum.
Theorem~\ref{gain} gives the general criterion, including
simultaneous degree bounds. It requires strictness at every
maximizer of the prescribed total rank.

\subsection{An exact transition under a degree bound}

A bound on a degree and a forbidden intersection can have a
stronger effect together than either has separately. For example,
the minimum independence number for six-sets with no intersection
of size two has exponent $5/7$. A maximum pair degree of
$\sqrt n$ on its own gives $7/10$. Together they give order
$n^{3/4}(\log n)^{1/5}$. Even a bound of $\sqrt n$ on the
triple degree gives the same order in the presence of the
intersection restriction.

\begin{theorem}\label{joint}
Let $k=4r+2$, $b=2r+1$, and take either
\[
\begin{array}{ll}
 {\rm (I)} & (L,\ell,j)=(\{2r\},2r,r+1),\quad r\ge1,\\
 {\rm (II)} & (L,\ell,j)=([2r-1,2r],2r-1,r),\quad r\ge2.
\end{array}
\]
Put $d=k-1-b/j$ and $\rho=(\ell-1)/d$, the unrestricted
slope of Theorem~\ref{values}. In the definition of $g_{p,L}$
require also $\Delta_i\le P^{k-i}D$ for $b\le i<k$.
As $N\to\infty$, uniformly over real $D\ge1$, the minimum has order
\begin{equation}\label{transition}
 \max\left\{N^{1-\rho}(\log N)^{1/d},\,
       \left(\frac{N^{k-\ell}\log N}{D^{1/j}}\right)^{1/(k-1)}\right\}.
\end{equation}
The order is unchanged if these degree bounds start at $\ell$
instead of $b$.
\end{theorem}

At $p=2$ the two hypotheses reduce to $\Delta_b\le D$ and
$\Delta_\ell\le D$, respectively. The two terms in
\eqref{transition} agree at
$D=(N/(\log N)^{1/(\ell-1)})^{b\rho}$.

\subsection{From one independent set to a partition}
When only degrees are restricted there is a single logarithmic
scale. Here and in the partition problem we write $r$ for
the edge size.

\begin{theorem}\label{main}
Fix $2\le\ell<r$. Uniformly for $n\ge r$ and $1\le D\le n^{r-\ell}$,
with $y=n^{r-\ell}/D$,
\[
 \min_{\substack{|V(H)|=n,\ H\ \text{$r$-uniform}\\
                   \Delta_\ell(H)\le D}}\alpha(H)
       =\Theta_r\!\left((y\log(\mathrm e y))^{1/(r-1)}\right).
\]
\end{theorem}

Write $D=d n^{r-\ell-1}$, so $y=n/d$. For $d\ge1$ the
codegree construction of Kostochka, Mubayi and Verstra\"ete
\cite{kmv,lz} gives the upper bound for each $\ell$, since
$\Delta_{r-1}\le d$ implies $\Delta_\ell\le D$. The main point
here is the lower bound for $2\le\ell\le r-2$. Whenever the
cap allows an edge, it answers both parts of the
problem attributed to Lo and Zhao by R\"odl, Sales and
Zhao~\cite[Problem~1.3]{rsz}. The corresponding question for
degree Tur\'an densities appears in~\cite[Section~3]{lz}.
For $d=o(n)$ the gain over $(n/d)^{1/(r-1)}$ is of order
$(\log(\mathrm e n/d))^{1/(r-1)}$. For $0\le D<1$ only
the empty hypergraph is possible. The restriction $\ell\ge2$
is necessary. A disjoint union of $m$ complete $r$-graphs
of order $s\ge r$ has $\alpha=m(r-1)$ and maximum degree
$\binom{s-1}{r-1}$. As $m\to\infty$ the logarithmic gain
fails.

The following version needs only a power saving at the pair
level relative to a bound on the average degree. In this
statement $|H|$ counts edges.
\begin{theorem}\label{power}
Fix $r\ge3$ and $\eps>0$. Let $d$ be sufficiently large.
If an $n$-vertex $r$-graph $H$ with $n\ge1$ satisfies
\[
       r|H|/n\le d,\qquad
       \Delta_2(H)\le d^{(r-2)/(r-1)-\eps},
\]
then
\[
       \alpha(H)\ge c_{r,\eps}\,
                  n(\log d/d)^{1/(r-1)} .
\]
\end{theorem}

Ajtai, Koml\'os, Pintz, Spencer and Szemer\'edi~\cite{akpss}
proved the logarithmic gain for uncrowded hypergraphs.
Duke, Lefmann and R\"odl~\cite{dlr} extended it to linear
hypergraphs. For partial Steiner systems see~\cite{rs,rsz}.
For the sharp codegree bounds see~\cite{kmv} and
Lo and Zhao~\cite[Section~2]{lz}.
For growing caps Tian and Liu~\cite{tl} gave a random construction
and lower bounds in a restricted range. In the setting of Theorem~\ref{main}, Bohman, Liu and
Mubayi~\cite[Theorem~1.6]{blm} obtained the logarithmic factor
for $D<n^{(\ell-1)/(r-2)-\delta}$ with fixed $\delta>0$.
R\"odl, Sales and Zhao~\cite[Theorems~1.4 and~1.5]{rsz}
proved the lower bound with $\log\log y$ for $\ell=r-2$
and with $\log y$ subject to restrictions on higher degrees.

Cooper and Mubayi~\cite[Theorem~5]{cm} give a coloring bound
which implies the conclusion of Theorem~\ref{power} under
$\Delta_j\le d^{(r-j)/(r-1)-\eps}$ for every $2\le j<r$.
Indeed, for nonempty $H$ discard the vertices of degree above
$2d$, leaving at least half the vertices. Add a disjoint star
with $\lceil2d\rceil$ edges meeting only at the centre to fix
the maximum degree. Take $f=\lceil2d\rceil^\eps$ in their
theorem and use a largest color class on the retained vertices.
For $r=3$ this already gives the pair case. For $r\ge4$ we
impose no additional bounds on higher degrees.
Proposition~\ref{grid} illustrates the role of pairs even
when $\Delta_{r-1}\le1$. For counting
independent sets under a triangle restriction see also Basu
et al.~\cite[Theorem~1.1]{basu}.

The method also allows us to partition the ground set into
independent sets of equal size. Each part may be subject to
a different family of forbidden edges.

\begin{theorem}\label{balanced}
For every $r\ge3$ there are constants $c_r,C_r>0$ such
that the following holds for every $2\le\ell<r$ and all
sufficiently large $q$. Let $n=kq$, with $k\ge1$.
Partition the positions into $k$ specified sets $P_i$ of
$q$ positions. Fix $D\ge0$. Let $H_1,\ldots,H_k$ be $r$-graphs on the
same $n$ vertices with $\Delta_\ell(H_i)\le D$. If
\[
                     d=Dq^{r-1}/n^{r-\ell}\le c_r\log q ,
\]
at least $n!\exp(-C_r n d)$ permutations place an independent
set of $H_i$ in $P_i$ for every $i$. Conversely, for every
$1\le D\le n^{r-\ell}$ and $q\ge2r$, there are identical
families satisfying the same degree bound for which at most
$n!\exp(-c_r n d)$ permutations work.
\end{theorem}

For a common forbidden family, such a partition is an equitable
weak $k$-coloring. Wu and Peng~\cite[Theorem~1]{wp} give
deterministic algorithms under bounds on maximum vertex degree.
Their logarithmic improvement assumes in addition
$\Delta_2\le k^{1/(8000r)}$. They also treat lists and
correspondence constraints~\cite[Theorem~1]{wpl}. Here the
degree hypothesis applies to each family separately and we
count the admissible permutations.

In the complements this gives a perfect tiling by $q$-cliques,
the $i$th clique in the $i$th host. All edges of a clique must
belong to its prescribed host. A minimum $\ell$-degree of
\[
     \left(1-c_r\frac{\log q}{q^{r-1}}\right)
                  \binom{n-\ell}{r-\ell}
\]
in every host suffices for all sufficiently large $q$ and all
multiples $n$ of $q$.
By Lo and Zhao~\cite{lz}, even one $q$-clique can require this
order of deficit for large $n$ depending on $q$.
Corollary~\ref{factororder} gives the asymptotic threshold
for a common host, up to constants in the deficit. For the
codegree question of Lo and Markstr\"om~\cite[Question~1.7]{lm}
and the bound of Delcourt et al.~\cite[Theorem~1.7]{dhlp},
see the discussion there.

\subsection{Guide to the proofs}\label{guide}

The arguments for the exponent and for the logarithm have
different starting points. The first uses the structure of
intersections. The second is a selection argument that also
works when all intersection sizes are allowed.

\begin{center}
\renewcommand{\arraystretch}{1.12}
\begin{tabular*}{.97\linewidth}{@{}l@{\extracolsep{\fill}}lr@{}}
\hline
Question & Main step & Start\\ \hline
General exponent & \hyperref[cone]{Arrays and entropy} & p.~\pageref{cone}\\
Interval formula & \hyperref[witnesses]{Binary constructions and upper bounds} & p.~\pageref{witnesses}\\
When the logarithm disappears & \hyperref[tower]{A packing of pairs} & p.~\pageref{tower}\\
Gaps between the optima & \hyperref[noninterval]{Thirteen positions and finite planes} & p.~\pageref{noninterval}\\
Bounds from degrees alone & \hyperref[reduction]{Selection under a pair degree bound} & p.~\pageref{reduction}\\
Sharp logarithmic factors & \hyperref[pricing]{Equality cases and tight sets} & p.~\pageref{pricing}\\
Clique factors & \hyperref[marginals]{Prescribed marginals and equal parts} & p.~\pageref{marginals}\\
\hline
\end{tabular*}
\end{center}

Sections~\ref{extract}--\ref{upper} prove the exponent formula
in both directions. To pass from one array to a rank profile we
pack translated copies with disjoint pair projections. To go
back we take typical rows, enforce dependencies and thin all
fibres at once. We place the rows on polynomial graphs to
produce a hypergraph with small independence number.
Sections~\ref{witnesses}--\ref{matproof} compute the value for
intervals. Two exceptional ranks lead to questions about
missing sizes of matroid flats.

Sections~\ref{reduction}--\ref{degree} can be read independently.
Sections~\ref{pricing}--\ref{geometry} combine the selection
theorem with the rank bounds. The key is to identify sets
attaining equality and control how often they occur together.
This proves Theorems~\ref{intervals}, \ref{singlelog} and~\ref{joint}.
The partition results in Sections~\ref{marginals}--\ref{cooperative}
can be read directly after the selection argument.

\section{From a hypergraph to a rank bound}\label{extract}

For a profile $h$ define $\overline A=\{i:h(A+i)=h(A)\}$.
This is a closure operator by submodularity, with
$h(\overline A)=h(A)$. Intersections of closed sets are
closed. Feasibility forbids closed sets of sizes in $L$.
The agreement set of two rows of an array consists of
positions where their entries agree.

We use a standard reduction from the $\Delta$-system method
in the form developed by F\"uredi~\cite{fur} and Frankl and
F\"uredi~\cite{ff}. See also~\cite{kup}. We include the version
needed later for arrays.

\begin{lemma}\label{reducehom}
Every $k$-graph $G$ has a $k$-partite subfamily $F$ with
$|F|\ge c_k |G|$ and the following property. For any $e\in F$
and any intersection $J$ of agreement sets of rows of $F$,
some $f\in F$ meets $e$ in precisely the parts in $J$.
Here a row records one vertex in each part.
\end{lemma}
\begin{proof}
Keep the rainbow edges of a random $k$-coloring, retaining
a fraction at least $k!/k^k$ for some coloring.
Let $\mathcal M$ list the possible agreement patterns of
distinct edges, initially all proper subsets of $[k]$.
Write $f_P$ for the part of an edge $f$ in the classes indexed
by $P$. As long as there are $P\in\mathcal M$ and possibly equal edges $e,f$
such that every edge containing $f_P$ meets $e$ outside $f_P$,
fix this witness $e$ and remove all edges containing $f_P$.
Assign each removed edge to a class $(P,i)$ by choosing a
part $i$ where it shares an additional vertex with $e$. Since a row has only one entry at each position
of $P$, we have $i\notin P$.

In each class $(P,i)$ the pattern $P$ is now impossible.
Edges from one removal agree in part $i$ and edges from
different removals cannot agree on all of $P$. Keep the
largest family among the classes and the remainder. If it is
a class, delete $P$ from $\mathcal M$ and repeat. At most
$2^k$ rounds are needed, each costing a factor at most $1+k2^k$.

In the final remainder, given $e,f$ and $P\in\mathcal M$, we
can find a row through $f_P$ meeting $e$ only within $f_P$.
Its agreement set with $e$ is the agreement set of $f,e$
intersected with $P$. Begin with $f=e$ and iterate to obtain
the assertion, including $[k]$ itself.
\end{proof}

\subsection{Passing between arrays and entropy}\label{cone}

We prove Proposition~\ref{finite} and~\eqref{envelope} together.
Put $R_z=1+(k-1)z$. We give a direct counting argument.
The two steps play the roles of convolution and truncation
in the entropy cone~\cite{matus,matuscs} and of approximation
with exact dependencies~\cite[Theorem~6.4]{kt}.

\paragraph{From an array to a profile.}
A diagonal array, with every column identical, gives zero
both in~\eqref{arrayformula} and as a slope. Suppose an array
has positive score $z$ in~\eqref{arrayformula}. We may take
$m\le s$, by reducing a larger $m$ to $s$ and using the resulting
score. Since $|\DD|\le sm^{k-1}$ we have $s^z\le m$ and $z\le1$.
If $1\in L$, one coordinate determines another, giving
$|\DD|\le sm^{k-2}$, a contradiction.
Also $|\DD|\le s^{1+\gamma_1}$ gives $(k-1)z\le\gamma_1$.
Products of the array, with entries and alphabets read
coordinatewise, preserve its score, dependencies and bounds.
We can thus let $s$ tend to infinity.

Put $Y=\lceil m^{1/z}\rceil\ge s$. On $Y$ letters we will
place pieces of copies of $\DD$ such that distinct copies
have no pair of entries in common at the same two positions.
The available space follows from
\[
       s^2m^{k-1}/|\DD|=s^{1-z}m\le Y.
\]
Identify the letters with residues modulo $Y$. For each copy
translate the columns independently by uniform residues, then
discard a row if it repeats a pair of earlier entries or uses
a symbol already present at least $m^{k-1}$ times in its column.
After $b$ copies the expected discarded fraction in the next
copy is at most
\[
       \binom{k}{2} b s^2/Y^2
          +k b|\DD|/(Ym^{k-1}).
\]
Both terms together are at most $1/2$ for
$b<c_k Ym^{k-1}/|\DD|$ with $c_k$ sufficiently small.
Choose translations retaining at least half the rows each time,
for exactly $\lceil c_k Ym^{k-1}/|\DD|\rceil$ copies.

The resulting array has $\Omega_k(Ym^{k-1})$ rows and single
column fibres at most $2m^{k-1}$. Every fibre on two or more
positions lies in one copy, so retains both original bounds.
All required dependencies persist since the determined
position can be fixed independently of the copy.
In base $Y$ the entropy $h$ of a uniform row has
$h(E)=R_z+o(1)$, since $\log_Y m=z+o(1)$. Conditioning on
any nonempty proper $J$ gives
\[
       h(E)-h(J)\le
          \min\{(k-|J|)z,\gamma_{|J|}\}+o(1).
\]
A subsequential limit has unit singletons, slope $z$ and the
required deficits. The same determined positions work in every
power. Taking another limit along a maximizing sequence gives
the conclusion at the supremum, since the dependencies are a
finite list of closed alternatives.

\paragraph{From a profile to an array.}
Conversely take an almost entropic profile $h$ satisfying
the conditions in~\eqref{envelope} for $z\ge0$, and write
$H=h(E)\ge R_z$. For arbitrarily large $s$ we construct an
array with the required dependencies and
\begin{equation}\label{densearray}
     |\DD|\ge s^{R_z-o(1)},\qquad
     d_J\le s^{\min\{(k-|J|)z,\gamma_{|J|}\}}
                 \quad(\varnothing\ne J\subsetneq E).
\end{equation}
Then $m=\lceil s^z\rceil$ gives score at least $z-o(1)$.

First obtain $s^{H-o(1)}$ or more rows for which, for every
$I\subseteq J$, fixing the entries on $I$ leaves at most
$s^{h(J)-h(I)+o(1)}$ extensions on $J$. Indeed approximate
$h$ by a positive multiple $a$ of a joint entropy profile
in nats, and take $r$ independent copies of that random vector.
By the weak law applied simultaneously to the finitely many
marginal information contents, we can keep a set of probability
at least $1/2$ on which every observed $J$-value has marginal
probability $\exp(-(r/a)(h(J)+o(1)))$ in the original product
law. Take the approximation error tending to zero and $r$
sufficiently large at each step. We may use
$s=\lceil\exp((r/a)(1+o(1)))\rceil$ letters, by the singleton
estimates. The full-set estimate gives the row count. Each observed
$J$-value extending an $I$-value uses a disjoint portion of
its marginal probability, giving the extension bounds.

For each $|I|\in L$, fix $i\notin I$ with $h(I+i)=h(I)$.
Within each $I$-fibre retain only the most frequent entry
at $i$. This costs a factor $s^{o(1)}$ each time.
Now take a maximal subarray obeying the fibre bounds
in~\eqref{densearray}. The following observation shows that
this last step costs at most $O_k(s^{H-R_z+o(1)})$, as desired.
Indeed $H-h(J)$ exceeds either prescribed exponent by at
most $H-R_z$, by the slope and~\eqref{envelope}.

\paragraph{Thinning all fibres at once.}
Suppose the required bounds are $b_J\ge1$ and the current
bounds are $Qb_J$ with $Q\ge1$. Include $J=E$ with $b_E=1$.
Each discarded row agrees on some nonempty $J$ with at least
$\lfloor b_J\rfloor$ retained rows, by maximality. The same
holds for a retained row using $E$. Charge one unit equally to
these rows. For each $J$ a retained row receives at most $2Q$,
giving loss at most $2^{k+1}Q$ in total.

The feasible profiles in Theorem~\ref{mixed} satisfy the
inequalities of~\eqref{envelope} at their slope. The two
constructions therefore prove both formulas, including
attainment with total value $R_\rho$. For intervals without
extra caps the binary witnesses of Section~\ref{witnesses}
give exact arrays by restricting linear forms, with $s=2^d$,
$m=2^{d\rho}$ and $s^{R_\rho}$ rows after clearing denominators.
For $1\in L$ use the diagonal array with $m=1$.

\paragraph{A capped hypergraph.}
Use the notation of Theorem~\ref{mixed}. Add to $L$ every
size at least $j$ and less than $k$ whenever $\gamma_j=0$,
calling the resulting list $L'$. This preserves the profile
problem, since those $j$ positions determine everything.
It also preserves the hypergraph problem at $p=2$.
Write $t=\min(L'\cup\{k\})$.

For $N\ge2$ let $F$ be an $N$-vertex $k$-graph avoiding $L$ in pairwise
intersections. Suppose for an integer $1\le m\le N$ that
$\Delta_j(F)\le B_j=\min(m^{k-j},N^{\gamma_j})$.
We claim
\begin{equation}\label{family}
             |F|\le C_k N^{1+\rho}m^{k-2}.
\end{equation}
Indeed $F$ avoids $L'$ as well. If $F\ne\varnothing$,
pass by Lemma~\ref{reducehom} to a transversal array $\DD$
of at least $c_k|F|$ distinct rows.
The closure of $J$ in this array is the intersection of all
agreement sets containing $J$. If $|J|\in L'$, it strictly
contains $J$, since otherwise Lemma~\ref{reducehom} realizes
a forbidden intersection. The degree bounds give the fibre
bounds with $s=N$. Thus~\eqref{arrayformula} gives~\eqref{family}.

\paragraph{Sampling.}
Let $H$ satisfy Theorem~\ref{mixed}. Assume $N\ge2k$,
since otherwise one independent vertex suffices.
We use the hitting sets of Janzer, Jin, Sudakov and Wu
\cite[proof of Lemma~2.1]{jjsw}, controlling degrees as well.
For each $T$ of size in $L$, a maximal collection of
edges through $T$ with disjoint remainders gives a set
$Z_T$ of at most $kP$ outside vertices meeting each remainder.
Take a maximal $G\subseteq H$ with $\Delta_j(G)\le(Pm)^{k-j}$
at all levels $1\le j\le k$. Sample vertices independently at
rate $1/(D_0P)$ for a sufficiently large constant $D_0=D_0(k)$.
Retain a sampled edge $e$ of $G$ only if the sample has size
at most $N$, misses $Z_T\om e$ for every $T\subseteq e$
of size in $L$, and satisfies
\[
         \sum_{\substack{f\ne e\text{ sampled in }G\\
                          f\cap e\ne\varnothing}}
                          1/\lfloor B_{|f\cap e|}\rfloor<1 .
\]
Conditional on sampling $e$, the first two tests fail with
probability at most $(2+2^kk)/D_0$. For fixed intersection
of size $j$ there are at most $P^{k-j}B_j$ possible edges,
each needing $k-j$ additional sampled points. Thus the
conditional expectation of the sum is at most $2^{k+1}/D_0$,
since $\lfloor B_j\rfloor\ge B_j/2$.
The survivors avoid $L$ by the hitting sets. A $j$-set in
a survivor $e$ has degree at most $\lfloor B_j\rfloor$, since
each other edge through it contributes at least
$1/\lfloor B_j\rfloor$ by monotonicity of the caps.
Add isolated vertices to the survivors to reach order $N$. Thus
some outcome retains at least $c_kP^{-k}|G|$ edges and
satisfies~\eqref{family}.

Every edge of $H$ contains a set saturating its integer
cap in $G$, by maximality and the cap at $k$.
Sample anew at rate $w=1/(Pm)$ and delete one point of
each sampled saturated set. The expected cost is at most
$2^k|G|w^k$ since $w^{|S|}=w^k\deg_G(S)$ for each such
set. By~\eqref{family}, taking $m=\lceil AN^\rho\rceil$
for a sufficiently large $A=A(k)$ leaves at least $nw/2$
points in expectation when $m\le N$. Here $n>P(N-1)$
and $m\le 2AN^\rho$. When $m>N$, one independent vertex
suffices since $N^{1-\rho}<A$.

\section{From ranks to a construction}\label{upper}

We give the placement needed for exponents above one half.
Recall the fibre notation $d_J$ from Proposition~\ref{finite}.

\begin{lemma}\label{rowtransfer}
Let $k\ge3$ and $\varnothing\ne L\subseteq\{2,\ldots,k-1\}$.
Suppose no two rows of $\mathcal D$ agree in a number of
coordinates in $L$. Let $u$ be a positive integer and $C\ge1$.
Suppose
\begin{equation}\label{wordsums}
       d_J u^{k-|J|}\le s^{k-|J|}\quad(J\ne\varnothing),
       \qquad C|\mathcal D|u^{k-1}\ge s^k .
\end{equation}
Let $h\ge1$ be an integer smaller than every member of $L$.
Put $K=4(2^k+k(k+1))$. Let $q$ be a power of two satisfying
\[
    q^h\ge 8k K^k C(1+\log v),\qquad q^2<v,
    \qquad qM\le s,\qquad M=\lceil v/q^2\rceil .
\]
Then
\begin{equation}\label{wordrec}
          g_L(v,k)\le4kq\max\{u,g_L(M,k)\}.
\end{equation}
\end{lemma}

The number of copies through one group will be $q^h$.
This pays both for the loss $C$ in~\eqref{wordsums} and for
the union bound. We can keep the group sizes and list sizes
unchanged while increasing $h$ up to $\min L-1$.
The first inequality controls the dependence between different
ways to place a row.

\subsection{Avoiding patterns in a random matching}

Take a finite set of assignments, any two of which may be in
conflict. A legal set includes no conflicting pair. Give a
legal set $S$ probability proportional to $w^{|S|}$ with
$0<w\le1$. The closed neighborhood of an assignment consists
of itself and all assignments conflicting with it.

\begin{lemma}\label{pattern}
Here $k\ge1$. Suppose the closed neighborhoods have size at most $\Delta$.
Let $\mathcal A$ be a family of legal sets of size $k$.
Suppose that for every $A\in\mathcal A$,
\[
    k\Delta w+
    \sum_{\substack{B\in\mathcal A,\ B\ne A\\B\cap A\ne\varnothing}}
                  w^{|B\setminus A|}\le \tfrac12 .
\]
Then the probability of containing no member of $\mathcal A$
is at most $\exp(-|\mathcal A|w^k/2)$.
\end{lemma}
\begin{proof}
Order the distinct patterns arbitrarily. Condition on the absence
of all patterns preceding $A$. This event has positive probability
since it includes the empty sample. The remaining family is closed
under taking subsets, so the probability of containing any
fixed set $R$ is at most $w^{|R|}$, by deleting $R$.
Using this bound for singletons and for $B\setminus A$
gives the following by a union bound. With conditional
probability at least $1/2$ the sample misses the closed neighborhoods of all members of $A$
and contains no $B\setminus A$ for any preceding pattern
$B$ meeting $A$. Into each such sample insert $A$. This
map is injective and multiplies the weight by $w^k$.
The image is legal. An earlier pattern in the image would
either be disjoint from $A$ and already present, or have
its difference with $A$ already present.
Thus the conditional probability of containing $A$ is
at least $w^k/2$. Multiply the complementary bounds.
\end{proof}

\subsection{Proof of the transfer lemma}

\begin{proof}[Proof of Lemma~\ref{rowtransfer}]
Put $M$ vertices over each point of the affine plane over
$\mathbb F_q$. There are $q^2M\in[v,2v]$ vertices in all.
Within each group use an example attaining $g_L(M,k)$.

Use the polynomial graphs of Bohman, Liu and
Mubayi~\cite[Section~3]{blm} with a separate random matching on each graph. Take all
$q^{h+1}$ polynomials of degree at most $h$ over
$\mathbb F_q$, including zero. Each graph contains $q$ points.
Each point is on $q^h$ graphs since the constant coefficient
is specified by the other coefficients and the point. We
index graphs by polynomials. The bound on $q^h$ gives $q>h$. Two distinct polynomials agree
on at most $h$ arguments.

On each graph take a separate copy of
the $ks$ labels $(i,a)$, $i\in[k]$, $a\in[s]$.
An assignment specifies a graph, one of its labels and a vertex
on that graph. Assignments conflict when they are on the same
graph and repeat either a label or a vertex.
Take a random legal set of assignments as in Lemma~\ref{pattern}
with $w=1/(Ks)$. Each closed neighborhood has size at most
$ks+qM\le(k+1)s$.

For each row $x$ on each graph, if all labels $(i,x_i)$ have
been matched and their vertices lie in $k$ distinct groups,
include these vertices as an edge. Two edges from the same graph
intersect in exactly as many vertices as the corresponding rows
have agreements. Edges from different graphs meet in at most $h$
vertices. An edge from a graph and an internal edge meet in
at most one vertex, since the former uses at most one vertex
per group.
This proves the intersection restriction.

Write $b=\max\{u,g_L(M,k)\}$ and $a=4kqb$.
Fix an $a$-set $I$ independent for the internal edges.
On any graph it has at most $b$ vertices per group.
While at least $2kb$ vertices remain on the graph, form a batch
of $k$ lists, one per coordinate, of $u$ vertices each.
Use disjoint groups for different lists in the batch.
To fill one list take whole groups until at least $u$ vertices
are available, then retain $u$ of them. The groups used had
at most $u+b$ vertices, so this procedure fills all $k$ lists.
Remove only the $ku$ retained vertices before making the next
batch. The lists are fixed before sampling any assignments.
If $B$ is the total number of batches, summing over graphs gives
\[
         q^h a\le ku B+2kb q^{h+1},\qquad u B\ge 2q^{h+1}b .
\]
Here different batches on a given graph have disjoint
sets of retained vertices.

One batch gives $|\mathcal D|u^k$ distinct legal patterns of
$k$ assignments, by choosing a row and a vertex in each list.
Patterns from different batches cannot share an assignment.
Fix a pattern $A$ and a nonempty proper set $J$ of positions.
The contribution to Lemma~\ref{pattern} from patterns sharing
precisely the assignments in $J$ is at most
\[
                  d_J (uw)^{k-|J|}\le 1/K .
\]
The entire cost is at most $(k(k+1)+2^k)/K=1/4$.
The probability that $I$ remains independent is at most
\[
   \exp\left(-\frac{B|\mathcal D|u^k}{2(Ks)^k}\right)
       \le \exp\left(-\frac{q^{h+1}b}{2C K^k}\right).
\]
By the choice of $q$ this beats the union bound over at most
$(2v)^a$ sets, using $\log 2<1$. If there are no candidate
$a$-sets the bound is automatic. Restrict to any $v$ vertices.
\end{proof}

\subsection{Using a rank profile}

By Section~\ref{cone} fix a maximizing profile with total
value $R=1+(k-1)\rho$.
We first treat $p=2$. For each $\gamma_j>0$ we may allow
degree $v^{\gamma_j+\epsilon}$ on $v$ vertices, with
$\epsilon>0$ arbitrarily small. Indeed, partition $v$ vertices
into groups of size $\lceil v^{1-\theta}\rceil$ and use disjoint
examples, restricting one to a smaller last group. For fixed
$\theta>0$ and small enough $\epsilon$, the positive caps
are then met even with any prescribed constant factor,
since $(1-\theta)(\gamma_j+\epsilon)<\gamma_j$.
A bound of order $v^z$ thus becomes $O(v^{\theta+(1-\theta)z})$.
Letting $\theta$ tend to zero suffices. Zero caps on the
exponents are handled by avoiding $L'$.

If $t=1$ the upper bound for two petals is immediate.
For $t\ge2$ we have $\gamma_1>0$ and $\rho>0$ by truncating uniform rank
two to $1+\min(1,\gamma_1)$.
Suppose $t\ge2$ and $R\le t$. Sample a legal collection of
$k$-sets with conflicts at intersections of size at least $t$
and weight $w=c_k v^{R-k}$ as in Lemma~\ref{pattern}.
The closed neighbourhoods have size $O_k(v^{k-t})$.
Applying that lemma with singleton patterns to all $k$-sets
in a fixed $a$-set gives probability at most
$\exp(-w\binom ak/2)$ of independence. A union bound over
at most $v^a$ choices gives with high probability the upper
bound $O_k((v^{k-R}\log v)^{1/(k-1)})$.
By deletion, any $u$ prescribed edges occur with probability
at most $w^u$. For a fixed $j$-set, the probability of degree
at least $u=\lceil v^{\gamma_j+\epsilon}\rceil$ is at most
$(\mathrm e v^{k-j}w/u)^u$, negligible since
$R\le j+\gamma_j$. This proves the required bounds in this case.

Suppose $R>t$. A minimal generating set contains $t+1$
irredundant positions, that is, none is determined by the
others. Lemma~\ref{oneface} below gives at least $2t+2$
positions in their closure, so $\rho\le t/(2t+1)<1/2$.
Take $1-\rho<z<1$ and choose $0<2\eta<
\min\{1/2,z-1+\rho,\epsilon\}$. By~\eqref{densearray} we
can fix an array on $s$ letters with at least $s^{R-\eta}$
rows. No two distinct rows agree in a size in $L'$.
Take its $r$-fold product on $S=s^r$ letters. The required
dependencies persist and fibre sizes multiply. Thus
\eqref{wordsums} holds with $u=\lfloor S^{1-\rho}\rfloor$
and $C=2^{k-1}S^\eta$.

For large $v$ take $r$ minimal with $S\ge v$ and a
power of two $S^{2\eta}<q\le2S^{2\eta}$. Then $S<sv$,
$q^2<v$ and $qM\le S$. Apply Lemma~\ref{rowtransfer} to
$L'$ with polynomial degree one. Its proof allows an internal
example of our choice in place of an extremal one. Use
induction with the relaxed caps. A prescribed $j$-set lies
on at most $q$ graphs and specifies at most one list of
matched labels on each. Its degree for $\gamma_j>0$ is at most
\[
       M^{\gamma_j+\epsilon}+q S^{\gamma_j}
                         =o(v^{\gamma_j+\epsilon}).
\]
Since $z>1/2$ and $1-\rho+2\eta<z$, both $4kqu$ and
$4kqM^z$ are $o(v^z)$. Take $v_0$ large enough that $M\ge2$ at every induction step
$v\ge v_0$. Starting with empty examples for $2\le v<v_0$, the recurrence gives independence
number at most $v_0 v^z$. Let $z$ tend to $1-\rho$.

\paragraph{The interval upper bound.}
For the unrestricted degree schedule and $R\le t$, uniform
rank $t$ gives $R=t$ if $t\ge2$. Thus the preceding
conflict argument gives~\eqref{orders}. Suppose $\rho<1/2$
and a binary witness of dimension $d$ has $h(E)=R$.
Pass to direct sums to make $d\rho$ integral.
The array of restrictions of linear forms has $s=2^d$
letters, $s^R$ rows and $d_J=s^{R-h(J)}$.
Put $h_0=t-1$ and take a power of two
$q=\Theta_k((1+\log v)^{1/h_0})$ meeting the lower
bound of Lemma~\ref{rowtransfer} for $C=1$ and $h=h_0$.
With $r$ minimal such that $S=s^r\ge qM$, the product
satisfies~\eqref{wordsums} with $u=S^{1-\rho}$ and $C=1$.
Since $S\le2sv/q$, the first term of~\eqref{wordrec} is
$O_{k,s}(v^{1-\rho}q^\rho)$. The same induction at
$z=1-\rho>1/2$ with the nondecreasing logarithmic factor
gives~\eqref{orders}, again starting at $v=2$ and requiring
$M\ge2$ in the induction step. Only finitely many intervals
occur at fixed $k$.

\paragraph{More than two petals.}
For $t=1$, disjoint complete groups of at most $P$ vertices
give order $O_k(N)$ with all caps. Otherwise use $2k$ disjoint
copies of a two-petal example on $N$ points, replacing each
point by a group of $w=\max\{1,\lfloor P/k\rfloor\}$ vertices.
This provides at least $PN$ vertices. Include all internal
$k$-sets and all transversal lifts of original edges.

If $L$ is empty there is no sunflower condition to check.
In a forbidden sunflower with at least two edges all edges
are internal in one group or all are transversal, since the
kernel has size at least two. Each edge after the first uses
a new point in some group of the first. Indeed, two transversal
projections share more groups than the kernel size, whether
they coincide or are distinct. Such points are distinct by the
sunflower condition, so there are at most
$1+k(w-1)<p$ petals. An independent set meets an independent
set of groups and uses at most $k-1$ vertices of each.
A $j$-set has degree at most $w^{k-j}(1+N^{\gamma_j})$.
This suffices since $2w\le P$ if $w>1$, and at $w=1$ the
internal contribution is zero. Restrict to any $n$ vertices.

Finally, round the degree exponents down to a common finite
grid, preserving their ordering. This can only increase the
minimum independence number. By~\eqref{envelope} the exponent
changes by at most the mesh divided by $k-1$. For each fixed
mesh take the maximum error in the two-petal exponent over
the finitely many grid points and lists. This tends to zero
as $N\to\infty$. The lift costs a factor at most $2k(k-1)$
for every $p$. Letting the mesh tend to zero proves uniformity.

\section{Binary spaces attaining the values}\label{witnesses}

We give the witnesses before proving optimality. Work over
a sufficiently large finite extension of $\mathbb F_2$.
Restricting scalars to $\mathbb F_2$ multiplies every dimension
by the same factor. A list of $a$-spaces in dimension $ma$
in which any $m$ span the whole space is obtained by taking
$m$-dimensional Vandermonde columns tensored with an $a$-space.

Write $R(S)$ for the dimension spanned, with $d$ dimensions
at each position. Put $M=d\rho$ for the proposed value.
In each construction
\begin{equation}\label{targetdim}
 R(E)=d+(k-1)M,\qquad
 R(E)-R(S)\le(k-|S|)M\quad(\varnothing\ne S\subseteq E).
\end{equation}
We may scale the dimensions to make $M$ integral.
When specifying subspaces in a common ambient space, we can
take them in general position relative to any fixed finite
list of spaces. Indeed each required full minor is a nonzero
polynomial in the entries of the generators, since it can be
made nonzero for that one condition. Their product stays
nonzero over a sufficiently large extension.

\paragraph{The ordinary value.}
For $k\le\ell+u+1$ take the uniform rank-$\ell$ matroid.
For larger $k$ put $d=\ell+u$, $M=\ell-1$, and fix $u+1$
positions $C$. Use a common space of dimension $\ell(u+1)$
and a private $M$-space at every position outside $C$.
Each position gets its private space, if present, and enough
globally distinct Vandermonde columns of the common space to reach
dimension $d$. Thus
\[
        R(S)=\min\{d|S|,\ell(u+1)+M|S\om C|\}.
\]
Any $\ell$ positions recover the common space. If $|S|\in L$,
some member of $C$ is missing and forced. The rank formula
gives~\eqref{targetdim} since $(\ell-M)(u+1)=d-M$.

\paragraph{Even length and odd forbidden size.}
For $u=\ell$ odd and $k$ even, take $d=2\ell-1$, $M=\ell-1$.
Use a common $\ell$-space and one private $2M$-space for
each pair of a fixed pairing. At the first position of each
pair take its private space and a common line. At the second
use the graph of a surjection from that private space onto
the common space, together with another common line. Choose
the lines so that any $\ell$ span. A whole pair recovers
the common space. Otherwise the private projections of the
chosen spaces are independent from pair to pair.
If $S$ meets $r$ pairs, this gives
\[
                 R(S)=\min\{d|S|,\ell+2Mr\}.
\]
Every $\ell$ positions recover the common space and touch
some pair just once, forcing the other member.
Equation~\eqref{targetdim} follows from $2r\ge |S|$.

\paragraph{The two spike cases.}
Put $b=\ell+1$. For even $b$ take $k=2b$, and for odd $b$
take $k=2b+1$. With $e_i$ a binary basis and $z=\sum_i e_i$,
use the lines through $e_i,e_i+z$ for each $i$, and for
odd $b$ add the line through $z$. These are the binary
spikes with or without the tip~\cite{osw}.
If $b-1$ chosen positions contain the tip or a whole
pair, they determine $z$. When the tip is present in the
construction but missing from the selection, it is forced.
In the other cases the chosen positions on pairs number
$b-2$ for odd $b$ and $b-1$ for even $b$. This number
is odd, so a singly represented pair forces its mate.
If neither a tip nor a whole pair is chosen, the sum is
one of the two at the missing index.

Here $d=1$ and $M=(b-1)/(k-1)\le1/2$. If $S$ meets $r$
pairs and contains the tip or a whole pair, its rank is
$\min(b,r+1)$ and its size at most $2r+(k-2b)$.
For $k=2b+1$ this gives $R(S)\ge1+M(|S|-1)$, and the
same holds without the tip. In the remaining case
$R(S)=|S|$ up to $|S|=b-1$ and $R(S)\ge b-1$ at $|S|=b$.
This proves~\eqref{targetdim}.

\paragraph{Two blocks for a single even size.}
Let $\ell=u=2r$, $r\ge1$, $b=2r+1$ and $k=2b$.
Use the following dimensions
\[
 d=4r^2+3r,\quad M=(2r-1)(r+1),\qquad
 V=3r+1,\quad U=4r^2-1,\qquad U+V=d.
\]
Take independent spaces $X,W,Y$ of dimensions
$rd-V,(r+1)V,(r+1)U$, respectively.
At the $b$ right positions use direct sums of a $V$-space
in $W$ and a $U$-space in $Y$, with any $r+1$ spanning each
side. At the $b$ left positions use general $d$-spaces
in $X+W$, in general position also relative to every sum
of the chosen $V$-spaces in $W$. This is possible since
$d\le\dim(X+W)=r(d+V)$. The rank of $x$ left and
$y$ right positions, writing $z=\min(y,r+1)$, is
\begin{equation}\label{asymrank}
             R(x,y)=\min\{r(d+V),dx+Vz\}+Uz .
\end{equation}
Any $r+1$ on one side determine that side, since $rV\le d$.
For $x=y=r$ the sum contains $X+W$ and hence determines
the left side. This proves~\eqref{forbid}.

The total dimension is $(2r+1)d-V=d+(4r+1)M$.
For $x,y\le r$ the rank is $d(x+y)$. For $x\ge r+1$ the
remaining dimension is $U(r+1-y)_+\le M(b-y)$ since
$U\ge M$ and $(r+1)U=Mb$. For $y\ge r+1$ it is
$(rd-V-dx)_+\le M(b-x)$ since $d\ge M$ and $rd-V\le Mb$.
This gives~\eqref{targetdim} for all $r$, including
$r=1$, where the dimensions of $X,W,Y$ are $3,8,6$ and
the resulting exponent is $5/7$.

\paragraph{Two blocks for two consecutive sizes.}
Let $L=[2t-1,2t]$, $t\ge2$, and take two blocks of
$b=2t+1$ positions each. Set
\[
 d=4t^2-t-1,\quad M=2t(t-1),\quad
 U=2(t-1)(2t+1),\quad V=t+1 .
\]
Use one private space of dimension $tU$ on each block
and a common space of dimension $(2t-1)V$. At each
position take a private $U$-space and a common $V$-space
by the Vandermonde construction. Then $d=U+V$ and
\[
 R(x,y)=U(\min(t,x)+\min(t,y))+V\min(2t-1,x+y).
\]
Any $2t-1$ positions recover the common space and one
whole block. For either forbidden size that block has
an omitted position. Also $R(b,b)=d+(2b-1)M$.
When $x,y<t$ the rank is $d(x+y)$. When $x\ge t$ the
remaining dimension is at most
$U(t-y)_++V(2t-1-x-y)_+\le M(b-y)+M(b-x)$,
since $Ut=Mb$ and $V\le M\le U$. Symmetry gives the
other case, proving~\eqref{targetdim}.

\section{Upper bounds on the slope}\label{barriers}
Fix a feasible polymatroid $h$ and put $\delta=\rho(h)$.
By truncating at $1+(k-1)\delta$, which preserves
submodularity and the required dependencies, we may assume
\begin{equation}\label{cap}
 h(E)=1+(k-1)\delta,\qquad
 1+(|\overline A|-1)\delta\le h(A)\le |A|
                        \quad(A\ne\varnothing).
\end{equation}
The closure from now on is taken after truncation. For $L$ an
interval we prove that $\delta$ is no larger than the value
in Theorem~\ref{values}. We may assume $\ell=\min L\ge2$.
In view of the witnesses and the transfer argument, this
will prove both theorems.

\subsection{A deletion inequality}

We recall the Frankl--Katona inequality~\cite{fk}. We will
need the equality information in its proof, which we give
following~\cite[Section~8]{ff}.

\begin{lemma}\label{fkeq}
Let $(D_i)_{i\in I}$ be subsets of a finite set $Y$. Suppose
$|\bigcap_{i\in J}D_i|\ne |J|-1$ for every nonempty $J\subseteq I$.
Then $|I|\le |Y|$, and whenever $y\in D_i$,
\[
                     |\{j:y\in D_j\}|\le|D_i|.
\]
If $|I|=|Y|$ then equality holds at every incidence.
\end{lemma}
\begin{proof}
Induct on $|I|$. Each row $D_i$ is nonempty. For $y\in D_i$,
take all other rows containing $y$ and restrict them to
$D_i\setminus\{y\}$. The hypothesis persists since one can
add row $i$ and restore $y$. Induction shows that the number
of rows containing $y$ is at most $|D_i|$. Hence distributing
one unit from each row equally among its elements gives each
element at most one unit. At equality every incidence must
attain its bound.
\end{proof}

Call $T$ irredundant if $i\notin\overline{T\setminus\{i\}}$
for each $i\in T$. This holds for a minimal generating set
and passes to subsets.

\begin{lemma}\label{oneface}
Let $\ell\ge1$. Suppose a finite closure system has no closed $\ell$-set.
Every irredundant $T$ of size $\ell+1$ has
$|\overline T|\ge2\ell+2$. At equality, the only closed
subset of $\overline T$ with trace $T\setminus\{i\}$ on $T$
is $\overline{T\setminus\{i\}}$.
\end{lemma}
\begin{proof}
Put $Y=\overline T\setminus T$. For each $i\in T$ take a closed
set in $\overline T$ with trace $T\setminus\{i\}$ and call
its part in $Y$ the row $D_i$. Such a choice is possible by
irredundancy. The intersection indexed by $J$ has size
$\ell+1-|J|+|\bigcap_{i\in J}D_i|$. Since this cannot be
$\ell$, Lemma~\ref{fkeq} gives $|Y|\ge\ell+1$.
At equality start with the closures of $T\setminus\{i\}$.
Every competing closed set with the same trace contains the
corresponding closure. Enlarging just that row leaves the
column size of any of its old elements unchanged. The row is
nonempty, so this contradicts equality at an old incidence.
\end{proof}

\subsection{An interval of width at least two}\label{rectangles}
Write $L=[\ell,u]$, $q=\ell+1$, $w=u-\ell+1\ge2$ and
$k_0=q+u$.

\begin{lemma}\label{incidence}
Let $q\ge1$ rows $D_i$ on $m$ columns satisfy the following
condition for some $w\ge2$. Any $j\ge1$ rows have either fewer
than $j-1$ or at least $j+w-1$ common columns. Then
$m\ge q+w-1$, with equality only if all rows are full.
Writing $c_y$ for the number of rows containing $y$, we have
\begin{equation}\label{incidencebound}
                       c_y+w-1\le |D_i|\qquad(y\in D_i).
\end{equation}
At equality the $c_y$ rows through $y$ all contain $D_i$, and
every other row misses $D_i$.
\end{lemma}
\begin{proof}
Induct on $q$. For a given incidence $(i,y)$ the bound for $c_y=1$
is the row minimum $w$. Otherwise restrict the other $c_y-1$
rows through $y$ to $D_i-y$. The hypothesis persists by restoring
row $i$ and column $y$. Induction proves~\eqref{incidencebound},
and at equality the restricted rows are full. Thus every column
of $D_i$ has degree at least $c_y$, hence exactly $c_y$ by the
same inequality. This proves the assertion at equality also for
$c_y=1$.

Let every used column distribute one unit equally among its rows.
Row $i$ receives at least $|D_i|/(|D_i|-w+1)$, a strictly decreasing
function of its size. Each row therefore receives at least
$m/(m-w+1)$, with equality only for a full row. Since the total
is at most $m$, this completes the induction.
\end{proof}

\begin{lemma}\label{capinterval}
Let $2\le\ell<u<k$, $d=\min(k-1,\ell+u)$.
Suppose a polymatroid $h$ with singleton values at most
one has no closed size in $[\ell,u]$ and
\[
         h(E)-h(A)\le(k-|A|)\mu\qquad(|A|\ge u+1).
\]
If $\mu>0$ and $1/\mu<\lfloor(\ell+u)/(\ell-1)\rfloor+1$, then
\[
                  h(E)\le\ell+(k-d-1)\mu ,
\]
except possibly in case \textup{(II)} of Theorem~\ref{joint}.
\end{lemma}
\begin{proof}
This form allows us to approach the critical slope from either
side. For $k\le k_0=q+u$ a minimal generating set has at most
$\ell$ members. Otherwise $q$ of its members generate at least
$k_0+1$ by applying Lemma~\ref{incidence} to the deletion rows
as in Lemma~\ref{oneface}. Suppose $k>k_0$ and the bound fails.
Then
\begin{equation}\label{strongprice}
 h(S)>\ell+(|S|-k_0)\mu\qquad(|S|\ge u+1).
\end{equation}
No $\ell$ positions generate $k_0$ or more. Assume first $\ell\ge3$.
There is an irredundant $q$-set $B$. Put $F=\overline B$,
$Y=F\setminus B$, $H_i=\overline{B-i}$ and $D_i=H_i\om B$.
As in Lemma~\ref{oneface}, the intersection of $j$ deletion spans
has $q-j$ seeds and their common columns. Thus the rows satisfy
Lemma~\ref{incidence}, including when any span is enlarged within
$F$ to another closed set with the same trace.
By~\eqref{strongprice} each row has size at most $u$.
The column payments give
\[
 |Y|=u+e\ge qu/(u-w+1)=qu/(q-1)>u+1 .
\]
Thus $e\ge2$, $|F|=k_0+e$, and $\ell+e\mu<h(F)\le q$.
In particular $e<1/\mu$, so $(q-2)(e-2)\le w+1$.

If $j$ rows have $c\ge j+w-1$ common columns, their spans
intersect in a set $A$ of size $q-j+c\ge u+1$. At each
successive intersection the union with the next span contains
$B$. Thus $j(h(F)-\ell)\le h(F)-h(A)$ by submodularity.
Substituting~\eqref{strongprice} for $F$ and $A$ gives
\begin{equation}\label{bandtax}
                          je<|Y|+j-c .
\end{equation}

There is an equality incidence in~\eqref{incidencebound}.
Otherwise each row receives at least $u/(u-w)$ in the
column count and $|Y|\ge qu/(q-2)=q+w+2w/(q-2)$, contradicting
the bound on $e$. At equality the $t$ rows through the column
share $t+w-1$ columns missed by all others. Here $t<q$
since row sizes are at most $u=q+w-2$. The remaining rows
need at least $q-t+w-1$ columns, so $e\ge w$.
If $e>w$ then $(q-2)(w-1)\le w+1$. At $q=4$ this leaves
$(w,e)=(2,3)$ or $(3,4)$. Two rows meet since $4w>|Y|$.
They share at least $w+1$ columns, contrary to~\eqref{bandtax}.

\paragraph{The eight-column case.}
The only other possibility with $e>w$ is $q=5,w=2,e=3$.
Five rows on eight columns have sizes two through five.
Intersecting pairs share at least three columns. Three rows
share at most one, since two or three common columns are
forbidden and four or more contradict~\eqref{bandtax}.
No row meets two others. Otherwise those two must also meet
and each of the three rows consists of two triples sharing
one column. A fourth row could meet each triple in at most
one column and hence none of the rows, but only one column
is free. Thus there are two pairs of identical triples $X_1,X_2$
and one doubleton $Z$, all disjoint. Call the corresponding
seeds $a,b$, $c,d'$ and $f$.

Choose $y\in X_2$ and put $U=\spn{\{b,c,d',y\}}$.
Then $6\le|U|\le9$ and $U$ contains $s=3$ or $4$ seeds.
Its intersection with the deletion span at $c$ has size
$s-1+|U\cap X_2|$. Intersecting also with the one at $d'$
reduces this by one. Both sizes avoid four and five, and
the larger lies between three and six, so $s=3$ and
$|U\cap X_2|=1$. Intersecting $U$ instead with the spans at
$b$ and $f$ gives $2+|U\cap X_1|,3+|U\cap Z|\le5$, hence
each is at most three. Thus $|U|\le3+1+1$, impossible.

Hence $e=w$. The remaining rows are full on the remaining
columns by equality in Lemma~\ref{incidence}. None of the
first $t$ rows can meet such a column by~\eqref{incidencebound}.
We obtain two disjoint rectangles. Applying~\eqref{bandtax} to their rows
gives $tw<q+w-1$ and $(q-t)w<q+w-1$. Adding gives
$q(w-2)<2(w-1)$, forcing $w=2$ and then $q=2t$.
Every irredundant $q$-set generates exactly $2q+2$ points.

\paragraph{The number of seeds.}
In $F$ no deletion closure $H_i$ can be enlarged to another
closed set with the same trace on $B$. Such an enlargement
would add a column from the other rectangle, violating
\eqref{incidencebound} at an unchanged row there.
If $U$ is irredundant of size $q+1$, put $E_i=\overline{U-i}$.
Then $E_i\cap E_j=\overline{U\om\{i,j\}}$ by uniqueness
in $E_i$. Thus for each $i$ the other seeds split into two
classes of size $t$, with $j,l$ in the same class precisely
when $E_i\cap E_j\cap E_l$ contains a point outside $U$.
This condition is symmetric in all three indices.

Let the classes at $i$ be $J,K$ and take $j\in J$.
The class of $i$ at $j$ is $\{i\}\cup(J-j)$ and the other
is $K$. Take distinct $x,y\in K$, possible since $t\ge2$.
They are in the same class at $j$. But at $x$ the class of
$i$ is $\{i\}\cup(K-x)$, so $j,y$ are in different classes,
a contradiction. Thus a minimal generating set has size $q$
and $k=4t+2$. This is the stated exception.

\paragraph{Intervals starting at two.}
For $\ell=2$ write $a=u+1\ge4$. A pair generates at least
$a$ and at most $a+1$ positions by~\eqref{strongprice}.
A triple generates fewer than $a+2+1/\mu<2a+4$.
There are two incomparable pair closures meeting in at least
two points. Otherwise take a largest pair closure $A$ and
$v\notin A$. For $x\in A$, the closure of $\{v,x\}$ meets
$A$ only at $x$ by comparability and maximality. For distinct
$x$ these closures meet only at $v$ by the same argument.
Their union has size at least $1+a(a-1)\ge2a+4$, but lies
in the closure of $v$ and the pair giving $A$.

The two incomparable closures must be $T+x,T+y$ for
a closed $a$-set $T$. Each pair $\{x,i\}$ with $i\in T$
generates $T+x$, since a smaller closure would meet $T$
in $a-1$ points. The same holds for $y$. Thus the closure
of $\{x,y\}$ misses $T$, as a common point forces the
whole union. Thus $|\spn{T+x+y}|\ge |T|+|\spn{\{x,y\}}|\ge2a$.
Now~\eqref{strongprice} and submodularity give
\[
  2+(a-2)\mu<h(T+x+y)
          \le h(T+x)+h(T+y)-h(T)<2+2\mu ,
\]
impossible since $a\ge4$.
\end{proof}

For a profile as in~\eqref{cap} with $\delta>\rho_0$,
apply Lemma~\ref{capinterval} with $\mu=\delta$.
Its bound immediately contradicts~\eqref{cap}.
In the exceptional case the proof, under the contrary
inequality~\eqref{strongprice}, gives the two rectangles
with $q=2t$ and $F=E$. Intersecting the $t$ deletion spans
on one side leaves $2t+1$ points, so
$t(h(E)-\ell)\le(2t+1)\delta$. This gives
$\delta\le2t(t-1)/(4t^2-t-1)$ as asserted.

\subsection{One forbidden size equal to two}\label{pairsec}

For $k\le5$ the slope bound follows from Lemma~\ref{oneface}.
The case $k=6$ will follow from the general even-size argument
at $k=2\ell+2$. For the other ranks we need the following
form of the estimate.

\begin{lemma}\label{paircap}
Let $k\ge7$ and let $h$ be a polymatroid with singleton values
at most one and no closed pair. Suppose $\mu>2/9$ and
$h(E)-h(S)\le(k-|S|)\mu$ whenever $|S|\ge3$. Then
\[
 h(E)\le 2+(k-5)\mu,
\]
except that for $k=7,9$ one must take the maximum of this
bound and three.
\end{lemma}
\begin{proof}
Otherwise $h(S)>2+(|S|-5)\mu$ for $|S|\ge3$.
Two, three and four positions generate at most $4,9,13$
points respectively. At $k=7,9$ no three generate $E$.
Call a closed three-set a line. Distinct lines meet in at most
one point. Every closed four-set contains at most one line.
In every closed set $A$, group the pairs by their closures.
A line gets three pairs and a four-set gets three or six.
Thus $3\mid\binom{|A|}2$.

Call $x$ a child of a line $T$ if $T+x$ is closed and
$x\notin T$. Each pair consisting of $x$ and a point of $T$
generates $T+x$, since a smaller closure would meet $T$
in two points. For two children $x,y$ their pair closure
misses $T$. Otherwise it meets $T$ or $T+x$ in two points,
or contains $T+x+y$. If the pair closure has size four then
$|\spn{T+x+y}|\ge7$, so
\[
      2+2\mu<h(T+x+y)\le 4-h(T)<2+2\mu ,
\]
a contradiction. If three children do not form a line,
their three pair closures supply distinct points outside $T$
and the children. Their union with $T$ thus spans at least
nine points, giving $2+4\mu<6-2h(T)<2+4\mu$.
Thus each line has at most three children, and if there
are three they form a line.

Suppose a pair generates a four-set $A$. Choose $y\notin A$
that is not a child of its internal line if one exists.
This is possible since $k\ge7$ and one child is already in $A$.
For each $a\in A$ the closure of $a,y$ meets $A$ only at
$a$, since otherwise they share a line. Remove $a,y$ from
each closure. The four remaining sets have size one or two.
Two cannot meet in exactly one point, as the original closures
would meet in two. A repeated two-set together with $y$ is
a line, so can occur at most three times. Thus their union
has at least three points. The span $S$ of $A+y$ has size
at least eight, hence nine by the divisibility and the bound
for three generators. This requires $k\ge10$.

\paragraph{The nine positions.}
Put $W=S\om A$. Fix $x\in A$ outside the internal line $T$
if present. For each $a\in A$ draw on $W$ the complete graphs
on the supports $C-a$ of pair closures $C\subseteq S$ meeting
$A$ only at $a$. Denote the resulting graph by $G_a$.
Two supports at the same $a$ cannot meet in one point.
The supports at $x$ cover $W$, since $x$ with any other
point of $A$ generates $A$. Also $G_x$ shares no edge with
any $G_a$ for $a\ne x$. Otherwise two closures share a line
in $W$, giving children $x,a$ whose pair generates four.

One support at $x$ is a triple $P$ since $|W|=5$.
If there were an edge on $W\om P$, the other three graphs
would be bipartite across this cut and so have no triple
support. Some $z\in P$ is not a
child of $T$, as $x$ already is one if $T$ exists. Then each
of those graphs has a two-point support through $z$ and
their other ends are distinct since two lines cannot share
a pair. There are only two choices. Thus both points outside
$P$ have supports with two points of $P$, necessarily the same
two $u,v$. The three supports give a line $R=\{x,u,v\}$ whose
three children $Z=W\om\{u,v\}$ form a line.

Now $u,v$ are isolated in the other graphs, so $T$ exists
and both are its children. Thus $R$ is the set of children
of $T$. For $a\in T$ and $z\in Z$, the closure of $a,z$
meets $A$ only at $a$ since $T$ has no further child.
Its support is inside $Z$, so it contains $Z$.
This gives the children $T$ of $Z$ and exhausts all cross
pairs. The only lines in $S$ are $T,R,Z$.

For $w$ outside $S$ and each $z\in S$ the closure of $w,z$
meets $S$ only at $z$, since no line in $S$ admits another
child. Removing $w,z$ as before gives nine singletons or
two-sets with disjoint distinct values and multiplicities
at most one and three respectively. Their union has size at
least six. This gives at least sixteen points generated by
four, a contradiction.

Finally if every pair generates a line, take three points
not on a line. They generate at least seven, since a point
outside a line forces three distinct new partners. At seven this already contradicts the exclusion. For larger
$k$ the span is proper by the size bound, the exclusion at nine
and the divisibility at eight. A point outside it forces a distinct new partner for
each of its points, giving at least fifteen, again impossible.
\end{proof}

Taking $\mu=\delta$ in Lemma~\ref{paircap} rules out
$\delta>1/4$ for $k\ge8$ and $\delta>1/3$ at seven.

\section{The parity obstruction}\label{singleton}
Let $L=\{\ell\}$ with $\ell\ge3$ and $b=\ell+1$.
For $k\le2\ell+1$ we are done by Lemma~\ref{oneface}.
For $k=2b$ the same lemma or a generating set of size
at most $\ell$ gives $\delta\le(b-1)/(2b-1)$, as needed
for odd $\ell$. We return to the even case later.

For all $k\ge2\ell+3$, Lemma~\ref{sixsteps} below gives
$\delta\le(\ell-1)/(2\ell-1)$. Indeed the three upper
bounds from~\eqref{cap} are $(\ell-1)/(2\ell-1)$,
$\ell/(2\ell+2)$ and $(\ell+1)/(2\ell+4)$, respectively.
The first is largest for $\ell\ge3$, tying the third at $\ell=3$.
This settles odd $\ell$ and even $k$ in this range.

\begin{lemma}\label{sixsteps}
Let $\ell\ge3$. If $|E|\ge2\ell+3$ and $E$ has no closed $\ell$-set then at
least one of the following holds.
\[
\begin{array}{c|ccc}
       \text{number of generators}&\ell&\ell+1&\ell+2\\
       \text{minimum number of points generated}&2\ell&2\ell+3&2\ell+5
\end{array}
\]
\end{lemma}
\begin{proof}
Suppose none holds. A minimal generating set of $E$ contains
an irredundant $(\ell+2)$-set $U$. Put
$E_i=\overline{U\setminus\{i\}}$ for $i\in U$. Each $E_i$
has size exactly $2\ell+2$ by Lemma~\ref{oneface}, while
$|\overline U|\le2\ell+4$. For distinct $i,j$ this gives
$|E_i\cap E_j|\ge2\ell$. But $E_i\cap E_j$ is closed in $E_i$
and its trace on $U\setminus\{i\}$ omits just $j$.
The equality assertion of Lemma~\ref{oneface} gives
$E_i\cap E_j=\overline{U\setminus\{i,j\}}$, contradicting
the assumed bound for $\ell$ generators.
\end{proof}

\subsection{The obstruction is a pairing}

We now seek an extra point in the first column of
Lemma~\ref{sixsteps}. To understand what can obstruct this
gain we first study an irredundant set of $\ell+2$ points.
One of its subsets will generate a union of pairs. We then
show that every point of $E$ has a partner.

Write $b=\ell+1\ge4$. All closures below are
on $E$, and no closed set has size $b-1$.
We investigate the two bounds
\begin{equation}\label{twolimits}
  |\overline A|\le 2b-2 \quad(|A|=b-1),\qquad
  |\overline A|\le 2b+1 \quad(|A|=b).
\end{equation}

\begin{lemma}\label{corecase}
Let $b=\ell+1$ with $\ell\ge3$. Assume~\eqref{twolimits} and
$|\overline A|\le 2b+3$ for $|A|=b+1$.
If there is an irredundant $(b+1)$-set then $b$ and $|E|$
are even.
\end{lemma}

\begin{proof}
Let $U$ be such a set. Write
$W=\overline U$ and $H_i=\overline{U\setminus\{i\}}$
for $i\in U$. By Lemma~\ref{oneface}, the sizes of these
$b+1$ sets, called faces, are $2b$ or $2b+1$.

\paragraph{A small face exists.}
Fix $i$ and set $T=U\setminus\{i\}$ and $Y=H_i\setminus T$.
For $j\in T$ take the two rows on $Y$ given by
\[
   D_j=\overline{T\setminus\{j\}}\setminus T,\qquad
   D'_j=(H_i\cap H_j)\setminus T .
\]
We have $D_j\subseteq D'_j$. Any choice of one row at each
index satisfies the hypothesis of Lemma~\ref{fkeq}, as in
Lemma~\ref{oneface}. Consequently
\begin{equation}\label{mixcolumn}
     y\in D_j\quad\Longrightarrow\quad
       |\{a\in T:y\in D'_a\}|\le |D_j|\le b-1 .
\end{equation}
Indeed keep $D_j$ and use the larger row everywhere else,
applying the incidence bound in the proof of Lemma~\ref{fkeq}.
Also the $D_j$ use at least $b$ points by the same lemma
applied on their union. Thus the sets $H_i\setminus H_j$,
$j\in T$, together cover at least $2b$ points, namely $T$
and all the points used by the $D_j$.

Suppose every face has size $2b+1$. Each $H_i\setminus H_j$
has size at most two since $|W|\le2b+3$. These differences
must therefore be disjoint pairs. The one remaining point
$z$ of $H_i$ lies in all the larger rows. By~\eqref{mixcolumn}
it lies in no smaller row. Each point of any smaller row
occurs in exactly $b-1$ larger rows. Since every smaller row
is nonempty, $D_j=D'_j\setminus\{z\}$ for all $j$. By
intersecting $H_i$ with some of the other faces we can retain
any selection of its pairs together with $z$. For a proper
selection we can also omit $z$ by using the smaller rows,
that is, intersecting the corresponding closures of
$T\setminus\{j\}$. One of these closed sets has size $b-1$,
a contradiction.

\paragraph{The small faces are paired.}
Take $H_i$ of size $2b$. Now $D_j=D'_j$ by uniqueness
in Lemma~\ref{oneface}. Every row has size $b-2$ or $b-1$,
since $|H_i\cap H_j|\ge2b-3$. A row of size $b-1$ meets
every other row on the $b$ points of $Y$. Equality in
Lemma~\ref{fkeq} then forces all rows to have this size.

If all rows have size $b-2$, every $H_j$ has size $2b$,
$|W|=2b+3$ and $H_i\cup H_j=W$. Applying the same alternative
at each $H_j$ forces the smaller row size there too, because
of its intersection with $H_i$. The $b+1$ complements in $W$
would be disjoint three-sets, which is impossible.
Thus at every small face all rows have size $b-1$. In
particular its intersection with any other face has size
$2b-2$.

Fix one small face $H=H_i$. By the covering argument above
the sets
\[
             P_j=H\setminus\overline{T\setminus\{j\}},
                       \qquad j\in T ,
\]
partition $H$ into pairs with $j\in P_j$. All unions of pairs
are closed by intersection. It follows that $b$ is even.

\paragraph{Extending the pairing.}
Let $x\in E\setminus H$. We claim that $T\cup\{x\}$ is
irredundant. Otherwise its closure is exactly $H\cup\{x\}$
by~\eqref{twolimits}. For any $(b-2)$-subset $A$ of $T$
the closure of $A\cup\{x\}$ has at least $b$ points. Its trace
on $H$ is closed and has at least $b-1$ points, so it consists
of full pairs. Indeed, a split pair would let us obtain
$b-1$ points by intersection with a union of pairs, since
a collection of ones and twos containing a one realizes every
intermediate sum.
By~\eqref{twolimits} this leaves exactly
$\{x\}\cup\bigcup_{j\in A}P_j$.
Intersecting these sets over all $A$ containing a fixed set
of $(b-2)/2$ indices gives a closed $(b-1)$-set.

The faces of $T\cup\{x\}$ now include $H$. Every other face
meets $H$ in $H\setminus P_j$ for the corresponding $j\in T$,
and has two or three points outside $H$, including $x$.
At least one such face has two points outside. Otherwise,
since $|\overline{T\cup\{x\}}|\le2b+3$, all would use the
same triple outside $H$, and we could retain
that triple and $(b-4)/2$ pairs by intersection, giving $b-1$
points again.

Two faces with two points outside have the same exterior pair.
Indeed their intersection has size $2b-2$ and only $2b-4$
points of it lie in $H$. Write the pair as $\{x,y\}$. If the
face omitting $j$ supplies this pair, then
$\overline{(T\setminus\{j\})\cup\{y\}}$ is contained in that
face. Applying irredundancy to $T\cup\{y\}$ shows that this
closure has at least $2b$ points, so equality holds.
The pairing is therefore reciprocal on $E\setminus H$.
\end{proof}

\subsection{Six seeds at forbidden sizes three and four}\label{sixseeds}

When $\ell=3,4$, the slope bound allows one more
point in the closure of a $(b+1)$-set. We give the local argument
for these two sizes.

Take a set $U$ of six irredundant seeds, put $W=\overline U$
and call the points of $Y=W\setminus U$ labels.
For each point $y$ of $W$ define its support by
\[
        S_y=\{i\in U:y\notin\overline{U\setminus\{i\}}\}.
\]
A seed has support $\{i\}$ when the seed is $i$.
For $A\subseteq U$, each point of $\overline A$ has support
contained in $A$. For any $B\subseteq A$ the points of
$\overline A$ with support in $B$, meaning $S_y\subseteq B$,
form a closed set. This follows by intersecting $\overline A$
with the faces omitting each $i\in A\setminus B$.
Write
\[
        \sigma(A)=\sum_{y\in Y:\,S_y\subseteq A} (|S_y|-1)_+ .
\]

\begin{lemma}\label{labeltest}
Let $|A|=\ell\in\{3,4\}$ with $|\overline A|\le2\ell$ and
$\sigma(A)\le1$. Suppose each seed of $A$ is in the supports
of at most two labels of $\overline A$.
Then $\ell=3$ and $\overline A$ consists of three pairs,
one for each seed, with both points of each pair having
the singleton support of the seed.
\end{lemma}
\begin{proof}
Let $c$ count empty supports in $\overline A$, and let $w_i$
count singleton supports $\{i\}$ including the seed itself.
Then $1\le w_i\le3$. Apart from these points at most one
remains, with support of size two, say $\{1,2\}$ after
renumbering. Write $\eta=1$ if it occurs and $\eta=0$
otherwise. We have $c+\sum w_i+\eta\le2\ell$, and none of
the numbers
\[
          c+\sum_{i\in B}w_i+\eta\,{\bf1}_{\{1,2\}\subseteq B},
                                \qquad B\subseteq A,
\]
can equal $\ell$.

For $\eta=0$ take a largest subcollection whose subsums
fill the interval from zero to its sum $s$. Then
$s<\ell-c$, at most $s$ terms have been used and each
remaining term is at least $s+2$. Thus
$2\ell\ge c+s+(\ell-s)(s+2)=2\ell+c+s(\ell-s-1)$.
The case $s=\ell-1$ would require a term of size at least
$\ell+1$. We obtain $c=s=0$ and every $w_i=2$, forcing $\ell$
odd.

For $\eta=1$ at least one weight is one and each of
$w_1,w_2$ is at most two. The two special positions give
the choices $0,w_1,w_2,w_1+w_2+1$. If both weights are two,
the remaining weights sum to at most $2\ell-5-c$.
For $\ell=3$ this forces the remaining weight to be one
and $c=0$. For $\ell=4$ the two remaining weights are
$1,1$ or $1,2$, with $c\le1$ in the first case and $c=0$
in the second. All these choices give $\ell$.
If the two special weights are $1,2$, we have the choices
$0,1,2,4$. These suffice unless $\ell-c=3$, in which
case adding any one remaining weight suffices. For $1,1$
the choices are $0,1,3$. A required sum of two can be made
unless all remaining weights are three, which the budget
excludes when $\ell-c=2$. A required sum of four means
$\ell=4$ and $c=0$. A remaining weight of one or three
suffices, and two twos also work. This rules out $\eta=1$.
\end{proof}

\begin{lemma}\label{sixfour}
Suppose $\ell=4$ and~\eqref{twolimits} holds.
No six irredundant seeds can generate at most $14$ points.
\end{lemma}
\begin{proof}
Assume $|W|\le14$. Each $H_i=\overline{U\setminus\{i\}}$
has size $10$ or $11$. Suppose first that $|H_i|=10$. As
in Lemma~\ref{corecase}, put $T=U\setminus\{i\}$ and take
the five rows $D_j=D'_j$ on $H_i\setminus T$. Their sizes
are between two and four, since $6\le|H_i\cap H_j|\le8$.

A two-point row meets another row, which must also have
size two by equality in Lemma~\ref{fkeq}. The rows must
coincide since they cannot meet in one point. Write $j,k$
for their indices. Both $H_j,H_k$ have size ten and each
contains all of $W\setminus H_i$, by the lower equality
$|H_i\cap H_j|=|H_i\cap H_k|=6$ and $|W|\le14$. Thus
$|H_j\cap H_k|=9$, contrary to Lemma~\ref{oneface}
applied inside $H_j$ and the bound on four seeds.

The five rows now meet pairwise, hence have common size by
Lemma~\ref{fkeq}. Size four gives the pairing of the small
face as before, impossible since two pairs have size four.
For size three each row meets each of the other four in at
least two points, yet its three points occur in only six
other incidences. This rules out the small face.

All six faces have size eleven. Put $d=|W|-12\le2$.
Each seed occurs in exactly $d$ label supports. For fixed
$i$ at least five labels inside $H_i$ have nonempty support
by~\eqref{mixcolumn} and the covering argument. All $d$
labels outside $H_i$ have nonempty support, so
$\sigma(U)\le6d-(5+d)\le5$.
Draw $|S_y|-1$ edges on each nonempty support, allowing
multiplicities. Among six vertices and at most five edges,
remove a vertex of maximum degree, leaving at most three
edges. Repeat to leave at most one edge on four vertices.
For this four-set $A$, $\sigma(A)\le1$, contradicting
Lemma~\ref{labeltest}.
\end{proof}

\begin{lemma}\label{sixthree}
Suppose $\ell=3$ and~\eqref{twolimits} holds. If six
irredundant seeds generate at most $15$ points then $|E|$
is even.
\end{lemma}
\begin{proof}
We have $|Y|\le9$. Take $V\subseteq U$ of minimum size
$m\ge3$ with at most $3m-9$ labels supported in $V$.
For $m=3$, $V$ itself would be closed, so $4\le m\le6$.
By minimality each seed of $V$ occurs in at most two of
these supports. Also
\[
          \sum_{A\in\binom V3}\sigma(A)
           \le (3m-9)(m-2)<2\binom m3 .
\]
Indeed, a label on a pair contributes $m-2$, a label on a
triple contributes two and all others contribute nothing.
By Lemma~\ref{labeltest} there is a triple of seeds whose
closure is the union of their three pairs, with the singleton
supports specified there. Call any such triple a triangle.

\paragraph{Adding a point to a triangle.}
Let $T$ be a triangle with pairs $P_i$, $i\in T$, and
$Z=\overline T=\bigcup_{i\in T}P_i$. All unions of these
pairs are closed. The following argument uses only these
properties of the triangle, so it will apply again after we
change one seed. For $v\in E\setminus Z$ put
\[
       C_i(v)=\overline{\{v\}\cup(T\setminus\{i\})},
       \qquad K_i(v)=\overline{\{v\}\cup P_i},
       \qquad Q_i=Z\setminus P_i.
\]
Write $C_i=C_i(v)$. The trace $C_i\cap Z$ consists of just
the other two seeds or the other two full pairs $Q_i$.
Indeed a trace of size at least three cannot split a pair,
and $|C_i|\le6$ with $v\in C_i$. Call the second kind
\emph{full}. A full face is \emph{tight} if $C_i=Q_i\cup\{v\}$.
In this case
\begin{equation}\label{tightcouple}
                     K_j(v)=Q_i\cup\{v\}
                              \qquad(j\in T\setminus\{i\}).
\end{equation}
In fact $K_j(v)\subseteq C_i$ must gain at least one point
over $\{v\}\cup P_j$, and gaining just one would give a
three-point intersection with $Q_i$.

A tight face and any other full face would meet in the
remaining pair and $v$, a closed three-set. We claim that
either there is a tight face or at least two faces are full.
To see this suppose at most one is full and none is tight.
Apply Lemma~\ref{fkeq} to the three rows $C_i\cap X$ on
\[
             X=\overline{T\cup\{v\}}\setminus(Z\cup\{v\}),
                           \qquad |X|\le2 .
\]
If a nonempty selection of rows includes one with the smaller
trace, the corresponding intersection of the $C_i$ consists of
$v$, the seeds whose indices were not selected, and the
intersection of the rows. Indeed $C_i$ always omits seed $i$.
The prohibition of three gives the required intersection
condition. A full row alone is nonempty by the assumption
on tightness. The lemma would give $3\le|X|$.

If two faces are full they have a common extra point $w\in X$.
Their intersection contains $v$ and the remaining pair, hence
at least four points. Each face has room for just one point
of $X$, so all full faces have the same $w$. If $j$ indexes
the remaining pair, then
\begin{equation}\label{couple}
                   K_j(v)=P_j\cup\{v,w\}
\end{equation}
by the same prohibition of three. The value of $w$ in any
such identity with $w$ outside $Z\cup\{v\}$ is unique, since
every pair belongs to some full face.

\paragraph{Changing one seed.}
For $x\in U\setminus T$ there is no tight face at $v=x$.
In~\eqref{tightcouple} the left side lies in the face of $U$
omitting the other seed of $Q_i$, while the right side
contains that seed. Thus at least two faces are full.
Let $x'$ be their common extra point. For every $j\in T$
we have $K_j(x)=P_j\cup\{x,x'\}$. Indeed take a full
face containing $P_j$ and intersect it with the face of $U$
omitting the other seed of its trace. The other pair
disappears, so the assertion follows from $|K_j(x)|\ge4$.

It follows that $S_{x'}=\{x\}$. For each $j\in T$, every
point in $K_j(x)$ has support contained in $\{x,j\}$.
Varying $j$ leaves only $x$, and omitting $x$ cannot retain
$x'$ since this would give a three-point intersection
with $K_j(x)$. Thus each full $C_i(x)$ is the closure of
a new triangle replacing $i$ by $x$ with pair $P_x=\{x,x'\}$.

\paragraph{Excluding tight faces.}
Fix $v\in E\setminus Z$. Suppose $C_i(v)$ is tight.
The three pairs $P_x$ for $x\in U\setminus T$ have distinct
singleton supports, so at least two avoid $v$. For each
such $x$ take a full $C_j(x)$ with $j\ne i$, retaining $i$
and a third seed $r$ in the new triangle. Its six points
still exclude $v$.
In the new triangle no full face for $v$ can contain $P_r$.
It would contain $K_r(v)=P_r\cup P_j\cup\{v\}$ by
\eqref{tightcouple} for the old triangle, and a further
pair of the new triangle. That would require seven points.
Consequently the only possible full face in the new triangle,
the one omitting $r$, must be tight. By~\eqref{tightcouple}
in this triangle,
\[
                       K_i(v)=P_i\cup P_x\cup\{v\}.
\]
The two choices of $x$ give distinct pairs $P_x$, a contradiction.

Now~\eqref{couple} assigns a unique partner $w$ to every
$v\in E\setminus Z$. It assigns $v$ to $w$, since the closure
of $P_j\cup\{w\}$ in that equation also has size at least four.
This proves the lemma.
\end{proof}

\subsection{Applying the pairing}
Suppose $k\ge2b+1$ and either $k$ is odd or $\ell$ is even.
We seek $\delta\le(\ell-1)/(2\ell)$ except at $k=2b+1$
with $\ell$ even, where we seek $\delta\le\ell/(2\ell+2)$.
Assume $\delta>(\ell-1)/(2\ell)$. Then~\eqref{cap}
gives~\eqref{twolimits}. At $k=2b+1$ there can be no
irredundant $(b+1)$-set by Lemma~\ref{corecase}.
Hence $b$ positions generate everything and the second
bound follows. The stronger bound needed for odd $\ell$
at this rank is proved in Section~\ref{bridgeproof}.

For $k\ge2b+2$, at least $b+1$ positions are required to
generate everything. If $\ell\ge5$ then $b+1$ positions
generate at most $2b+3$ since
$1+(\ell+1)2\ell/(\ell-1)\le2\ell+6$.
This contradicts Lemma~\ref{corecase}, as does $k\le2b+3$
for any $\ell$. Otherwise $\ell=3,4$ and $k\ge2b+4$.
For $\ell=3$ we have $k$ odd, so $k\ge13$, whereas
five positions generate at most twelve. For $\ell=4$
five generate at most eleven. Thus six irredundant
positions exist, generating at most $15$ or $14$
respectively. This contradicts Lemma~\ref{sixthree}
or~\ref{sixfour}.

\section{The two ranks where matroids occur}\label{bridgeproof}

Two bounds remain. Keep $b=\ell+1$ but now allow $\ell=2$.
They concern odd $b$ at $k=2b$, and even $b$ at $k=2b+1$.
Write $\spn T$ for the profile closure and $\cl T$ for
matroid closure. We will use two statements proved in
Section~\ref{matproof}.

\begin{theorem}\label{decomp}
Let $b\ge1$ and let $M$ have rank $b$ on $2b$ elements.
Suppose $M$ has no flat of size $b-1$. If $b$ is odd or
some $S\subseteq E$ satisfies $|S|>2\rk(S)$, there is a partition
$E=P\cup Q$ into $b$-sets and an integer $0\le p<b/2$ such that
\[
        \rk(X)=\min\{|X\cap P|,p\}+\min\{|X\cap Q|,b-p\}
        \qquad(X\subseteq E).
\]
If $|S|\le2\rk(S)$ for every $S\subseteq E$, then $b$ is even and
the complement of every basis is a basis.
\end{theorem}

\begin{theorem}\label{near}
Let $b=2r$ with $r\ge2$.
In a matroid of rank $b$ on $2b+1$ elements with
\[
                |S|\le2\rk(S)\qquad\text{whenever }\rk(S)<b,
\]
there is a flat of size $b-1$.
\end{theorem}

\begin{lemma}\label{bridge}
Suppose the profile satisfies~\eqref{cap}, no $(b-1)$-set is closed, and either
\begin{enumerate}
\item $k=2b$ and $h(E)>b-1$, or
\item $k=2b+1$, $\delta\ge1/3$ and $h(E)>b-1+2\delta$.
\end{enumerate}
The $b$-sets whose profile closures have size at least $2b$
are the bases of a matroid of rank $b$. All its flats are
closed for the profile, and each hyperplane has $h$-value
at most $b-1$.
\end{lemma}
\begin{proof}
Call a set large if its closure has size at least $2b$.
All others are small. Every small set has $h$-value at
most $b-1$, since a minimal generator of its closure has
size at most $b-1$ by Lemma~\ref{oneface}. Conversely
a large set has value at least $h(E)-(k-2b)\delta>b-1$.
A minimal generating set of $E$ therefore has at least
$b$ positions and any $b$ of them form a large set.
Every large $b$-set is irredundant.

Fix such a set $U$ and $T=U-i$ for $i\in U$. If
$|\spn U|=2b$, every small closed set containing $T$ omits $i$.
Its intersection with $\spn U$ therefore has trace $T$ on $U$
and equals $\spn T$ by Lemma~\ref{oneface}. As $k\le2b+1$,
at most one point lies outside $\spn U$, so these sets are nested. Otherwise
we are in case (2) and $\spn U=E$. Now
$h(T)\ge h(E)-1>b-2+2\delta$. If $T+x$ is small,
\[
               h(T+x)-h(T)<1-2\delta\le\delta .
\]
Adjoin all such $x$ to $T$ successively. By submodularity
each increase is less than $\delta$, so the value cannot
cross the gap from at most $b-1$ to greater than
$b-1+\delta$. The union stays small.

In either case there is a largest small closed set $L_T$
containing $T$. Now $T+x$ is large exactly when $x\notin L_T$.
Any other large $b$-set has a point outside $L_T$.
This gives basis exchange. Moreover $\cl T=L_T$ in the
resulting matroid. Every hyperplane occurs in this way
and every flat is an intersection of hyperplanes.
\end{proof}

\paragraph{A projection inequality.}
Let $U$ be a basis with $\spn U=E$, $A\subset U$ and
$F=\cl A\ne\varnothing$. Intersect the $j=b-|A|$
hyperplanes $\cl(U-i)$, $i\in U\om A$, starting with $E$.
This includes $A=\varnothing$ if $F$ is nonempty.
Their intersection is $F$ by the fundamental circuit
description of closure. Each successive union of the
preceding intersection with the next hyperplane contains
$U$, so submodularity decreases the value at each step by
at least $h(E)-b+1$. Thus~\eqref{cap} gives
\begin{equation}\label{bundle}
       j(h(E)-b+1)\le h(E)-h(F)\le (k-|F|)\delta.
\end{equation}

\paragraph{Odd $b=2r+1$ on $2b$ positions.}
If $h(E)\le b-1$ the desired bound is immediate.
Otherwise Lemma~\ref{bridge} gives a matroid with no flat
of size $b-1$. By Theorem~\ref{decomp} some $b$-point
flat has rank $p\le r$. Extend a basis of this flat to a
basis $U$. Then $\spn U=E$, and~\eqref{bundle} gives
$(r+1)(h(E)-b+1)\le b\delta$. Substituting~\eqref{cap},
\[
        \delta\le\frac{(2r-1)(r+1)}{4r^2+3r}.
\]
This includes $b=3$.

\paragraph{Even $b\ge4$ on $2b+1$ positions.}
Suppose $\delta>(b-2)/(2b-2)\ge1/3$. Then
$h(E)>b-1+2\delta$. Use Lemma~\ref{bridge} again.
Each hyperplane has at most $2b-2$ points since any
$2b-1$ positions have value at least $h(E)-2\delta$.
There are no loops. Indeed, at a basis use the $b$
deletion hyperplanes as in Lemma~\ref{oneface}. A loop
would lie in every row, each of size at most $b-1$,
contrary to Lemma~\ref{fkeq}.

There is at most one closed $2b$-set for the profile,
since two would intersect in a small closed $(2b-1)$-set.
For any nonempty proper matroid flat $F$ we can therefore
choose a basis $A$ of $F$ and extend it to a basis $U$
with $\spn U=E$. If there is a closed $2b$-set, require
its omitted point $z$ to belong to $U$. When $z\in F$
we can include it in $A$ by looplessness, and otherwise
$A+z$ is independent.
By~\eqref{bundle},
\[
       2(b-\rk F)\delta < (2b+1-|F|)\delta .
\]
Thus $|F|\le2\rk F$, also for every set of rank below $b$
by passing to its closure. Theorem~\ref{near} forces a
flat of size $b-1$, contradicting~\eqref{forbid}.
This proves the last bound in Theorem~\ref{values}.

\section{The missing flat size}\label{matproof}

The proofs have a common starting point. In the absence of a flat
of size $b-1$ we construct a function on $b$-sets that is one on
all bases and sums to zero over the $b$-sets containing any given
$(b-1)$-set. On $2b$ points it takes opposite values on complementary
$b$-sets when $b$ is odd, ruling out two disjoint bases.
On $2b+1$ points we use a different consequence of the same
identity. Each disjoint pair of bases imposes an equation on
hyperplane sizes. Rotating a basis inside a deletion hyperplane
will force the denominators in this equation to be equal.

\subsection{A signed weight on the flats}\label{weights}

We use standard finite matroid terminology as in~\cite{oxley}.
Write $A+x$ and $A-x$ for adjoining and deleting a single element.
The rank of the matroid in this section is $b\ge1$. Its ground set
has at least $2b$ elements. Suppose no flat has size $b-1$.

Define $w(E)=1$. In decreasing order of size, for every proper
flat $F$ of size at least $b$, put
\begin{equation}\label{weight}
      w(F)=-\frac{1}{|F|-b+1}
                  \sum_{x\in E\om F}w(\cl(F+x)).
\end{equation}
Every term on the right is already defined. For $|A|=b$ put
$f(A)=w(\cl A)$. In particular $f$ is one on bases.

\begin{lemma}\label{harmonic}
For every $(b-1)$-set $T$ we have
\[
                   \sum_{x\in E\om T} f(T+x)=0.
\]
For every $b$-set $A$ we have
\begin{equation}\label{complement}
                   \sum_{\substack{B\subseteq E\om A\\|B|=b}} f(B)
                           =(-1)^b f(A).
\end{equation}
\end{lemma}
\begin{proof}
The flat $F=\cl T$ is proper by rank and has size at least $b$.
There are $|F|-b+1$ extensions by points of $F$, each of
weight $w(F)$. The remaining extensions give the sum
in~\eqref{weight}. This proves the first assertion.

Consequently for $|S|<b$, the sum of $f(B)$ over the $b$-sets
containing $S$ vanishes, by summing the first assertion over all
$T\supseteq S$ of size $b-1$ and dividing by $b-|S|$.
Inclusion-exclusion over the elements of $A$ gives
\eqref{complement}, since the only nonzero contribution can come
from $S=A$.
\end{proof}

The cancellation in the first assertion is the usual harmonicity
condition for coefficients of a homogeneous multilinear polynomial
on a slice of the Boolean cube, see~\cite{filmus}. The recursion
\eqref{weight} supplies such coefficients with a prescribed
value on every basis. It also works for an arbitrary closure operator
provided no $(b-1)$-set is closed or generates the whole set.

\subsection{Two elementary counts}\label{counts}

At a basis $A$ write
\[
    H_i=\cl(A-i),\quad D_i=H_i\om A \quad (i\in A),\qquad
    d_i=|D_i|,\quad q_y=|\{i\in A:y\in D_i\}|\quad(y\notin A).
\]
A point $y$ outside $A$ can replace $i$ in $A$ precisely when
$y\notin D_i$. Thus the fundamental circuit of $y$ has size
$b+1-q_y$. Also $|H_i|=b-1+d_i$.

Lemma~\ref{fkeq} applies to these rows.
The row hypothesis holds, since intersecting the $j$
corresponding hyperplanes gives a flat consisting of the $b-j$
remaining basis points and the common extras. In particular, if
$|E|=2b$ and a hyperplane $H$ contains a circuit $C$, then
\begin{equation}\label{circuit}
                          |H|+|C|=2b.
\end{equation}
Indeed, extend $C-y$ for $y\in C$ to a basis of $H$ and add
a point $i$ outside $H$. The row at $i$ contains $y$ and
$d_i=q_y=b+1-|C|$.

\begin{lemma}\label{tracemat}
Let a family of blocks on $v$ points contain each $a$-set
in exactly one block, where $a\ge1$. If every block has size
at least $a+1$, then any proper block $L$ satisfies
$v\ge |L|+a+1$.
\end{lemma}
\begin{proof}
Fix $a$ points of $L$ and a point $x$ outside $L$. Replace
each of the $a$ chosen points in turn by $x$. Each resulting
set lies in a block meeting $L$ in exactly the retained $a-1$
points. Those blocks are distinct and each requires a further
point outside $L+x$. The further points must be distinct, since
otherwise two blocks would share at least $a$ points.
\end{proof}

\subsection{The decomposition on twice the rank}

We give the two-set form of Edmonds' matroid partition
theorem~\cite{edmonds} with its short exchange argument.

\begin{lemma}\label{pack}
If $|X|\le2\rk(X)$ for every $X\subseteq E$, then $E$ is the
disjoint union of two independent sets.
\end{lemma}
\begin{proof}
Take disjoint independent sets of maximum total size. Starting
with this pair, allow swaps of an uncovered element for one
member of either set, preserving independence. Let $S$ be the
set of elements uncovered in at least one reachable pair.

At each reachable pair, each uncovered element $x$ is spanned
by either independent set individually, by maximality. Every
member of its fundamental circuit with that set belongs to $S$,
by the possible swaps. Thus $x$ is spanned by the intersection
of that set with $S$. Each swap preserves the span of the
intersection by inserting a point in that span while preserving
both size and independence. Consequently each
of the two original intersections spans $S$. If the original pair
left a point uncovered, $S$ has at least $2\rk(S)+1$ points.
\end{proof}

\begin{proof}[Proof of Theorem~\ref{decomp}]
First suppose $|S|\le2\rk(S)$ for every subset. Lemma~\ref{pack}
gives two complementary bases, so~\eqref{complement} forces $b$
even. Hence $f$ is one on the complement of every basis.
Starting from a basis whose complement is also a basis, make a
single basis exchange. The new complement has rank at least
$b-1$. If its rank were $b-1$ it would span a hyperplane, whose
weight is negative by~\eqref{weight}. Thus it is a basis.
Any basis can be reached by exchanges, since at each step we can
exchange a point outside the target basis for one in it.
This proves the second assertion.

It remains to consider a set with more than twice its rank
in elements. Pass to its closure $F$. Call $|F|-2\rk(F)$ its excess.
The flat $F$ has positive excess and is proper since $|E|=2b$.

We induct on $b$, proving the positive-excess assertion.
If there is a loop then every hyperplane has size $2b-1$
by~\eqref{circuit}. At any basis the $b$ deletion hyperplanes
each omit just the corresponding basis element. Their intersection
consists of the $b$ other points, all loops. This gives $p=0$.
It settles $b=1$ as well, since the empty set is then not closed.

Assume there are no loops. Take a circuit $C\subseteq F$ of
size $g\ge2$ and a hyperplane $H$ containing $F$. Put $h=b-g$.
The matroid obtained by restricting to $H$ and contracting $C$
has rank $h$ and size $2h$, by~\eqref{circuit}. No flat of this
minor has size $h-1$, since adjoining $C$ would lift it to a flat
of $M$ of size $b-1$. Also, the image $F\om C$ of $F$ has excess
at least $g-1$, since its size drops by $g$ and its rank by $g-1$.
In particular $h>0$.

By induction the minor is a direct sum of two uniform matroids
of ranks $p$ and $a$ on $h$-sets $P$ and $Q$, with $p+a=h$ and
$p<a$. In such a sum every flat has excess at most $h-2p=a-p$.
Indeed its part in each summand is either the whole summand or
an independent set. Therefore
\begin{equation}\label{charge}
                         g-1\le a-p .
\end{equation}

\paragraph{The smaller summand has rank zero.}
Let $N=M/C$. Its ground set has $2h+g$ points, its rank is $h+1$,
and all its hyperplanes have size $2h$ by~\eqref{circuit}.
The set $P$ is a flat of $N$, since it is a flat in a restriction
to a hyperplane. Every hyperplane of $N$ through $P$, considered
as a restriction, satisfies the same hypotheses as the preceding
minor, with the positive-excess flat $P$. Thus each splits by
induction. In any such splitting the only $h$-point flats are
whole summands, since a flat omitting a point of each has size at
most $h-2$. It follows that $P$ is again the rank $p$ summand,
and the other one is uniform of rank $a$.

If $p>0$, in $N/P$ every hyperplane has size $h>a$ and
induces a uniform matroid of rank $a$. Every $a$-set belongs to
exactly one hyperplane, since it is contained in one by rank,
and in that one it is independent. These hyperplanes are proper
blocks on $h+g$ points. Lemma~\ref{tracemat} gives $g\ge a+1$,
contradicting~\eqref{charge}. Thus $p=0$.

\paragraph{Returning to the original matroid.}
The loops of $N$ are precisely $P$, as can be seen in its
restriction to $H\om C$. Thus $K=\cl_M C$ has size $g+h=b$.
It has rank $g-1$, and $g-1\le h$ by~\eqref{charge}.
Every circuit of $K$ has size $g$ by~\eqref{circuit}, using $H$.
Hence $M|K$ is uniform. The contraction $M/K$ is also uniform.
Indeed, its rank is $d=b+1-g$, and~\eqref{circuit} gives
exactly $d-1$ points in each of its hyperplanes.

Fix $g-2$ points $A$ of $K$. For any $d$-set $S$ outside $K$,
$A\cup S$ is independent and spans a hyperplane meeting $K$
exactly in $A$, since adding any further point of $K$ gives a
basis by the two uniformities. Since every hyperplane has size at least $b$, the trace
outside $K$ has size at least $d+1$.
These traces cover the $d$-sets outside $K$ exactly once.
If any trace were proper, Lemma~\ref{tracemat} would give
$b\ge 2d+2$, whereas $g-1\le h$ gives $2d\ge b+1$.
Thus each trace is the full complement of $K$.

Choose a basis with $g-1$ points in $K$ and $d$ outside it.
All its deletion hyperplanes omitting a point of $K$ contain
the complement of $K$, by the preceding paragraph. Their
intersection is the span of the $d$ outside basis points, by
the fundamental circuit description of span. The complement
of $K$ therefore has rank $d$. Its rank and that of $K$ add
to $b$, so $M$ is the required direct sum.
\end{proof}

\subsection{One point beyond twice the rank}\label{oddmat}

Here $b=2r$ is even, $r\ge2$, $|E|=2b+1$ and
$|S|\le 2\rk(S)$ for all $S$ of rank less than $b$.
Suppose no flat has size $b-1$. Every hyperplane has size
between $b$ and $2b-2$. For a hyperplane of size $b-1+d$
its weight in~\eqref{weight} is
\begin{equation}\label{planevalue}
                        1-\frac{b+2}{d}.
\end{equation}

Fix a basis $A$, put $W=E\om A$, and keep $H_i,D_i,d_i,q_y$
from Section~\ref{counts}. Let
\[
     m_y=\sum_{i\in A:\,y\in D_i}\frac1{d_i}\qquad(y\in W).
\]
Each $m_y$ is at most one by Lemma~\ref{fkeq}, and equality
requires $d_i=q_y$ throughout this sum. The total mass is $b$.

\begin{lemma}\label{mass}
For $y\in W$ we have
\[
                   f(W-y)= b+1-(b+2)m_y\ge -1 .
\]
\end{lemma}
\begin{proof}
Since $b$ is even,~\eqref{complement} expresses $f(W-y)$
as the sum of the weights of $A$ and the $b$ sets $A-i+y$
for $i\in A$. Each contributes one except when $y\in D_i$,
in which case $A-i+y$ spans $H_i$. Apply~\eqref{planevalue}.
\end{proof}

Call $y\in W$ \emph{active} at $A$ if $W-y$ is a basis.
To find such a basis, delete an arbitrary point and apply
Lemma~\ref{pack} to the remaining $2b$ points.
For any such basis, $W$ has a unique circuit and the active
points are precisely the elements of that circuit.

For every active $y$ at every basis $A$,
\begin{equation}\label{reciprocal}
         \sum_{i\in A:\, y\in D_i}\frac1{d_i}=\frac{r}{r+1},
         \qquad r+1\le d_i\le 2r-1\quad(y\in D_i).
\end{equation}
The sum follows from Lemma~\ref{mass} since $f(W-y)=1$.
For any term in it apply the same lemma at the basis $W-y$,
using the outside point $i$. This gives
$1-(b+2)/d_i=f(A-i+y)\ge-1$, proving the lower bound on $d_i$.
The upper bound follows from $|H_i|\le2b-2$.

For an inactive $y$ when $W$ spans, $W-y$ has rank $b-1$.
Write $e_y=|\cl(W-y)|-b+1\le b-1$. By the same calculation
\begin{equation}\label{inactive}
                 m_y=\frac{r}{r+1}+\frac1{e_y}.
\end{equation}
For the rest of the proof all incidence counts refer to a fixed
basis unless a change of basis is specified.

\begin{lemma}\label{fraction}
At every basis, each active $y$ has $q_y=r$ and every row
containing $y$ has size $r+1$.
\end{lemma}
\begin{proof}
By~\eqref{reciprocal} it suffices to exclude an active column of
degree greater than $r$. We first show that such a column cannot
have maximum degree. Write $k$ for its degree and $I$ for the
$k$ incident rows. If the degree is maximum, then
\[
               \sum_{i\in I}(d_i-k)\le k .
\]
Indeed let each nonempty column distribute one unit equally among
its rows. Each row receives at least one by
Lemma~\ref{fkeq}, and row $i\in I$ receives at least $d_i/k$.
There are only $b+1$ columns for $b$ rows. On the other hand,
$\sum_{i\in I}(d_i-k)/d_i=k/(r+1)$ by~\eqref{reciprocal}.
Since $d_i\ge k$ and at least one term is positive, the sum of
$d_i-k$ is strictly greater than $k^2/(r+1)\ge k$.

Thus in a counterexample, $W$ spans and a column of maximum
degree is inactive. Fix such a column $y$ of degree $q\ge r+2$. From now on put $I=\{i:y\in D_i\}$ and
$\delta_i=d_i-q$ for $i\in I$. We have $\delta_i\ge0$ by Lemma~\ref{fkeq}
and, by~\eqref{inactive},
\begin{equation}\label{rowbudget}
 \sum_{i\in I}\delta_i
 \le (b-1)\sum_{i\in I}\frac{\delta_i}{d_i}
 = (b-1)q\left(\frac1{r+1}-\frac1{e_y}\right)
 \le q\left(1-\frac3{r+1}\right).
\end{equation}
Call a row in $I$ tight if $\delta_i=0$. There are at least three
tight rows. Set $h=q-1$ and $g=b-h$. Thus $h\ge g+2$ and
$g\ge2$ since $q\le b-1$.

\paragraph{The square at a tight row.}
Fix a tight $i$ and put
\[
  B=I-i,\qquad S=D_i-y,\qquad Z=W\om D_i .
\]
The first two sets have size $h$ and $|Z|=g$. On rows $j\in B$
write
\[
 R_j=D_j\cap S,\qquad U_j=S\om R_j,\qquad V_j=D_j\om D_i,
     \qquad |V_j|=|U_j|+\delta_j.
\]
The rows $R_j$ on $S$ satisfy Lemma~\ref{fkeq}, by restoring
row $i$ and column $y$. In particular every row is nonempty
and at each incidence the row size equals the column degree.
Thus rows of different sizes are disjoint.

For $j\in B$ put $L_{ij}=\cl(A\om\{i,j\})=H_i\cap H_j$.
The differences $H\om L_{ij}$, over the hyperplanes containing
$L_{ij}$, partition $E\om L_{ij}$. The part in $H_i$ has size
$p_j=1+|U_j|$. Every other part has size at least $p_j$.
Indeed take $x$ in that part and use the basis $A-i+x$
(which is $A$ itself for $x=i$).
The fundamental circuit of $y$ is unchanged, since it avoids
$i$, so the column still has degree $q$ and belongs to the
row at $j$. Hence the hyperplane $\cl(L_{ij}+x)$ has size at
least $b-1+q=|H_i|$. These other parts partition $Z\cup\{i\}$.
In particular
\begin{equation}\label{outerrule}
                  2p_j>g+1\quad\Longrightarrow\quad V_j=Z.
\end{equation}
Some $j\in B$ has $V_j\ne Z$. Otherwise the intersection of
the $H_j$ for $j\in B$, which is $\cl(A\om B)$, would contain
$A\om B$, $y$ and $Z$, at least $2g+1$ points at rank $g$.
Fix such a $j$. By~\eqref{outerrule}, $a=|R_j|>h/2$.

\paragraph{A change of basis.}
For distinct $j,l\in B$ and $x\in U_j\cap U_l$ use $A-l+x$.
This keeps $H_i$ and the fundamental circuit of $y$, and
the square at $i$ now has columns $S-x+l$. The row at $x$ is
$R_l$. The new hyperplane at $j$ is
$G=\cl((A\om\{j,l\})+x)$. It meets both $H_j$ and $H_l$
in $H_j\cap H_l$, since all three are distinct hyperplanes
through the same rank-$(b-2)$ flat. In particular $l\notin G$.
The new row at $j$ therefore contains $R_j\cap R_l$ and can have
additional points only in $(U_j\cap U_l)-x$. This observation
applies to any two rows of the square.

Suppose $|R_l|\ne a$. By disjointness $|R_l|\le h-a<h/2$,
so~\eqref{outerrule} gives $V_l=Z$. If $U_j\cap U_l$ contains
an $x$, the new row at $j$ has size at most $h-a-1<h/2$.
Applying~\eqref{outerrule} in the changed basis gives $Z\subseteq G$.
This is impossible since $G\cap H_l\subseteq H_j$ and
$V_j\ne Z$. Thus $R_l=S\om R_j$.

If any such $l$ exists, all rows equal either $R_j$ or its
complement, with respective multiplicities $a$ and $u=h-a$
by the column degrees. Each of the $u$ smaller rows contains
all exterior columns in its original row $D_l$. Each of the
$a$ larger rows $j'$ contains $u+\delta_{j'}$ exterior columns.
If $w\in Z$ occurs in $t$ larger rows and $j'$ is one of them,
apply the incidence inequality to the other rows through $w$
on $D_{j'}-w$. Column $y$ belongs to at least $u+t-1$ such rows
and occurs in a smaller row, whose restriction has size $u+\delta_{j'}$.
Hence $t\le1+\delta_{j'}$. Summing over exterior columns yields
\[
             a+(u-1)\sum_{j'}\frac1{1+\delta_{j'}}\le g ,
\]
where the sum is over the larger rows. Since $g\le a+u-2$
we must have $u\ge2$ and $a\ge3$. The inequality
$1/(1+x)\ge(5-x)/9$ for $x\ge0$, together with
$\sum_{j'} \delta_{j'}\le h<2a$ by~\eqref{rowbudget}, makes the sum
greater than $a/3\ge1$, a contradiction.

\paragraph{The common row size.}
We have proved that the square has constant row size $a$, hence
constant column degree $a$ by the incidence equality and counting.
Write $m=h-a$. If $m=0$, the intersection of all hyperplanes
indexed by $I$ contains $A\om I$ and $D_i$, at least $b$ points
at rank $g-1<b/2$. Thus $m\ge1$. Also $2(m+1)\le g+1$,
so $h\ge2m+3$. The same argument works at every tight row.
The value of $m$ is the same there, since for two tight rows
$i,j$ it equals $|D_i\om D_j|=|D_j\om D_i|$.

Suppose $m\ge2$. Write $t=|U_j\cap U_l|$ for distinct
$j,l\in B$. If $t>0$, the change of basis above leaves the
two new rows meeting in at least $|R_j\cap R_l|\ge2a-h>0$
points. They therefore both have size $a$. Hence
\[
             a\le |R_j\cap R_l|+t-1=h-2m+2t-1,
                    \qquad 2t\ge m+1 .
\]
Intersection of the $U_j$ is consequently transitive.
Each class has size at most $1+2m(m-1)/(m+1)$ by counting
intersections with one $U_j$, since each column occurs in $m$
sets. The integer bound is at most $2m-2$.

Choose distinct tight rows $j,j'\in B$. For $l$ outside the
class of $j$, the difference $D_j\om D_l$ already contains
$U_l$ and has size $m$ by the square at $j$. Thus $V_j\subseteq V_l$.
If $j,j'$ are in different classes, $V_j=V_{j'}$ is contained in
every $V_l$, $l\in B$. A point of $V_j$ in the square at $j$
would then be absent only from row $i$, whereas each column is
absent from $m\ge2$ rows. So $j,j'$ are in the same class.
Now
\[
   |V_j\om V_{j'}|=|U_j\cap U_{j'}|\ge(m+1)/2
\]
by subtracting the contribution from $S$ in $|D_j\om D_{j'}|=m$.
Every row $l$ outside their class has $V_l\supseteq V_j\cup V_{j'}$.
It follows that
\[
   \sum_{l\in B}\delta_l \ \ge\
       (h-2m+2)\lceil(m+1)/2\rceil\ \ge\ h+1=q ,
\]
contrary to~\eqref{rowbudget}. The last inequality follows at
$h=2m+3$ by considering $m=2$ separately, and only strengthens
as $h$ increases.

\paragraph{Singleton complements.}
It remains that $m=1$, so the $U_j$ are distinct singletons.
Intersecting $H_i$ with the hyperplanes $H_j$ for $j$ in a set
$J\subseteq B$ leaves exactly $g+2(h-|J|)$ points, since each
$j$ removes itself and its singleton. If $h$ were odd, taking
$|J|=(h+1)/2$ would give $b-1$ points. Thus $h$ and $g$ are even.

For each $j\in B$ take the partition of $Z\cup\{i\}$ given by
the hyperplanes through $L_{ij}$ other than $H_i$. Start with
the odd set $Z\cup\{i\}$ and no chosen indices. While an unused
partition splits the current set, choose its index and retain
an odd part of the split. Each step removes at least two points,
so at most $g/2$ indices are chosen. If $d$ points remain, add
arbitrary further indices until $|J|=(h+1+d)/2$.
This positive integer is between $g/2$ and $h$ since $1\le d\le g+1$
and $h\ge g+2$. For each index in $J$ choose the hyperplane
whose part contains the remaining points. Their common points
outside $H_i$ are exactly these $d$ points. Inside $H_i$ their
intersection again has size $g+2(h-|J|)$. The resulting flat
has $b-1$ points, the final contradiction.
\end{proof}

\begin{proof}[Proof of Theorem~\ref{near}]
Take a basis $A$ with an active point and let $C$ be the unique
circuit of $W$. At the basis $W-x$ with $x\in C$, the point
$x$ is again active since the complementary set after its
removal is $A$. Its fundamental circuit there is $C$.
Lemma~\ref{fraction} therefore gives $|C|=b+1-r=r+1$.

The total deficit $\sum_{y\in W}(1-m_y)$ is one. The $r+1$
active points account for all of it by~\eqref{reciprocal}.
Hence at each inactive point $y$, every incident row has
size $q_y$.

There must be an inactive $y$ in some row that meets $C$.
Otherwise every row meeting $C$ equals $C$ by Lemma~\ref{fraction},
and there are $r$ such rows. Intersect the corresponding
hyperplanes. This intersection is spanned by the $r$ remaining
basis points, yet it contains those points and all of $C$,
contradicting the size bound for proper flats.

Fix such a $y$. We have $q_y=r+1$. The flat $H=\cl(W-y)$
is a hyperplane. For any $x\in C$, the set $W-x-y$ spans $H$
since $C$ is a circuit and $y\notin C$. At the basis $W-x$
the row at $y$ therefore contains the active point $x$, so
$|H|=b-1+(r+1)=3r$. As $H\cap W=W-y$, we have $|A\cap H|=r$.

Of the $r+1$ rows containing $y$ choose one indexed by
$i\notin H$. Its size is $r+1$ and it contains $y$, so
it misses some $x\in C$. Then $A'=A-i+x$ is a basis, and
$y$ is active there since $W-x-y+i$ is a basis.
But the fundamental circuit of $y$ at $A$ avoids $i$, hence
is unchanged at $A'$. Its column still has size $r+1$,
contradicting Lemma~\ref{fraction} at $A'$.
\end{proof}

\section{Even uniformity and an odd forbidden intersection}\label{tower}

We now remove the logarithm in one family. This step
uses a packing of actual edges in addition to the ranks
that give the exponent. It exploits the same parity
phenomenon as the paired spaces of Section~\ref{witnesses}.

\begin{theorem}\label{pairsupper}
Let $s\ge3$ be odd and $h\ge s$. Then
\[
                   g_{\{s\}}(n,2h)=O_{h,s}(n^{s/(2s-1)}).
\]
\end{theorem}

The basic idea is to take $h$ disjoint pairs from a matching.
Within one matching intersections are even. To control
intersections across matchings, we index them by affine
functions. When each common vertex lies at a different site, $s$ such
sites determine the function. A set avoiding all the edges may concentrate on
lower-dimensional flats where this test fails. We repeat the
test in a new set of coordinates on each such flat. The same
pairs are available at several stages, so we must decide in
advance which stage may use each pair.

\subsection{Domains and sites}

Take a large power of two $t$ and set
\[
       q=t^{4s},\qquad b=t^{4(s-1)},\qquad M=q^{s-1}=b^s.
\]
Use $s$ projections $\pi_i$ of the product
\[
       W=\prod_{i=0}^{s-1}\mathbb F_{p_i}^{\,s-1},
       \qquad p_0=q,\quad p_i=b\quad(1\le i<s).
\]
Start with the whole product. At step $j=0,\ldots,s-1$ cut
the current domain by an affine hyperplane in any projection
$i\le j$, requiring the intersection to be nonempty and proper.
A domain at depth $j$ has passed the first $j$ cuts. Thus
projection $j$ is unrestricted at the beginning of step $j$.
Each domain is a product of affine flats and a cut divides
its size by $p_i$. For a domain $D$ of depth $1\le j\le s$,
\begin{equation}\label{domainbounds}
           q^{-j}\le |D|/|W|\le (q b^{j-1})^{-1}.
\end{equation}
In particular any domain of depth $j<s$ is larger than any
domain of depth $j+1$, since $q b^j>q^j$.

Use $M$ sites. Choose a map $u$ from the sites to $W$.
Sites with identical images still count separately.
For $0\le j\le s$ put
\[
       z_0=q^s,\qquad z_j=b^{s+1-j}\quad (j\ge1).
\]
Thus $p_j z_{j+1}=z_j$ for $j<s$. We may choose $u$ so that,
simultaneously for every domain of depth $j$,
\begin{equation}\label{samplebounds}
 |u^{-1}(D)|\le
 \begin{cases}
       2t z_j/q & j<s,\\
       C_s      & j=s .
 \end{cases}
\end{equation}
Indeed choose all images independently and uniformly.
At positive depth the mean count is at most $z_j/q$
by~\eqref{domainbounds}, and this is also true at depth zero.
If $j<s$ then $z_j/q\ge1$, and at $j=s$ it is $t^{-4}$.
For a binomial variable of mean $\mu$, the probability of
at least $a\ge1$ successes is at most $(\mathrm e\mu/a)^a$
for integral $a$, by counting successful $a$-sets.
The number of domains is at most $(1+s q^s)^s$.
These estimates give~\eqref{samplebounds} for large $t$
and a sufficiently large fixed $C_s$.

For a domain $D$ at depth $j<s$, call a selection of $h$ sites
in $u^{-1}(D)$ \emph{spanning} if in each projection $i\le j$
the images of any $s$ of them affinely span $\pi_i D$.

\begin{lemma}\label{spanning}
A set of sites in $u^{-1}(D)$ containing no spanning selection
is covered by the preimages of at most
$(j+1)\sum_{d=0}^{s-1}\binom{h-1}{d}$ domains obtained by
one more cut.
\end{lemma}
\begin{proof}
Choose a maximal subset $Y$ of the given sites such that, in
each projection $i\le j$, every choice of at most
$\dim(\pi_i D)+1$ sites has affinely independent images.
Since $\dim(\pi_i D)+1\le s\le h$, we have $|Y|<h$.

For each projection and each nonempty subset of $Y$ whose
images do not span $\pi_i D$, choose one proper hyperplane
cut containing their affine span. Each such subset has size
$d$ with $1\le d<s$, giving the stated upper bound. Every site outside
$Y$ fails the independence test in some projection, so its
image belongs to one of these spans. The singletons in $Y$
are covered too, since projection $j$ has dimension $s-1>0$.
\end{proof}

\subsection{Matchings and edges}

Above each site $x$ put vertices with coordinates
\[
          (y_0,\ldots,y_{s-1},a),\qquad
          y_i\in\mathbb F_{p_i},\quad 1\le a\le b/4 .
\]
We have $z_0/4$ vertices per site and $q^{2s-1}/4$ in all.
Fixing the first $j$ field coordinates at a site leaves $z_j/4$
vertices. A \emph{region} at depth $j$ consists of the sites
over a domain $D$ of that depth with the first $j$ coordinates
prescribed at each such site. The prescriptions may differ
between sites.

Assign every pair of vertices at a site independently to one
level, with probability $1/t$ for each $j=1,\ldots,s-1$ and
the remaining probability for $j=0$. At level $j$ use only
pairs agreeing in $y_0,\ldots,y_j$. These pairs lie in groups
of $z_{j+1}/4$ vertices, each group specified by the site and
this prefix. Equip all pairs of each such group with a uniform
proper edge coloring from a palette of $z_{j+1}$ colors,
independently across groups and levels and independently
of the level assignments. Such colorings exist
by the greedy algorithm. The groups, level assignments and
colorings are common to all regions.

Identify the palette at $j$ with $z_{j+1}$ distinct slopes in
$\mathbb F_{p_j}^{\,s-1}$. This is possible since
$z_{j+1}\le p_j^{s-1}$. Adjoining all intercepts gives $z_j$
affine functions $f$ on the fresh projection. In any region
at depth $j<s$, for any such $f$, take a spanning selection of
$h$ sites. At each take one pair in the region assigned to
level $j$, of color the slope of $f$, with
\[
                         y_j=f(\pi_j u(x)).
\]
Every union so obtained is an edge.

At the same level, two pairs of one color are equal or
disjoint. Indeed, a vertex in common places them in the
same group, where the coloring is proper. Thus two edges
of one level and color meet evenly, which rules out odd $s$.
In every other case there is at most one common vertex per
site, since a shared pair fixes its level and color. At the
same level, $s$ such vertices would make the two functions
agree on a spanning set in the fresh projection, forcing equal
slopes. Finally suppose the levels are $j<j'$.
For $s$ common sites, the first $j+1$ cuts on any path to
the later region would all hold throughout the earlier domain.
Indeed each of these equations is in a projection $i\le j$,
and its solutions include a spanning set of the corresponding
flat. This would put a depth-$j$ domain inside a depth-$(j+1)$
domain. This contradicts~\eqref{domainbounds} for $j\ge1$
and properness of the first cut for $j=0$.

\subsection{The size of an independent set}

\begin{proof}[Completion of the proof of Theorem~\ref{pairsupper}]
We bound the number of vertices of an independent set $I$ in
any region of depth $j$ by $A_j z_j$, with constants depending
only on $s,h$. At depth $s$ this follows from the number of
sites in~\eqref{samplebounds}. Consider a region of depth $j<s$
and replace $I$ by its intersection with that region.

For each function $f$, call a site active if it supplies a
suitable pair from $I$ for $f$. These sites contain no spanning
selection. By Lemma~\ref{spanning}, for each $f$ we can record
at most $L=s\sum_{d=0}^{s-1}\binom{h-1}{d}$ further cuts covering all its active sites.
Call the resulting choices a table. At a group $G$ in the
region let $\mathcal L_G$ consist of the colors for which the
site of $G$ lies in one of the recorded subdomains for the
corresponding function. Here the prescribed $y_j$ of $G$
determines the intercept for each slope. Thus every pair of
$I$ in $G$ assigned to this level has its color in $\mathcal L_G$.

Suppose the desired bound holds in all regions of depth $j+1$.
Then
\begin{equation}\label{sumlists}
    \sum_G |\mathcal L_G|\,|I\cap G|
             \le z_j L A_{j+1}z_{j+1}.
\end{equation}
Indeed each function, together with each of its cuts and
the prescription of $y_j$ by the function, gives one such
region. Hence groups with $|\mathcal L_G|>z_{j+1}/4$ account
for at most $4 L A_{j+1}z_j$ vertices.

For the other groups we use a single union bound, with $u$
fixed. Consider any level $j$, domain, table and $A z_j$
vertices in groups with $|\mathcal L_G|\le z_{j+1}/4$.
Among these vertices, consider every within-group pair
assigned to level $j$. The bad event is that all these
pairs have listed colors. We can avoid every such event
for a sufficiently large integer $A$.
At a given level the number of choices is at most
\[
                 \exp\{O_{s,h}((1+A)z_j\log t)\}.
\]
There are polynomially many cuts and domains, and the vertex
set has polynomial size in $t$. No factor for the earlier
coordinate prescriptions is needed. Each proposed vertex
already specifies its prefix. We need only check sets having
one earlier prefix per site in the domain.

For a group with list size $a$ and palette size $m=z_{j+1}$,
the probability that each of $d$ prescribed pairs assigned
to the level has a listed color, conditional on their assignment,
is at most $(2a/m)^d$. Expose their colors one at a time.
Given all the other colors, the current pair is uniform
on at least $m-2(m/4-2)\ge m/2$ choices. Averaging over
unexposed colors preserves the bound $2a/m$ at each step.
Averaging over assignments gives a cost at most
$1-\rho+\rho(2a/m)$ per tested pair, where $\rho$ is the
probability of assignment to level $j$. The product bound
holds also across groups.

In the following counts $v$ vertices in at most $w$ groups
give at least $v^2/(4w)$ pairs whenever $v\ge 2w$, by
Cauchy--Schwarz. For $j\ge1$ the number of groups is at most
$2t z_j b/q=2z_j/t^3$. Thus the proposed set
contains $\Omega(A^2 z_j t^3)$ within-group pairs.
Each costs at most $1-1/(2t)$, beating the union bound.
At level zero there are $z_0$ groups. Each recorded subdomain
contains at most $2t z_1/q$ sites by~\eqref{samplebounds},
so $\sum_G|\mathcal L_G|\le 2t L z_0 z_1/q$.
Consequently at most $4t^2 L z_0/q$ groups have list size
greater than $z_1/(2t)$. If at least half the proposed vertices
lie there, they give $\Omega_{s,h}(A^2 z_0 q/t^2)$ pairs,
each costing at most $3/4$ for large $t$. Otherwise
$\Omega(A^2 z_0)$ pairs in the shorter lists each cost at most
$s/t$. In this last case the quadratic dependence on $A$
beats the linear dependence in the count of proposals.
This proves the simultaneous assertion for large $A$ and then
large $t$.

We may thus take $A_j=A+4 L A_{j+1}$. At level zero this
gives $O_{h,s}(q^s)$, as required. The orders $q^{2s-1}/4$
for consecutive powers of two $t$ have bounded ratio, so
restriction supplies the examples at all large orders.
\end{proof}

\section{Why the interval hypothesis matters}\label{noninterval}

Even the suprema can differ once there is a gap in the
forbidden list. We use the characteristic-two obstruction
of the non-Fano configuration. For characteristic-dependent
rank inequalities in network coding see~\cite[Section~8.2]{nonfano}.
We give a short proof for the rank optimization here.

\begin{proposition}\label{fieldgap}
Let $q$ be an odd prime power, $k=q^2+q+1$, and let the
only allowed proper intersection sizes be $0,1,q+1$.
Then
\[
     \rho_2\le\frac{5}{3(k-1)}<
     \frac{2}{k-1}=\rho_{\rm E}=\rho_{\rm P}.
\]
In particular at $k=13$ the two bounds are $5/36$ and $1/6$.
\end{proposition}
\begin{proof}
A chain of strict closures has at most three steps.
Starting at the empty set and adding one outside point at each
step gives $h(E)\le3$. The points of the projective plane
over $\mathbb F_q$ attain this bound and slope $2/(k-1)$.
A line has $q+1$ points and rank two. Every set not contained
in a line has rank three. This rank is entropic by taking a uniform linear
functional and using logarithms to base $q$.

In a binary representation let $R$ be the dimension of the
sum and $d$ the dimension at each position. For $R\le2d$ the
full set gives $\rho(h)\le1/(k-1)$. Thus assume $R>2d$.
A singleton is closed, since otherwise it would generate at
least $q+1$ points and one further position would suffice.
Each pair then spans a closed $(q+1)$-set, called
a line. We have a projective plane. Indeed every pair
determines one line, there are $q+1$ lines through each
point and $k$ lines altogether, and the other $q(q+1)$
lines meeting a given line exhaust the list. Every
noncollinear triple generates everything.

There are four points $A,B,C,D$ with no three collinear
whose diagonal points
\[
           X=AB\cap CD,\quad Y=AC\cap BD,\quad Z=AD\cap BC
\]
are noncollinear. To see this, remove a line at infinity and
choose three of its points as the horizontal, vertical and
third directions. Fix two vertical lines. From the first to
the second, the lines of the third direction induce a permutation
$\pi$ of the $q$ horizontal rows. It has no fixed point.
As $q$ is odd, some $j$ has $\pi^2(j)\ne j$.
Take $A,B$ in row $j$ and $C,D$ in row $\pi(j)$ in the two
columns in order. Then $X,Y$ are at infinity, whereas
$AD$ and $BC$ have different directions, proving the claim.

Use the same letters for the corresponding spaces. Let $K$
be the kernel of the sum map from the external direct sum
$A\oplus B\oplus C\oplus D$ to the ambient span.
Then $\dim K=4d-R$. For $(a,b,c,d')\in K$ consider the maps
\[
               a+b,\qquad a+c,\qquad a+d'.
\]
Their images contain $X,Y,Z$, respectively. For example,
any element of $X$ can be expressed both as $a+b$ and as
$c+d'$, giving a vector in $K$ in characteristic two.
In that characteristic the third map is the sum of the
first two. Thus $X+Y+Z$ lies in the sum of the first two
images. Noncollinearity gives
\[
                    R\le2\dim K=2(4d-R).
\]
It follows that $R/d\le8/3$. Testing the full set of positions
now gives the stated bound.
\end{proof}

\subsection{A strict gap between polymatroids and entropy}\label{two13}

There is a second failure on thirteen positions. This time
the allowed size four in Proposition~\ref{fieldgap} is replaced
by three. The obstruction already affects the number of edges.

\begin{theorem}\label{stsgap}
For $k=13$ and $L=\{2,4,5,\ldots,12\}$ we have
\[
     \rho_{\rm E}\le\frac16-\frac1{2712}
                           <\frac16=\rho_{\rm P}.
\]
Any family of $13$-sets on $n$ points with distinct members
intersecting in $0,1$ or $3$ points has size
$O(n^{3-1/226})$.
\end{theorem}

Hence the independence exponent is at least $5/6+1/2712$,
whereas allowing $0,1,4$ gives $5/6$ by
Proposition~\ref{fieldgap}. For allowed sizes $0,1,3$ the edge exponent is three on seven
and nine positions~\cite[Examples~4--5]{fot}. On thirteen our
edge bound disproves Conjecture~11.7 of Kupavskii and
Terekhov~\cite{kt}. They single out thirteen because neither
Steiner triple system of this order has a linear matroid
representation~\cite{kellynw,limbos}. Here the obstruction
persists for limits of entropy functions. For non-Shannon
obstructions for other designs see Shimizu and
Tokushige~\cite{st}. Tokushige~\cite{tok} also disproved
F\"uredi's separate conjecture on rank and the edge exponent
\cite[Conjecture~5.1]{kt}. Our quantitative argument uses two
finite certificates. The extension instructions were motivated
by the geometric completion argument of
Yashfe~\cite[Section~3]{yashfe}. The supplement also gives a
geometric proof of the strict inequality.

\begin{proof}
In a polymatroid $H$ with $H(i)\le1$ satisfying~\eqref{forbid},
the only possible sizes of closed sets are $0,1,3,13$.
Adding a point and taking closure increases rank by at most one,
so $H(E)\le3$. If $H(E)>2$, every such chain from the closure
of the empty set to $E$ must visit all four sizes. Starting
with any prescribed pair in either order shows that every
singleton is closed and every pair has closure of size three. These closures form a Steiner triple
system, and any triple outside the system generates $E$.
Conversely any Steiner triple system on thirteen points
gives a rank-three matroid by taking all other triples as
bases. Basis exchange holds since at most one completion of
a pair is forbidden, and a single possible exchange gives
the other basis. This rank has slope $1/6$.

There are two systems up to relabelling~\cite{stslist}.
The first consists of all translates of $\{0,1,4\}$ and
$\{0,2,7\}$ modulo thirteen. For the second exchange
$0$ and $1$ on just the four triples
\[
         \{0,3,12\},\ \{0,6,8\},\ \{1,3,8\},\ \{1,6,12\}.
\]
The supplement independently checks exhaustiveness by
fixing the six pairs through zero to be consecutive pairs
and prescribing $\{1,3,5\}$. The latter is possible by
taking any block off zero and labelling the three pairs
it meets first. Recursing on the first uncovered pair
gives $14\,400$ completions, all relabellings of the two
systems.

For the bound on almost entropic $H$ we may assume $H(E)>2$
and relabel the positions to obtain one of these two systems.
We use two operations that preserve the previous values and
almost entropicity
\cite[Definitions~3.11--3.12 and Proposition~3.13]{akext}.
Write $H(A\mid B)=H(A\cup B)-H(B)$. A copy over $B$ of
a disjoint tuple $C$ is a fresh tuple with the same joint
ranks with subsets of $B$, conditionally independent of
all the preceding positions given $B$~\cite[Lemma~16]{yashfe}.
An Ahlswede--K\"orner extension for $A,B$ adds $z$ with
$H(z\mid A)=0$ and $H(T\mid z)=H(T\mid B)$ for all
$T\subseteq A$.

Each certificate begins with a list of these operations.
The remaining rows specify integer combinations of their
equalities and nonnegative integer combinations of the
singleton upper bounds, monotonicity and submodularity.
In every rank term replace the part in the original
thirteen positions by its closure. Submodularity makes
this valid also with extra positions present. All terms
except $H(E)$ cancel. The sums are
\[
\begin{array}{c|r|r|l}
\text{System}&\text{Extensions}&\text{Terms}&\text{Result}\\ \hline
1&8&1434&82H(E)\le245\\
2&12&3007&120684H(E)\le361518.
\end{array}
\]
The coefficients were found by linear programming. The
supplementary verifier reconstructs each asserted equality
or inequality and checks the cancellations by integer
arithmetic, without an optimization solver.

Thus $H(E)\le677/226=3-1/226$ in either case. Testing
the full set gives the bound on $\rho_{\rm E}$. For the
edge count, apply Lemma~\ref{reducehom} and take $H$ to
be the entropy in base $n$ of a uniform row in the
resulting nonempty array. As in Section~\ref{extract}, it satisfies
\eqref{forbid} and $H(i)\le1$. Its size is $n^{H(E)}$, at most
$n^2$ if $H(E)\le2$ and at most $n^{677/226}$ otherwise.
The extraction loses only a constant factor.
\end{proof}

\subsection{One extra allowed size}\label{endpoints}

For $2\le t<b<k$ allow precisely $0,1,\ldots,t-1,b$ as
proper intersection sizes. Write $\tau_i=(k-1)\rho_i$ for
$i=2,\mathrm E,\mathrm P$. A Steiner system $S(t,b,k)$ is a collection of $b$-sets
on $k$ points in which each $t$-set occurs exactly once.

\begin{proposition}\label{oneextra}
If no such system exists, all three parameters are $t-1$.
Otherwise
\[
 (t-1)(1+1/r)\le\tau_2\le\tau_{\rm E}\le\tau_{\rm P}=t,
\]
where $r+1$ is the number of blocks through a point.
Equality $\tau_{\rm E}=t$ holds precisely when some such
system has almost entropic matroid rank.
\end{proposition}
\begin{proof}
Uniform rank $t$ gives the lower baseline. A chain of single-point additions and closures has at
most $t+1$ strict steps of increment at most one.
Testing $E$ gives $(k-1)\rho(h)\le h(E)-1\le t$. If $h(E)>t$, every such chain generating
$E$ uses all $t+1$ steps. Thus all sets of size below $t$
are closed, by ordering their elements first in a chain.
Each $t$-set generates a closed $b$-set by the same argument.
Two such closed sets cannot meet in $t$ or more points.
This gives the required system. At $h(E)=t+1$ every step
has unit increment, giving exactly the system's matroid
rank, namely cardinality up to size $t$, then $t$ inside a
block and $t+1$ otherwise~\cite[Proposition~11.6]{kt}.
Indeed the rank within a block is fixed once $t$ of its
points are present, while any additional point off the block
generates all of $E$.
Attainment in the entropy case follows from compactness as in
Section~\ref{intro}. Conversely this rank has slope $t/(k-1)$. Indeed
$k\ge(t+1)(b-t+1)\ge2b$, by taking $t$ points in a block
and one outside and considering the $t+1$ distinct blocks
on their $t$-subsets, disjoint off those points. Therefore
$(k-1)/(b-1)\ge2\ge t/(t-1)$, so $E$ minimizes the ratio.

For the binary lower bound use Shimizu and Tokushige's
construction~\cite[Section~3, (15)--(16)]{st} over a finite
extension of $\mathbb F_2$. Their generic intersection argument
works in any characteristic over a sufficiently large field.
Here $r+1=\binom{k-1}{t-1}/\binom{b-1}{t-1}>1$.
In dimension $tr+t-1$ they
give spaces of codimension $r$ at the points. Any $t$
intersect in a $(t-1)$-space depending only on their block,
and this space meets each space off that block trivially.
Take the annihilators and restrict scalars to $\mathbb F_2$. Any $t$ now have direct sum of
dimension $tr$. It contains the annihilator at each point
of the block, since every point belongs to a $t$-subset
of that block. Adding
a point off the block spans everything. Thus the only proper closed sizes are $0,1,\ldots,t-1,b$.
The normalized ranks are therefore cardinality through size $t$, then $t$
inside a block and $t+(t-1)/r$ otherwise. This proves the
lower bound since $(k-1)/(b-1)\ge2\ge1+1/r$.
\end{proof}

\subsection{Three tests for projective planes}\label{planesection}

The three optimizations distinguish three different existence
questions. For entropy, the qualitative obstruction follows
from Yashfe's Desargues argument~\cite[Theorem~18 and Remark~19]{yashfe}
and Proposition~\ref{oneextra}. We give a gap independent of
the order of the plane.

\begin{corollary}\label{planedichotomy}
For any integer $q\ge2$ take $t=2$, $b=q+1$, $k=q^2+q+1$.
Then
\[
\begin{aligned}
 \tau_{\rm P}=2&\iff\text{a projective plane of order }q\text{ exists},\\
 \tau_{\rm E}=2&\iff q\text{ is a prime power},\\
 \tau_2=2&\iff q\text{ is a power of two}.
\end{aligned}
\]
If a plane of non-prime-power order $q$ exists, then
$1+1/q\le\tau_{\rm E}\le 2-1/20$. Thus the prime power
conjecture for projective planes is equivalent to
$\tau_{\rm E}\in\{1,2\}$ for every $q$.
\end{corollary}

\begin{proof}
The Steiner systems with these parameters are projective planes.
The line count in Proposition~\ref{fieldgap} applies, and the
three sides of a triangle cover only $3q<k$ points.
Proposition~\ref{oneextra} gives the first assertion, the
bound $1+1/q$ when a plane exists and the value one otherwise.
At a prime power the field plane gives entropic rank. At a
power of two it also gives binary spaces by restriction of scalars.

Suppose $q$ is not a prime power and $\tau_{\rm E}>1$.
Take a maximizing almost entropic profile with unit singletons
and total rank $H_3=1+\tau_{\rm E}$, using the attainment at
prescribed total rank in Section~\ref{cone}. As in
Proposition~\ref{oneextra}, its closure gives a projective plane.
Every pair determines its line and every noncollinear triple
determines the plane. We will show
\begin{equation}\label{desgap}
                       H_3\le 3-1/20 .
\end{equation}

A finite Desarguesian plane has prime-power order
\cite[Section~4]{cameron}. Take two perspective triangles
$a_1a_2a_3$ and $b_1b_2b_3$ with centre $O$ whose corresponding
sides are distinct and whose three intersections $x_i$ of
$a_j a_k$ with $b_j b_k$, $\{i,j,k\}=\{1,2,3\}$, are
noncollinear. A common corresponding vertex would make
two intersections equal. If $O=a_1$ the intersections are
$x_1,b_3,b_2$, all on $b_2b_3$, and similarly for any
other vertex. Two coincident lines $Oa_i=Ob_i$ and
$Oa_j=Ob_j$ would make the corresponding sides coincide.
Hence the seven points are distinct and each $Oa_i a_j$
with $i\ne j$ is noncollinear.

The $x_i$ are also distinct from these points. For example
$x_1$ cannot equal $O$ by distinctness of $Oa_2,Oa_3$, or
$a_1,b_1$ by noncollinearity of the triangles. If $x_1=a_2$
then $b_2b_3$ contains $a_2,b_2$ and thus $O$, again
impossible. The other cases follow by symmetry. The supplement
also derives the ten-point configuration directly using
translations in an affine chart.

We quantify the lifting argument of
Yashfe~\cite[Theorem~18 and Remark~19]{yashfe}. Write $UV$
for joint data and
$I(U;V\mid W)=H(UW)+H(VW)-H(W)-H(UVW)$.

Let $L$ denote the triple $(O,a_1,b_1)$ on one line. Copy
$(a_3,b_3,x_2)$ over $L$, writing $(a',b',P)$ for the copy.
Use the copy extension above, preserving conditional
independence from all earlier points given $L$
\cite[Lemma~16]{yashfe}. Either triangle $(a_j,b_j,x_i)$,
$\{i,j\}=\{2,3\}$, is noncollinear and has its three sides
through $O,a_1,b_1$ respectively. The copy has these same
relations with $L$. Every point of the copy together with $L$
determines the copy. The total rank after the copy is
\[
       H_4=2H_3-H(L),\qquad
       0\le e:=4-H_4\le2(3-H_3).
\]

Indeed $H(L)\le2$, and $H_4\le4$ since each plane is
determined by $O,a_1$ and one additional point.

For $i=2,3$ and $j$ the other index put
\[
          U_i=(a',a_j),\qquad V_i=(b',b_j),
                      \qquad W_i=(P,x_i).
\]
Suppress the subscripts for a moment. Each pair has rank at most two. Given one pair, one additional
letter suffices to determine either of the others. Use $O$
between $U,V$, $a_1$ between $U,W$, and $b_1$ between $V,W$.
The three pairs together have rank $H_4$. Thus
$I(V;W\mid U)\le H(U)+2-H_4\le e$ and likewise for the other
two permutations.

Apply the Ahlswede--K\"orner extension rule~\cite[Definition~3.11 and Proposition~3.13]{akext} to
$UW$ with respect to $V$. This gives $Z$ with
\[
    H(Z\mid UW)=0,\qquad H(T\mid Z)=H(T\mid V)\quad(T\subseteq UW).
\]
Both extension rules preserve almost entropicity and all
previous ranks. Applying the latter rule twice gives
$Z_2,Z_3$ in a single extension. By subtraction,
\[
   H(Z\mid U)=I(V;W\mid U)\le e,\qquad
   H(Z\mid W)=I(U;V\mid W)\le e .
\]
Submodularity on $UVZ,VWZ$ gives
\[
 H(Z\mid V)\le H(Z\mid U)+H(Z\mid W)+I(U;W\mid V)\le3e .
\]
Since both $W$ and $P$ are subsets of $UW$, the
extension identities give
\[
 H(x_i\mid PZ)=H(W\mid Z)-H(P\mid Z)
              =H(W\mid V)-H(P\mid V)=0.
\]
Indeed $P,b'$ determine $b_1$, and $b_1,b_j$ determine $x_i$.

Write $C=(x_1,Z_2,Z_3)$, $A=(a',a_2)$ and $B=(b',b_2)$.
The data $A,x_1$ determine $U_2,U_3$, since $a_2,x_1$
determine $a_3$. Thus $H(AC)\le3+2e$ and similarly
$H(BC)\le3+6e$ using the bound $3e$ on the other side. The data $A,B,x_1$ give $O,a_2,a_3$,
hence the original plane and, with $a'$, the copy.
By submodularity $H(C)\le6+8e-H_4$. Since $x_1,x_2,x_3$
determine the old plane and $P$ then completes the copy,
\[
 H_4=H(Px_1x_2x_3)
       \le1+H(C)\le7+8e-H_4 .
\]
Hence $10e\ge1$, which proves~\eqref{desgap}.

This proves the entropy assertions. Finally $\tau_2=2$
forces $\tau_{\rm E}=2$, regardless of whether the binary
supremum is attained. The order must be a prime power,
and Proposition~\ref{fieldgap} excludes the odd ones.
\end{proof}

\section{Weighted degrees and a reduction}\label{reduction}

Use $x(S)=\prod_{i\in S}x_i$ for a vector $x$ of vertex weights,
with empty product one. A scalar denotes a constant vector
when used in this way. For a family $\HH$ write
\[
 D_{\HH,t}(I)=\sum_{e\in\HH:\,I\subseteq e}t^{|e|-|I|},
 \qquad \Phi(\HH,t)=D_{\HH,t}(\varnothing).
\]
The rank is the maximum size of an edge. Each edge in our
families has size at least three.

\begin{theorem}\label{weighted}
Fix $r\ge3$ and $a,\xi>0$. There exist $c>0$ and $L_0>1$,
depending only on these parameters, for which the following
holds. Let $L\ge L_0$ and $0<t\le L^{-a}$. Write $M=nt$.
Suppose $H$ has $n$ vertices, each edge has size from three
to $r$, and
\begin{equation}\label{assumption}
 \Phi(H,t)\le c M\log L,\qquad
 D_{H,t}(I)\le L^{-a}\quad (|I|=2).
\end{equation}
Then there is a random independent set $X$ with
\[
       \EE |X|\ge M/2,\qquad
       \PP(S\subseteq X)\le(t L^\xi)^{|S|}
                                   \quad(S\subseteq V(H)).
\]
\end{theorem}

Theorem~\ref{power} follows by taking $L=d$,
$t=\delta(\log d/d)^{1/(r-1)}$,
$a<\min(\eps,1/(r-1))$, $\xi=1$ and then $\delta$ small enough.
For Theorem~\ref{main} recall $y=n^{r-\ell}/D$.
For bounded $y$ even one vertex suffices for the lower bound.
For large $y$ proceed as follows.
Take $Q=\delta (y\log y)^{1/(r-1)}$, $L=Q$, $t=Q/n$,
$a=1/(3r)$ and $\xi=1$. Since $y\le n^{r-2}$,
$t\le L^{-a}$ for large $y$. Count extensions of $I$ first
to an $\ell$-set and then to an edge. Since $\ell\ge2$,
this gives, for $|I|=j\in\{0,2\}$,
\[
 D_{H,t}(I)\le n^{\ell-j}D\,t^{r-j}
      =\delta^{r-1}(\log y) Q^{1-j}.
\]
Take $\delta$ small enough and apply Theorem~\ref{weighted}.

\paragraph{The single-set argument.}
The use of conditional probabilities is related to the
occupancy method of Davies, Jenssen, Perkins and
Roberts~\cite{djpr} for graphs. Our approximation of
coefficient vectors has antecedents in the low-complexity
gradient condition of Chatterjee and Dembo~\cite{cd}
and in work on Gaussian width and Gibbs
measures~\cite{bg,eldan,eg}. Here we need only account for
a polynomial's value by assigning its terms to coordinates.

\subsection{The two local properties}\label{localprop}
We state the estimate for the sampled family first. Fix
\begin{equation}\label{constants}
     \delta=\frac1{100r},\qquad \sigma=\frac{\delta}{8},
     \qquad 0<\kappa\le\frac{\sigma}{1000r}.
\end{equation}
Let $R$ tend to infinity, put $p=1/R$ and $K=R^\kappa$,
and consider a hypergraph $\HH$ of rank at most $r$ on $N\ge1$
vertices. For the empty ground set the estimates are immediate. Abbreviate $D(I)=D_{\HH,p}(I)$ and $\Phi=\Phi(\HH,p)$.
We ask that $D(I)\le K$ for every nonempty $I$, together
with the following properties.

\begin{enumerate}
\item[(i)] For every $v$ there is a set $T_v$ excluding $v$ that
meets every edge containing $v$. If $v,i\in e$, $i\in T_v$,
and $g$ is an edge avoiding $v$ with $i\in g$ and
$|g\cap T_v|\ge2$, then $|e\cap g|\ge2$.
\item[(ii)] For every $e$ and $S\subseteq e$ with $|S|\ge2$
there are distinct $i,j\in S$ such that
\[
 D(I)\le r p K
 \quad\text{whenever }I\subseteq S,\ |I|\ge2,\ |I\cap\{i,j\}|=1.
\]
We require also $D(\{i,j\})\le r p K$ for every pair in $\HH$.
\end{enumerate}

\begin{proposition}\label{local}
Let all edges of $\HH$ have sizes from three to $r$.
Under the degree and local assumptions above, there is a random
independent set $X$ of $\HH$ such that, for $\lambda=Kp$,
\begin{equation}\label{desired}
   \PP(S\subseteq X)\le\lambda^{|S|},\qquad
   (\log K)(pN-\EE|X|)\le C_r\Phi+o(pN).
\end{equation}
The error is uniform in $N$.
\end{proposition}

We prove the reduction to Proposition~\ref{local} in this section.
Sections~\ref{tests}--\ref{insertions} prove the proposition.

\subsection{Finding two vertices}

We need a finite observation about intersections. A family of
nonempty sets is connected if any two of its members can be joined
by a chain of members with consecutive intersections nonempty.

\begin{lemma}\label{twins}
Let $S$ be a finite set with $|S|\ge2$ and let $\mathcal A$
be a family of subsets of $S$, each of size at least three.
Suppose for every $D\in\mathcal A$ and every nonempty connected
$\mathcal C\subseteq\mathcal A$ that
\[
     |D\cap\bigcup\mathcal C|\ge2
        \quad\Longrightarrow\quad D\cap\bigcup\mathcal C\in\mathcal A.
\]
Then two distinct points of $S$ belong to exactly the same
members of $\mathcal A$.
\end{lemma}

\begin{proof}
Assume the conclusion fails. The family is nonempty.
For an inclusion-minimal $A\in\mathcal A$, consider the family
of sets in $\mathcal A$ not containing $A$. Each meets $A$
in at most one point by the hypothesis with a one-set family.
The union of each connected component meets $A$ in at most one
point as well. Indeed, in a connected ordering, the first prefix
whose union meets $A$ in at least two points would meet it in
exactly two. Applying the hypothesis to $D=A$ and this prefix
would give a two-point member of $\mathcal A$.
Here a connected ordering starts with any member and adds a
member meeting the preceding union at each step.

At least $|A|-1$ points $x\in A$ belong to sets of this smaller
family, since two untouched points have identical membership.
For each such contact $(A,x)$ there is one component containing
all the sets of the smaller family through $x$.
Choose a contact for which the number of sets in this component
is smallest, over all minimal $A$ and their contacts.
In that component choose an inclusion-minimal set $D$ among
the sets through $x$. No proper member of $\mathcal A$
inside $D$ contains $x$, since such a member would also be in
the same component.

Choose a minimal $B\in\mathcal A$ contained in $D$.
It has a contact $z\ne x$ since $|B|\ge3$.
Let $\mathcal C$ be the component for $(B,z)$.
Its union meets $B$ only at $z$.
If a member of $\mathcal C$ contained $A$, the union
would contain $x$ and $z$. Its intersection with $D$
would then be a member of $\mathcal A$ containing $x$, hence
all of $D$. This contradicts $B\subseteq D$.
Thus every member of $\mathcal C$ avoids containing $A$.
Since $\mathcal C$ meets $D$ at $z$, it is contained in the
component for $(A,x)$. It excludes $D$, which contains $B$.
This contradicts the minimal choice.
\end{proof}

\subsection{Sampling and removing configurations}\label{cleanbase}

\begin{proof}[Proof of Theorem~\ref{weighted} from Proposition~\ref{local}]
Write $m=\log L$. First discard vertices of degree
$D_{H,t}(\{x\})>m^2$. Their number times $t$ is $O_r(M/m)$
by~\eqref{assumption}. As in the compression used for
hypergraph independent sets in \cite[Appendix A]{rsz}, whenever
a set of size at least three has current degree greater than
one at $t$, replace all its supersets in the family by this
set. This decreases the number of edges. Each weighted degree
can only decrease, since only at subsets of the new edge can
there be a new contribution, already paid for by the removed
terms. Independence in the resulting family suffices.

Write $\GG$ for this family and $D_0(I)=D_{\GG,t}(I)$.
We have
\[
 \Phi_0:=\Phi(\GG,t)\le c M m,\quad
 D_0(\{x\})\le m^2,\quad D_0(\{x,y\})\le L^{-a},\quad
 D_0(I)\le1\quad(|I|\ge2).
\]
For $0<b<a$ let $\FF(b)$ contain all sets $I$ of sizes
three to $r$ with $D_0(I)\ge L^{-b}$. This includes all of $\GG$.
For every $A$, including $\varnothing$,
\begin{equation}\label{ambient}
         D_{\FF(b),t}(A)\le 2^r L^b D_0(A).
\end{equation}
Indeed, multiply the weight for $I$ by $L^b D_0(I)\ge1$ and
count first the containing edge. Its subsets have multiplicity
at most $2^r$. In counting ordered configurations by the weight
$t^{|\mathrm{union}|}$, the choices of a next set with given
intersection $A$ with the preceding union cost at most the
degree at $A$ in the new family. We always sum over the
\emph{entire} intersection $A$. There are boundedly many
possibilities in terms of $r$ since all configurations below
have bounded size. For nonempty $A$ the cost uses
$D_0(A)\le m^2$ if $|A|=1$ and $D_0(A)\le1$ otherwise.

\paragraph{A family for property (i).}
Put $b_j=4^{1-j}a$ for $2\le j\le r$.
Let $\FF$ consist of the $j$-sets of $\FF(b_j)$ for
$3\le j\le r$. Mark for deletion every occurrence of the
following two configurations.
\begin{itemize}
\item Two members of $\FF$ of sizes $j,k$ meeting in a set
of size $i\ge2$ outside $\FF$. Take the first member and
then the second through this intersection. The total for
these sizes is $O_r(\Phi_0 L^{b_j+b_k-b_i})$ by~\eqref{ambient},
using the pair bound for $i=2$. This saves a fixed power
since $i<\min(j,k)$.
\item Members $U,V$ of $\FF$ with $U\cap V=\{v\}$ and an
edge $g$ of $\GG$ avoiding $v$ that meets $V$ and meets $U$
in exactly one point. Take $V$, then $g$, then $U$ through
its two-point intersection with their union. This costs
$O_r(\Phi_0 m^2 L^{2b_3-a})$.
\end{itemize}

\paragraph{Families for property (ii).}
Choose $d_1,\ldots,d_{2^r+2}$ positive and less than $a$ with
$d_{j+1}\ge(2^r+4)d_j$. For each $1\le j\le 2^r+1$
mark every connected ordered sequence of at most $2^r$ sets
of $\FF(d_j)$ followed by a further set of that family
whose intersection $I$ with the union of the sequence has
size at least two and $D_0(I)<L^{-d_{j+1}}$.
In a sequence of length $k$ before the last set the first choice
costs $O_r(\Phi_0 L^{d_j})$, each subsequent one in connected
order costs $O_r(m^2 L^{d_j})$, and the last one costs
$O_r(L^{d_j-d_{j+1}})$. This includes, with a sequence of
length one, the case of two original edges of $\GG$.

\paragraph{The sample.}
The total union weight at $t$ of all the marked configurations
is $O_{r,a}(\Phi_0 L^{-c_0})$ with $c_0>0$ fixed.
Take $R=L^\theta$ with fixed $\theta>0$ small enough that
$\theta<a$, $\kappa\theta<\xi$ and
$r(2^r+1)\theta<c_0/2$. Propose vertices independently
with probability $Rt$. Discard a vertex from each fully
proposed marked configuration. The expected number of
discards times $p=1/R$ is $o(M)$ by the union size bound.

Let $W$ denote the proposed set before discards.
For any fixed positive integer $b$,
\begin{equation}\label{moment}
 \EE\sum_{\varnothing\ne I\subseteq W} p^{|I|}
              D_{\GG[W],p}(I)^b
      \le C_{r,b}\Phi_0 m^{2(b-1)} .
\end{equation}
In the expansion take one edge and a nonempty subset $I$
of it, then $b-1$ more edges through $I$, allowing repetitions.
The power of $p$ has exponent at least the union size.
Multiplying by the proposal probability gives at most $t$
to the power of this size. Each subsequent edge costs
$O_{r,b}(m^2)$ since the intersection is nonempty.
This proves~\eqref{moment}. Discard one point from each
$I$ with degree greater than $K=R^\kappa$ at $p$.
For $b>(r+1)/\kappa$ these discards times $p$ have
expectation at most $O_{r,b}(R^r K^{-b}\Phi_0 m^{2(b-1)})=o(M)$.

Let $W'$ be the remaining vertices and $\HH=\GG[W']$.
To obtain (i), take all inclusion-minimal sets among
the members of $\FF[W']$ containing $v$.
Two distinct such sets meet only in $v$, since otherwise
their intersection belongs to $\FF[W']$. Choose one point
other than $v$ from each minimal set to form $T_v$.
Every edge containing $v$ includes a minimal set. Further,
if $i\in T_v\cap e$ and $v\in e$, the minimal set $U$
for $i$ is contained in $e$, by applying the same intersection
argument to $e,U$. Any $g$ as in (i) meets $U$ in at least
two points by the second configuration for (i).
This proves the required conclusion even if $g$ does contain
two or more chosen points.

For (ii), fix $S\subseteq e\in\HH$, $|S|\ge2$. For at least
one $j$ there is no $I\subseteq e$ of size at least two with
$D_0(I)\in[L^{-d_{j+1}},L^{-d_j})$, since there are at most
$2^r$ subsets. The members of $\FF(d_j)$ inside $S$ satisfy
the hypothesis of Lemma~\ref{twins}, by absence of the
marked sequences and the choice of $j$. In particular a
two-point intersection is excluded, since $D_0(I)\le L^{-a}
<L^{-d_{j+1}}$ in that case.
Take the two points supplied by the lemma. For every $I$ in
(ii), $I$ is outside $\FF(d_j)$ and $D_0(I)<L^{-d_{j+1}}$.
The same degree bound holds for every pair in $e$.
Every surviving edge containing such $I$ must include a
further point of $e$, since an intersection of exactly $I$
would have been marked. Therefore
\[
       D(I)\le p\sum_{x\in e\setminus I}D(I\cup\{x\})
            \le r p K .
\]
This completes the reduction. We have $\EE[p|W'|]\ge M-o(M)$
and $\EE\Phi(\HH,p)\le\Phi_0$. Apply Proposition~\ref{local}
conditionally and use $\log K=\kappa\theta\log L$. This gives
$\EE|X|\ge(1-o(1)-O_{r,a,\xi}(c))M$, as required.
For each fixed $S$, multiply the conditional upper bound
$(Kp)^{|S|}$ by its proposal probability $(Rt)^{|S|}$.
\end{proof}

\section{Approximating the terms of an edge polynomial}\label{tests}

We now work in the setting of Proposition~\ref{local}.
Write $P=pN$ and use the constant vector $p\one$ for the target.
The case $N=0$ is immediate, so assume $N>0$. Note that
$\Phi\le K P$. Define the polynomial
\begin{equation}\label{poly}
          f(u)=p\sum_{e\in\HH}\sum_{v\in e}u(e\setminus\{v\}).
\end{equation}
All inequalities below hold for sufficiently large $R$.
Implicit constants may depend on $r$. Put
\[
       A=R^{4r\kappa},\qquad \eta=R^{-\sigma}.
\]

\begin{lemma}\label{dictionary}
Using (ii), one can find a finite set $\fD\subseteq[0,A]^N$
containing zero such that
\begin{align}
 \log|\fD|&\le P R^{-\delta/2},                                 \label{entropy}\\
 f(u)&\le C_r\Phi+
        \frac1{100}\max_{g\in\fD}\la g,u-p\one\ra+o(P)
                 \qquad (0\le u_i\le\lambda).                   \label{detect}
\end{align}
\end{lemma}

\begin{proof}
We give the construction for $N\ge R^{1+\delta}$ first.
Put $c=32r$ in this proof and consider
\begin{equation}\label{padding}
 \Psi(u)=\sum_{e\in\HH}\prod_{i\in e}(cp+u_i)
       =\sum_{e\in\HH}\sum_{S\subseteq e}(cp)^{|e|-|S|}u(S).
\end{equation}
In particular $f(u)\le\Psi(u)$. For each nonempty $S$ occurring
in the sum, designate a point $i\in S$. For $|S|\ge2$ take
$i$ and a second point $j$ as in (ii). We fix these choices
before seeing $u$. Assign the coefficient of $u_i$ in the term
$(e,S)$ to entry $i$ of a vector $g(u)$, summing contributions.
Then
\begin{equation}\label{split}
     \la g(u),u\ra=\Psi(u)-\Phi(\HH,cp),\qquad
     \la g(u),p\one\ra\le (r/c)\Psi(u).
\end{equation}
Indeed, replacing the designated $u_i$ by $p$ yields $1/c$
times the term indexed by $(e,S\setminus\{i\})$.
A term can be obtained this way at most $r$ times.
Thus
\[
       f(u)\le 2 c^r\Phi+2\la g(u),u-p\one\ra .
\]

It suffices to approximate every $g(u)$ in Euclidean norm to
within $R^{-1/10}N^{1/2}$ by a list of size at most
$\exp(O_r(N R^{-1-\delta}\log R))$.
Indeed every true entry is in $[0,C_r K^{r+1}]$ by the
one-point degree bound. Clip the approximants to that interval,
multiply by 200 and include the zero vector. This fits in $[0,A]^N$
and gives~\eqref{entropy}. Since $\|u-p\one\|_2\le\lambda\sqrt N$,
the error in the unscaled score is at most $P K R^{-1/10}=o(P)$.

\paragraph{Two indices held out of the sample.}
Write $s=u/\lambda\in[0,1]^N$. Singleton sets in~\eqref{padding}
give a fixed vector $g_0$. Then $g(u)=g_0+M(s)s$, where
\[
 M(s)_{ij}=
  \sum_{\substack{(e,S)\text{ assigned to }i,j\\ |S|\ge2}}
     b_{e,S}\, s(S\setminus\{i,j\}),\qquad
 b_{e,S}=(cp)^{|e|-|S|}\lambda^{|S|-1}.
\]
For a nonempty $I$, the sum of $b_{e,S}$ over terms with
$S\supseteq I$ is at most $(2cK)^r p^{|I|-1} D(I)$.
This follows by summing over the at most $2^r$ choices of $S$
in an edge. With $B=(2cK)^r K$, the sum of coefficients in
any row or column is at most $B$. Each entry has coefficient
sum at most $r p^2 B$ by the pair bound. Hence
\begin{equation}\label{frob}
          \|M\|_{\op}\le B,\qquad \|M\|_{\hs}^2\le rN p^2 B^2 ,
\end{equation}
using the Euclidean operator and Frobenius norms. The first
inequality follows from Cauchy--Schwarz with the entries as weights.

Put $\tau=R^{-1-\delta}$ and independently set $Y_x=1/\tau$
with probability $\tau s_x$ and zero otherwise.
The sampled matrix $\widehat M=M(Y)$ is specified by the subset of
nonzero coordinates of $Y$. Put $E=\widehat M-M(s)$. We claim
\begin{align}
 \EE\|Es\|_2^2&\le C_r N B^2 R^{-1+r\delta},                  \label{vector}\\
 \EE\tr((E E^\top)^2)&\le C_r N B^4 R^{-2+2r\delta}.           \label{trace}
\end{align}

\paragraph{Counting repeated sample indices.}
An occurrence of an entry of $E$ contributes a term
$b_{e,S}(Y(T)-s(T))$, where $T=S\setminus\{i,j\}$.
A product of centered factors has expectation zero if
one of its sets $T$ misses all the others.
In an ordered product of $m$ such factors let
$d_h=|T_h\cap\bigcup_{a<h}T_a|$. The absolute expectation
is at most
\begin{equation}\label{repeated}
                         2^m\tau^{-\sum_h d_h}.
\end{equation}
Expand the differences. A vertex used $b\ge1$ times in the
random part of an expanded term contributes an expectation
of at most $\tau^{1-b}$. Omitting some of the sets cannot
increase the total number of repeated occurrences.

To evaluate~\eqref{trace} expand the trace as closed walks of length
four alternating between rows and columns. For a nonzero expectation
each of the four steps must share a sample index with another step.
Each step therefore has $d_h>0$ either in the given order or in the
reverse order. In one of these two orders at least two steps have
$d_h>0$. We may count both orientations.

There are $N$ choices for the starting index. Once the preceding
steps are given, one matrix index of the next step is fixed.
The coefficient sum when $d_h=0$ is at most $B$.
If $d_h=d\ge1$, there are $O_r(1)$ choices of the $d$
revisited vertices, since the walk has length four.
Together with the current matrix index they form a set $I$
of $1+d$ points inside $S$ omitting the other matrix index.
Terms with coinciding roles are impossible.
This is precisely the case $|I\cap\{i,j\}|=1$ of (ii),
so $D(I)\le rpK$ even if $d>1$. The coefficient sum is at most
\[
                 (2cK)^r p^d D(I)\le r B p^{d+1}.
\]
This bound is uniform in the preceding steps. With the
factor $\tau^{-d}$ in~\eqref{repeated} it is at most
$r B R^{-1+r\delta}$. We may drop the condition of
returning to the starting point for these upper bounds
on nonnegative coefficients. Two such savings prove
\eqref{trace}. For~\eqref{vector} expand the square at each row.
There are two steps from the same row and the second must
repeat at least one sample index. The remaining scalar
factors from $s$ are at most one. The same calculation gives
\eqref{vector}.

\paragraph{Turning the estimates into a list.}
For each $s$ we can choose $Y$ with at most $4N\tau$ nonzero
coordinates and both quantities in~\eqref{vector} and~\eqref{trace}
at most four times the stated bounds. This follows from Markov's
inequality and the union bound. For this choice,
\begin{equation}\label{smallgram}
   \|Es\|_2^2\le N R^{-1/2},\qquad
   \|C\|_{\hs}^2\le N R^{-19/10},\qquad
                 C=\widehat M\widehat M^\top.
\end{equation}
Indeed $\|MM^\top\|_{\hs}^2\le rN p^2 B^4$ by~\eqref{frob},
and $\|ME^\top\|_{\hs}^2=\la M^\top M,E^\top E\ra_{\hs}$
is at most the product of the two Frobenius norms.
Expand $C$ and use $r\delta=1/100$ and $B=O_r(K^{r+1})$.

For clarity we give an elementary discretization. Normalize
each nonzero column of $C$ to length $\sqrt R$, writing
$\Gamma_i$ for the resulting columns and using zero at a zero
column. Put $v=\widehat M s$. Among integer vectors $b\in\mathbb Z^N$
minimize
\[
        \|e\|_2^2+3R\|b\|_1,\qquad e=v-\Gamma b.
\]
A minimum exists since sublevel sets are finite. Comparing with
the two unit changes at coordinate $i$ gives
$|\la e,\Gamma_i\ra|\le2R$. Comparing with the change towards
zero when $b_i\ne0$ gives
$\operatorname{sign}(b_i)\la e,\Gamma_i\ra\ge R$.
In particular
\[
 \|C^\top e\|_2^2\le4R\|C\|_{\hs}^2,\qquad
 q:=\|e\|_2^2+R\|b\|_1\le\la e,v\ra .
\]
Cauchy--Schwarz twice and symmetry of $C$ now give
\[
 q^4\le N^2\|\widehat M^\top e\|_2^4
     =N^2\la e,Ce\ra^2
     \le4N^2 R q\|C\|_{\hs}^2.
\]
Thus $q\le N R^{-1/4}$ by~\eqref{smallgram} for large $R$.
It follows that $g_0+\Gamma b$ approximates $g(u)$
to the required accuracy.

The number of possible samples is at most
$\tau^{-4N\tau}(1+\tau)^N$ by the binomial theorem.
Since $\|b\|_1\le N R^{-5/4}\le N\tau$, the number of possible
integer vectors is at most
$\tau^{-N\tau}((1+\tau)/(1-\tau))^N$ by summing
$\tau^{\|b\|_1}$. This gives the claimed list size.

Finally, if $N<R^{1+\delta}$, the pair bound implies
$D(\{x\})\le r N p^2 K$ by summing over the other point
of a pair. Hence $f(u)\le r K^{r-1}\Phi=o(P)$ uniformly,
and the zero vector alone suffices.
\end{proof}

\section{Testing the conditional probabilities}\label{probabilities}

Choose a list $\fD$ as in Lemma~\ref{dictionary}. In this section
we control the polynomial $f$ at a vector of conditional quantities.
For $x\in\mathbb R^N$ define
\[
 \Theta(x)=\eta^{-1}\log\sum_{g\in\fD}
                \exp\{\eta\la g,x-p\one\ra\},
 \qquad a(x)=\nabla\Theta(x),\qquad
 L_0=\eta^{-1}\log|\fD|\le P R^{-3\sigma}.
\]
The letter $a$ here denotes a vector function, independent of
the exponent used in the reduction. The vector $a(x)$ is the
average of the $g$'s with probabilities proportional to
the exponentials. In particular $0\le a_i\le A$, and
\begin{equation}\label{supp}
 0\le \max_{g\in\fD}\la g,x-p\one\ra-\la a(x),x-p\one\ra
        \le L_0.
\end{equation}
Indeed $\Theta$ equals the average score plus the entropy
of the probabilities divided by $\eta$.
The Hessian is $\eta$ times the covariance matrix of the test
vectors. Thus with $D_*=\eta A^2$,
\begin{equation}\label{lipa}
   \|a(x)-a(y)\|_\infty\le D_*\|x-y\|_1 .
\end{equation}

Identify sets with their incidence vectors.
For $X$ an independent set of $\HH$, give $X$ probability
proportional to
\begin{equation}\label{measure}
                      \lambda^{|X|}\exp(-\Theta(X)).
\end{equation}
For a set $X$ let $X+i=X\cup\{i\}$ and $X-i=X\setminus\{i\}$.
For any set $X$, including a dependent one, put
\[
 z_i(X)=\lambda\,\one_{\{e\setminus\{i\}\not\subseteq X\
                         \text{ for all }e\ni i\}},\qquad
 u_i(X)=z_i(X)\exp(-a_i(X)).
\]
The functions $z_i$ are decreasing and independent of the
$i$th input coordinate in the functional sense.
Write $\Delta_i\Theta(X)=\Theta(X+i)-\Theta(X-i)$.
The conditional probability $\pi_i$ that $i$ is present given
the other coordinates has odds $z_i\exp(-\Delta_i\Theta)$.
By monotonicity of $\Theta$ and~\eqref{lipa},
\begin{equation}\label{onebit}
  \pi_i\le\lambda,\qquad
  |\Delta_i\Theta(X)-a_i(X)|\le D_*,\qquad
  |\pi_i-u_i(X)|\le\lambda(D_*+\lambda).
\end{equation}
Conditioning on fewer coordinates and iterating gives
$\PP(S\subseteq X)\le\lambda^{|S|}$, also with any
disjoint sites fixed to be absent.

\begin{lemma}\label{dual}
Set $\Lambda=\EE\la a(X),X-p\one\ra$. Then
\[
   \Lambda\ge-L_0,\qquad
   \EE f(u(X))\le C_r\Phi+\Lambda/100+o(P).
\]
\end{lemma}

\begin{proof}
The lower bound follows from~\eqref{supp} and $0\in\fD$.
The difficulty with using~\eqref{detect} directly is that
a test maximizing the score at $u(X)$ can change abruptly
when a vertex is added to $X$. We construct a second average
of the test vectors that responds continuously to the vector
of availabilities.

For $z\in[0,\lambda]^N$, minimize over probability vectors
$q=(q_g:g\in\fD)$, with $b=\sum_g q_g g$,
\begin{equation}\label{dualmin}
      \sum_{i=1}^N \big(p b_i+z_i\exp(-b_i)\big)
                     +\eta^{-1}\sum_{g\in\fD}q_g\log q_g .
\end{equation}
We set $0\log0=0$. Strict convexity gives a unique minimizer
and every coordinate is positive, since at a zero coordinate
the right derivative of $s\log s$ is $-\infty$.
Write $b=b(z)$ for the resulting vector and
$\tilde u_i=z_i\exp(-b_i)$. The equations at the minimum give
\[
                q_g\ \propto\ \exp\{\eta\la g,\tilde u-p\one\ra\}.
\]
In particular
\begin{equation}\label{dualscore}
        \max_{g\in\fD}\la g,\tilde u-p\one\ra
                   \le\la b,\tilde u-p\one\ra+L_0.
\end{equation}

For two inputs, denote the second set of quantities with primes.
Subtract the logarithms of these equations and sum against
$q_g-q'_g$. We obtain
\begin{align}
 \|q-q'\|_1^2
   &\le\sum_g(q_g-q'_g)(\log q_g-\log q'_g)
      =\eta\la b-b',\tilde u-\tilde u'\ra \notag\\
   &\le\eta\|b-b'\|_\infty\|z-z'\|_1 .                        \label{stab}
\end{align}
The first inequality follows from
$(s-t)(\log s-\log t)\ge2(s-t)^2/(s+t)$ and Cauchy--Schwarz.
The last uses $(b_i-b'_i)z'_i(\exp(-b_i)-\exp(-b'_i))\le0$.
Since $\|b-b'\|_\infty\le A\|q-q'\|_1$, it follows that
\begin{equation}\label{lipb}
                   \|b(z)-b(z')\|_\infty\le D_*\|z-z'\|_1.
\end{equation}

\paragraph{Replacing one coordinate.}
Recall that $p=1/R$, $\lambda=Kp=o(1)$.
Henceforth take $z=z(X)$ and abbreviate $a=a(X)$,
$b=b(z(X))$, $u=u(X)$. We claim that for $c=a,b$,
\begin{equation}\label{stein}
                    |\EE\la c,X-u\ra|\le P R^{-\sigma/2}.
\end{equation}
For either function $c$ the left side is bounded by
\begin{equation}\label{steinraw}
  N A\lambda(D_*+\lambda)+
      \lambda\sum_i\EE |c_i(X+i)-c_i(X-i)|.
\end{equation}
Indeed~\eqref{onebit} pays for $u-\pi$ and conditional expectation
of $c_i(X)(X_i-\pi_i)$ given all other coordinates equals
$\pi_i(1-\pi_i)(c_i(X+i)-c_i(X-i))$.
Here $X_i=\one_{\{i\in X\}}$.

For $a$ the second term of~\eqref{steinraw} is at most
$N\lambda D_*$. For $b$ apply~\eqref{lipb}. A change in $z_j$
caused by adding $i$ needs an edge containing $i,j$ with
every remaining point present. Therefore
\[
 \lambda\sum_i\EE |b_i(z(X+i))-b_i(z(X-i))|
 \le D_*\sum_{e\in\HH}|e|(|e|-1)\lambda^{|e|}
 \le r^2 D_* K^r\Phi .
\]
These bounds prove~\eqref{stein}, since $\Phi\le KP$,
$A=R^{4r\kappa}$, $D_*=R^{-\sigma+8r\kappa}$ and
$1000r\kappa\le\sigma$.

\paragraph{Comparing the two averages.}
By~\eqref{supp} and~\eqref{dualscore},
\[
   \la a-b,X-p\one\ra\ge-L_0,\qquad
   \la a-b,\tilde u-p\one\ra\le L_0.
\]
Since $s\mapsto z_i\exp(-s)$ on $[0,\infty)$ is decreasing
and $\lambda$-Lipschitz,
\[
  \lambda^{-1}\EE\|u-\tilde u\|_2^2
       \le \EE\la a-b,\tilde u-u\ra
       \le 2L_0+2P R^{-\sigma/2}.
\]
The last step used~\eqref{stein} twice. Hence
\[
             A\EE\|u-\tilde u\|_1
             \le O(A P\sqrt K\,R^{-\sigma/4})=o(P).
\]
It follows from~\eqref{dualscore},~\eqref{stein} and~\eqref{supp},
in that order, that
\begin{align*}
 \EE\max_{g\in\fD}\la g,u-p\one\ra
   &\le \EE\la b,u-p\one\ra+L_0+2A\EE\|u-\tilde u\|_1\\
   &\le \EE\la b,X-p\one\ra+o(P)\le\Lambda+o(P).
\end{align*}
Apply~\eqref{detect}.
\end{proof}

\section{Inserting a vertex}\label{insertions}

Write $p_v=\PP(v\in X)$ and define
\[
                   d_v=\log\frac{\lambda(1-p_v)}{p_v}.
\]
Both the empty set and each singleton have positive probability.
Use $\mu_0,\mu_1$ for the laws on the remaining sites conditional
on $v$ being absent or present, respectively, and $\EEo$ for
expectation under $\mu_0$. When evaluating functions of the
entire configuration under $\mu_0$ or $\mu_1$ on these
remaining sites, take the coordinate at $v$ to be zero, except
where explicitly inserted.

Let $Z_v(X)$ count edges through $v$ whose other sites all
belong to $X$. Then
\begin{equation}\label{dform}
 d_v=-\log\EEo\big[\exp(-\Delta_v\Theta(X))\one_{\{Z_v(X)=0\}}\big].
\end{equation}
The density of $\mu_1$ relative to $\mu_0$ is the integrand
times $\exp(d_v)$. Nonnegativity of relative entropy gives
$d_v\ge\EE_{\mu_1}\Delta_v\Theta(X)$. Using~\eqref{onebit}
on the configuration with $v$ inserted gives
\begin{equation}\label{costlower}
      \sum_v p_v d_v\ge
        \EE\la a(X),X\ra-N\lambda D_*
        =\EE\la a(X),X\ra-o(P).
\end{equation}

\begin{lemma}\label{insert}
Under property (i) we have
\begin{equation}\label{costupper}
 \sum_v p d_v\le
     \EE\la a(X),p\one\ra+5\EE f(u(X))+o(P).
\end{equation}
\end{lemma}

\begin{proof}
Fix $v$, put $T=T_v$, and for $e\ni v$ write
$I_e=e\cap T$ and $J_e=e\setminus(T\cup\{v\})$.
Every $I_e$ is nonempty. For $i\in T$ put
\[
 z_i^v(X)=\lambda\one_{\{
   g\setminus\{i\}\not\subseteq X\ \text{for every }g\in\HH
       \text{ with }v\notin g,\ g\cap T=\{i\}\}},
 \qquad u_i^v=z_i^v(X)\exp(-a_i(X)).
\]
Thus $z_i^v$ tests only constraints whose other sites all lie
outside $T\cup\{v\}$. Define
\begin{align*}
   J(X)&=\sum_{e\ni v}\one_{\{J_e\subseteq X\}}\lambda^{|I_e|},\\
   F(X)&=\sum_{e\ni v}\one_{\{J_e\subseteq X\}}\,u^v(I_e).
\end{align*}
The quantity $F$ is at most $J$. We prove first that
\begin{equation}\label{vbound}
                  d_v\le\EEo[\Delta_v\Theta+2 F]+o(1)
\end{equation}
uniformly in $v$.

\paragraph{Interpolation on a conditional space.}
Condition under $\mu_0$ on everything outside $T$, writing
$\EE_*$ for this conditional expectation. Both $J$ and
the $z_i^v$ are now fixed. If $J\le R^{\sigma/2}$, consider
the positive function, for $s\ge0$,
\[
 W(s)=\EE_*\exp\{-\Delta_v\Theta-sZ_v-2\exp(-s)F\}.
\]
We claim that $W'(s)\ge0$. Give each configuration its
conditional weight multiplied by this exponential.
For a fixed $e\ni v$, from any configuration $X$ containing
$e\setminus\{v\}$ delete $I_e$, producing $Y$.
This is an injection for fixed $e$ into the allowed conditional
configurations, as independence is preserved by deletion.
The weight of $X$ divided by the weight of $Y$ is at most
\begin{equation}\label{ratio}
       \exp\{-s+O_r(D_*(1+J))\}
                   \one_{\{J_e\subseteq Y\}} u^v(I_e;Y),
\end{equation}
where the last product is evaluated at $Y$.
Indeed $Z_v(X)-Z_v(Y)\ge1$, all deleted sites have
$z_i^v(Y)=\lambda$, and~\eqref{lipa} gives
\[
 \Theta(X)-\Theta(Y)=\sum_{i\in I_e}a_i(Y)+O_r(D_*).
\]
The change in $\Delta_v\Theta$ is $O_r(D_*)$ by~\eqref{lipa}
and~\eqref{onebit}. In each term of $F$ the indicators are fixed
and the exponent changes by $O_r(D_*)$, so the change in $F$
is $O_r(D_*J)$. These estimates give~\eqref{ratio}.

Since $D_*(1+R^{\sigma/2})=o(1)$, the exponential in
\eqref{ratio} is at most $2\exp(-s)$. Summing over the
configurations and then the edges shows that the weighted
sum of $Z_v$ is at most $2\exp(-s)$ times that of $F$.
This proves the derivative claim.
Comparing $W(\infty)$ with $W(0)$ and applying Jensen's inequality,
\begin{equation}\label{conditional}
  -\log\EE_*\big[\exp(-\Delta_v\Theta)\one_{\{Z_v=0\}}\big]
                     \le\EE_*[\Delta_v\Theta+2 F].
\end{equation}

\paragraph{Large conditional sums.}
For all other values of $J$ the same argument with $J$ itself
in place of $F$ on the right of~\eqref{conditional} works.
Use the constant $J$ in the interpolation. Since $\Theta(X)\ge
\Theta(Y)$, the weight ratio is at most
$\lambda^{|I_e|}\exp(-s+O_r(D_*))$. The error comes from
$\Delta_v\Theta$ and the factor two absorbs it for large $R$.
Moreover,
\[
        \EEo J^2\le \sum_{e,g\ni v}
                      \lambda^{|e\cup g|-1}
                    \le C_r K^{2r+2}.
\]
For the first inequality, use the conditional product upper
bound on $J_e\cup J_g$ and count each representative at least
once. For the second choose $e$ through $v$ and then $g$
through its entire intersection with $e$, using
$D(I)\le K$ for nonempty $I$ and $\lambda=Kp$.
Thus $\EEo[J\one_{\{J>R^{\sigma/2}\}}]=o(1)$.
Use convexity of the negative logarithm to average the conditional
bounds in~\eqref{dform}, proving~\eqref{vbound}.

\paragraph{Replacing the remaining indicators.}
We show that
\begin{equation}\label{replace}
         \EEo F\le(1+o(1))\sum_{e\ni v}\EE u(e\setminus\{v\})
                           +o(1).
\end{equation}
In each term replace the indicators $X_j$ for $j\in J_e$,
one at a time, by $u_j(X)$.
To justify an upper bound in this direction, condition on the
other sites in $\mu_0$. Write the product of the remaining
factors as $H_i$ at the value $i=0,1$ of site $j$.
If site $j$ is forced absent there is nothing to prove.
Otherwise $H_1\le\exp(rD_*)H_0$, since all availability indicators
are decreasing and~\eqref{lipa} controls each exponential.
In either state the conditional probability $\pi_j$ of
occupation is at most $\exp(D_*)u_j(X)$ by the odds formula
and~\eqref{onebit} at $X-j$ and $X+j$.
Consequently
\[
  \EE[X_j H_{X_j}\mid\text{other sites}]
       =\pi_j H_1
       \le \exp((r+1)D_*)\,
                 \EE[u_j H_{X_j}\mid\text{other sites}].
\]
This costs a factor $1+o(1)$ in total per term. It is important
to make these replacements before comparing the two kinds
of availability at representatives.

At $i\in I_e$ we have $z_i^v\ge z_i$ under $\mu_0$.
Strict inequality requires a $g$ avoiding $v$ with
$i\in g$, $|g\cap T|\ge2$ and $g\setminus\{i\}\subseteq X$.
By (i) this $g$ contains another point of $e$. Its existence
has conditional probability under $\mu_0$ at most
\[
 \sum_{j\in e\setminus\{i\}}\sum_{g\supseteq\{i,j\}}
       \lambda^{|g|-1}\le r K^{r+1}p .
\]
Every factor now has size at most $\lambda$.
The resulting additive error in the sum over $e\ni v$ is
$O_r(K^{2r+2}p)=o(1)$, since
$\sum_{e\ni v}\lambda^{|e|-1}\le K^r$.
Finally each nonnegative term under $\mu_0$ is bounded in
expectation by its unconditional expectation divided by
$1-p_v\ge 1-\lambda$. This proves~\eqref{replace}.
Likewise $\EEo\Delta_v\Theta\le\EE a_v(X)+O(D_*+\lambda A)$.
Multiply by $p$ and sum~\eqref{vbound} over all vertices.
The sum of the main terms in~\eqref{replace} is then
$\EE f(u(X))$ by~\eqref{poly}. Since $2(1+o(1))\le5$,
this gives~\eqref{costupper}.
\end{proof}

\begin{proof}[Proof of Proposition~\ref{local}]
Subtract~\eqref{costlower} from~\eqref{costupper}, and apply
Lemma~\ref{dual}. We obtain
\[
     \sum_v (p-p_v)d_v+\frac{19}{20}\Lambda
                       \le C_r\Phi+o(P).
\]
By $\lambda=Kp$,
\[
 (p-p_v)d_v=(p-p_v)\log K+(p_v-p)\log(p_v/p)
                         +(p-p_v)\log(1-p_v)
                \ge(p-p_v)\log K-2p\lambda .
\]
Since $\Lambda\ge-L_0$ and $L_0=o(P)$,
this gives~\eqref{desired}. The product upper bound follows
from~\eqref{onebit}. In fact the $o(P)$ term is dispensable.
If $r2^r\Phi\le P$, sample at rate $2p$ and delete every
point of each sampled edge. The expected loss is at most
$r2^r\Phi$ and $K\ge2$ for large $R$. Otherwise absorb the
error into $C_r\Phi$.
\end{proof}

\section{Sharp bounds under degree restrictions}\label{degree}
\subsection{A matching construction}

\begin{lemma}\label{random}
For $2\le\ell<r$, $n\ge r$, $1\le D\le n^{r-\ell}$ and
$y=n^{r-\ell}/D$, there is an $n$-vertex $r$-graph with $\Delta_\ell\le D$ and
$\alpha\le C_r(y\log(\mathrm e n))^{1/(r-1)}$.
Moreover, for any family $F$ of available $r$-sets, there
is a random $X\subseteq F$ satisfying $\Delta_\ell(X)\le D$
surely and, with $z=1/(4\cdot 2^r y)$,
\begin{equation}\label{avoidlist}
  \PP(X\cap M=\varnothing)\le(1+z/2)^{-|M|}
       \le\exp(-z|M|/4)\quad\text{for every }M\subseteq F.
\end{equation}
\end{lemma}
\begin{proof}
Write $b=r-\ell$. For every $F$ put
\[
   Z(F)=\sum_{\substack{X\subseteq F\\\Delta_\ell(X)\le D}}z^{|X|}.
\]
Give each such $X$ probability $z^{|X|}/Z(F)$. Deleting any
specified edge gives an injection into admissible families without
that edge, so its inclusion probability is at most $z$.

Suppose $e\notin F$. The expected sum of the degrees in $X$ of
the $\ell$-subsets of $e$ is at most
$\binom r\ell n^b z\le D/4$. If $X\cup\{e\}$ is inadmissible,
one of these degrees is $\lfloor D\rfloor\ge D/2$.
By Markov's inequality at least half the weight admits $e$.
Consequently $Z(F\cup\{e\})\ge(1+z/2)Z(F)$. The probability of missing $M$ is $Z(F\om M)/Z(F)$.
Removing its members one at a time and using
$\log(1+z/2)\ge z/4$ proves~\eqref{avoidlist}.

Now let $F$ contain all $r$-sets. Let $s$ be the least positive integer with
$s^{r-1}>A_r y\log(\mathrm e n)$, where $A_r$ is sufficiently
large. Then $s\ge2r$. If $s\le n$, the probability that some
$s$-set contains no edge is at most
\[
       n^s(1+z/2)^{-\binom sr}
       \le \exp\big(s\log n-z(s/2)^r/(4r!)\big)<1.
\]
Thus we can achieve $\alpha\le s-1$, which also holds if $s>n$.
\end{proof}

\begin{proof}[Upper bound in Theorem~\ref{main}]
Put $b=r-\ell$, $L=2(2r)^r$ and $N=\lceil Ly\rceil$.
If $N>n$, then $\log(\mathrm e n)=O_r(\log(\mathrm e y))$
and Lemma~\ref{random} suffices. Otherwise partition the
vertices into $N$ classes of size at most $2n/N$. Apply
Lemma~\ref{random} to the classes with degree budget
$D'=N^b/(Ly)\ge1$. Include every transversal lift of each
edge and every $r$-set inside a single class.

For a given $\ell$-set, a transversal lift containing it must
project to one of at most $D'$ edges, and the single-class
edges containing it have at most one possible class. For each
projection at most $(2rn/N)^b$ choices remain. Hence the degree
is at most $2D'(2rn/N)^b\le D$. The classes met by an independent
set are independent in the smaller hypergraph, so there are
$O_r((y\log(\mathrm e y))^{1/(r-1)})$ such classes, with at
most $r-1$ points in each.
\end{proof}

\subsection{Clique densities, simultaneous bounds and coloring}

The minimum $\ell$-degree Tur\'an density of a fixed $r$-graph $F$
is the limiting maximum, over $n$-vertex $F$-free $r$-graphs,
of the minimum $\ell$-degree divided by $\binom{n-\ell}{r-\ell}$.
Mubayi and Zhao~\cite{mzdeg} proved that this limit exists for
codegree, and Lo and Markstr\"om~\cite{lmdeg} proved it for
general $\ell$. Lo and Zhao~\cite[Theorem~1.1]{lz} obtained
the order below for $\ell=r-1$. The normalized degree of an
$\ell$-set is the average normalized codegree of the
$(r-1)$-sets containing it. Thus
$\pi_\ell(K_q^{(r)})\ge\pi_{r-1}(K_q^{(r)})$, giving the
upper bound on the deficit. For $2\le\ell\le r-2$ the matching
lower bound follows from Theorem~\ref{main} by the implication
in~\cite[Section~1.2]{rsz}.
\begin{corollary}\label{turan}
For $2\le\ell<r$, as $q\to\infty$, the minimum $\ell$-degree
Tur\'an density of the complete $r$-graph satisfies
\[
              1-\pi_\ell(K_q^{(r)})
                        =\Theta_r\big((\log q)/q^{r-1}\big).
\]
\end{corollary}
\begin{proof}
For fixed sufficiently large $q$ and $n$ tending to infinity,
a $K_q^{(r)}$-free $r$-graph has complement of independence
number less than $q$. The minimum $\ell$-degree is
$\binom{n-\ell}{r-\ell}$ minus the maximum $\ell$-degree
of the complement. Take $D=A n^{r-\ell}\log q/q^{r-1}$
in Theorem~\ref{main}. For sufficiently small fixed $A$
the lower bound exceeds $q$, and for sufficiently large
fixed $A$ the upper bound is less than $q$. Normalizing by
$\binom{n-\ell}{r-\ell}$ proves the result.
\end{proof}

\begin{corollary}\label{twobounds}
Let $r\ge3$ be fixed, $n\ge r$, $1\le d\le n^{r-1}$,
$1\le b\le n^{r-2}$. Put $a=\min(d,nb)$ and
$z=a^{r-2}/b^{r-1}$. The smallest independence number of
an $n$-vertex $r$-graph with average degree at most $d$
and maximum pair degree at most $b$ has order
\[
             n\left(\frac{\log(\mathrm e+z)}{a}\right)^{1/(r-1)} .
\]
The same holds if $d$ bounds the maximum degree.
\end{corollary}
\begin{proof}
The pair bound gives average degree at most $nb$, so we may
use $a$ in place of $d$. If $z$ is large set
$L=z$ and $t=\gamma(\log z/a)^{1/(r-1)}$ with $\gamma$ small.
Since $a\ge z^{1/(r-2)}$, the single-site scale is at most
$z^{-1/(3r^2)}$. Also
\[
 b t^{r-2}
    =\gamma^{r-2} z^{-1/(r-1)}(\log z)^{(r-2)/(r-1)}.
\]
Apply Theorem~\ref{weighted} with exponent $1/(3r^2)$.
For bounded $z$ take each vertex independently with probability
$a^{-1/(r-1)}$ and delete one point from every selected edge.
The expected size left is at least
$(1-1/r)n a^{-1/(r-1)}$.

For the other direction, when $z\le(4r)^{r-2}$, partition
into classes of size $\max(1,\lfloor a^{1/(r-1)}/(4r)\rfloor)$
with possibly one smaller class. Take all edges within each class.
The degree bounds hold since $b\ge (a^{1/(r-1)}/(4r))^{r-2}$,
and an independent set uses at most $r-1$ points per class.
Otherwise put $m=a/b\le n$. We have $m^{r-2}/b=z$, so $m>4r$.
Partition into $\lceil n/\lfloor m\rfloor\rceil$ classes as
equally as possible, so every size $s$ lies between $m/4$ and $m$. Thus $b\le s^{r-2}$.
On each class use Theorem~\ref{main} with $\ell=2,D=b$.
The maximum vertex degree is at most $mb=a$. The total
independence number is at most
$O_r((n/m)(z\log(\mathrm e z))^{1/(r-1)})$, as required.
\end{proof}

\begin{corollary}\label{color}
In the setting of Theorem~\ref{main}, the largest possible chromatic
number, for colorings with no monochromatic edge, has order
$n/(y\log(\mathrm e y))^{1/(r-1)}$.
\end{corollary}

\begin{proof}
Write $s=r-\ell$, $\beta=s/(r-1)<1$ and
$U=(y\log(\mathrm e y))^{1/(r-1)}$.
The lower bound follows from the construction for Theorem~\ref{main}.
Choose $1/(r-1)<\gamma<1/s$.
As long as the number $m$ of uncolored vertices is at least
$r$ and $ny^{-\gamma}$, their induced graph has an independent
set of size at least $c_r U (m/n)^\beta$. Indeed the parameter
$m^s/D$ is at least $y^{1-s\gamma}$.
Give such a set a new color and repeat.
While $2^{-j-1}n<m\le 2^{-j}n$ there are
$O_r(1+(n/U)2^{-j(1-\beta)})$ steps.
The number of intervals is $O_r(1+\log y)$, which is
$O_r(n/U)$ since $y\le n^s$ and $s<r-1$.
Give the remaining $O(r+ny^{-\gamma})=O_r(n/U)$ points
separate colors.
\end{proof}

\subsection{Which degrees suffice?}\label{gridsec}

The pair condition in Theorem~\ref{power} cannot in general be
replaced by a power saving at level $r-1$, even in conjunction
with savings at several other levels. For instance, at every even rank $r\ge4$
one can save a power at \emph{every odd} level from three
to $r-1$, with no logarithmic gain in independence number.

\begin{proposition}\label{grid}
Let $r=th$ with $t,h\ge2$ integers. For every integer $m\ge1$
there is an $r$-graph $H$ on $m^2$ vertices such that
\[
 \alpha(H)\le(t+h-2)m,\qquad
 \Delta_j(H)\le
  \begin{cases}
   m^{r-j-1}&t<j<r,\ t\nmid j,\\
   m^{r-j}&\text{otherwise}
  \end{cases}
 \quad(1\le j<r).
\]
Here a maximum over an empty collection of sets is zero.
\end{proposition}

Indeed, take $d=m^{r-1}$. Then $\Delta_1\le d$ and
$n/d^{1/(r-1)}=m$, so a logarithmic gain is impossible as
$m\to\infty$. The first degree bound is
$d^{(r-j)/(r-1)-1/(r-1)}$. In particular $\Delta_{r-1}\le1$.
Taking $t=2$ gives the assertion at even rank. At $r=4$ this
saves a power at every level above two and below $r$. At larger
composite ranks the display leaves some higher levels unsaved.

\begin{proof}
Use an $m$ by $m$ grid, labelling the columns by residues
modulo $m$. Color each $t$-set in a row by its column sum,
as in the constant-weight construction of Graham and
Sloane~\cite[Theorem~1]{gs}.
Take as edges the unions of $h$ such sets of the same color in
distinct rows. In an independent set each color occurs in at most
$h-1$ rows. A row with $s\ge t-1$ selected points contributes
at least $s-t+1$ colors, by fixing $t-1$ points and varying
the last. For smaller $s$ this bound is automatic.
Summing gives the independence bound.

A $j$-set in no edge has degree zero. Otherwise suppose it occupies
$b$ rows, of which $a$ are incomplete, with fewer than $t$
points. To extend it, choose the $h-b$ new rows. For each
fixed color, one entry in every incomplete or new row is
determined by the others. Thus the number of extensions per
color is at most
$m^{h-b}m^{r-j-a-(h-b)}=m^{r-j-a}$.
If some occupied row is full it fixes the color, and $a\ge1$
unless $t\mid j$. If no occupied row is full, we pay a factor
$m$ for the color,
but $a=b\ge1$, and $b\ge2$ if $j>t$.
\end{proof}

\section{Recovering the logarithm}\label{pricing}

We prove the lower bounds in Theorems~\ref{intervals},
\ref{singlelog} and~\ref{joint}. The key is to identify the subsets where
the slope inequality is tight. Only such subsets can occur with
high multiplicity at the sampling scale, up to a small exceptional
family. This often rules out pairs. When it does not, the tight
sets will guide the choice of representatives in the links.

\subsection{A criterion for a logarithmic gain}\label{pairgain}

First allow arbitrary lists $L$ and degree schedules $\gamma$ as
in Theorem~\ref{mixed}. Extend a schedule by $\gamma_k=0$.
Consider a compact set $Q$ of pairs $(\theta,\gamma)$ with
$0\le\theta\le1$. A profile for $Q$ is a feasible almost entropic
$h$ satisfying, for some $(\theta,\gamma)\in Q$,
\[
 h(E)=1+(k-1)\theta,\qquad
 h(I)\ge1+(|I|-1)\theta,\qquad
 h(E)-h(I)\le\gamma_{|I|}\quad(\varnothing\ne I\subseteq E).
\]
Call $I\ne\varnothing$ \emph{tight} if its lower bound is attained.
The next lemma turns frequent subsets in a hypergraph into tight
sets in a \emph{single} profile. The profile may depend on the
member of the family under consideration.

\begin{lemma}\label{marked}
For fixed $k,L,Q$ there are $\delta>0$ and $C>1$ with the
following property. Let $N\ge2k$, $0<\epsilon\le\delta$,
$X=N^\epsilon\ge C$ and $m$ be a positive integer. Suppose
$(\theta,\gamma)\in Q$ and $|\log_N m-\theta|\le\epsilon$.
Let $G$ be an $n$-vertex $k$-graph avoiding the prescribed
$p$-petal sunflowers and satisfying
\[
       \Delta_i(G)\le P^{k-i}X\min\{m^{k-i},N^{\gamma_i}\}
                                      \qquad(1\le i\le k).
\]
Take any family $\mathcal S$ of nonempty sets $S$ of size at most
$k$ with $\deg_G(S)\ge(Pm)^{k-|S|}$. Put $t=1/(Pm)$ and mark
each nonempty $I$ with $D_{\mathcal S,t}(I)\ge1/X$.
Except for members of total $t$-weight at most $nt/X$, each
$S\in\mathcal S$ embeds in $E$ so that all its marked subsets
are tight in some profile for $Q$.
\end{lemma}
\begin{proof}
Choose $C\ge2$, to be increased at the end. Call a set bad
if it has no such embedding. All extensions of a
bad set are bad. Let $H$ consist of the bad edges of $G$ and
$\mathcal M$ of all marks. Charging each set to its extensions gives
\[
 \Phi(\mathcal S,t)\le2^k\Phi(G,t),\qquad
 \Phi(\mathcal M,t)\le 2^kX\Phi(\mathcal S,t).
\]
Indeed $t^{|S|}\le t^k\deg_G(S)$ and
$t^{|I|}\le X\sum_{S\supseteq I}t^{|S|}$ for marks.
By the singleton bound $\Phi(G,t)\le Xnt$. The bad members
of $\mathcal S$ cost at most $2^k\Phi(H,t)$.

Sample $H$ as in Section~\ref{extract} with caps
$\lceil X\min(m^{k-i},N^{\gamma_i})\rceil$. They are nonincreasing.
Write $F$ for the survivors on at most $N$ vertices, $\mathcal M'$
for the marks inside the sample and $\sigma=1/m$. Each surviving
edge retains all its marks and remains bad. For each outcome,
\begin{equation}\label{markedcharge}
   X^6\Phi(F,\sigma)\le
                  C_k\big(N\sigma+\Phi(\mathcal M',\sigma)\big).
\end{equation}
Use Lemma~\ref{reducehom} to keep a constant fraction of the
edges as rows. As in the proof of~\eqref{family}, they satisfy
the required dependencies. Group the rows according to which
subsets of the $k$ positions carry marks. There are at most
$2^{2^k}$ groups. The dependencies persist in each group.

Consider a nonempty group of $D$ rows. If $X^6D<Nm^{k-1}$
it contributes at most $N\sigma$ to the left side after
restriction. If some marked projection on $i$ positions takes
more than $X^7Nm^{i-1}$ values, then
$\Phi(\mathcal M',\sigma)>X^7N\sigma$, since the parts recover
the ordering. Also $D\le 2XNm^{k-1}$ by the singleton cap.
This again suffices.

In the remaining case take the entropy $h$ of a uniform row in
base $N$ and put $\mu=\log_N m$. The row count and the fibre
bounds give, for $|I|=i\ge1$,
\[
\begin{aligned}
 h(E)&\ge1+(k-1)\mu-6\epsilon,\\
 h(E)-h(I)&\le\min\{(k-i)\mu,\gamma_i\}+2\epsilon,\\
 h(I)&\le1+(i-1)\mu+7\epsilon\qquad\text{on marked projections}.
\end{aligned}
\]
Each singleton has entropy at most one. If this
case occurs for arbitrarily small $\epsilon$, pass to a limit
with the marked positions fixed and with the parameters and
profiles converging. The first two inequalities give all the
required lower bounds, including unit singletons. Applying the
second at a singleton gives the reverse bound on $h(E)$ in the
limit. The dependencies are closed and the limit is almost
entropic. The last inequality now gives simultaneous tightness.
The part labels thus embed every row of that pattern, a
contradiction. This proves~\eqref{markedcharge} for sufficiently
small $\delta$, uniformly over $Q$.

Take expectations. Each edge survives with probability at least
$c_kP^{-k}$ and each $i$-set is sampled with probability at most
$P^{-i}$. Since $N\sigma\le2nt$, we get
$X^6\Phi(H,t)\le C_k(nt+\Phi(\mathcal M,t))\le C'_k X^2nt$.
Increasing $C$ gives the assertion.
\end{proof}

\begin{theorem}\label{gain}
Let $k\ge3$. In Theorem~\ref{mixed} let the schedules vary over a
compact set on which the optimum $\rho=\rho(\gamma)$ is positive.
Suppose that for each schedule, every maximizing profile with
$h(E)=1+(k-1)\rho$ satisfies $h(I)>1+\rho$ on every pair.
Then uniformly over these schedules and $p\ge2$, as $N\to\infty$,
\[
                 \alpha(H)\gg N^{1-\rho}(\log N)^{1/(k-1)} .
\]
The implicit constant and threshold may depend on $k,L$ and
the compact set. The pair condition holds in particular if $2\in L$.
\end{theorem}
\begin{proof}
Use $Q=\{(\rho(\gamma),\gamma)\}$ over the given schedules.
This set is compact by~\eqref{envelope}. We may assume it is
nonempty. The pair condition rules out $\rho=1$, since then
every maximizer has total rank $k$ and all pairs have rank two.
Thus $\rho$ stays uniformly away from both zero and one.
If $2\in L$, every pair determines a third position, giving
rank at least $1+2\rho$.

Put $m=2\lceil A N^\rho\rceil$, $t=1/(Pm)$ with $A$ sufficiently
large depending only on $k$. Thus $m\le N$ for all sufficiently
large $N$. Take $G\subseteq H$ maximal under
$\Delta_i(G)\le(Pm)^{k-i}$ for $1\le i\le k$. Its nonempty
saturated sets $\mathcal S$ cover the edges of $H$ by inclusion.
By the sampling argument and~\eqref{family},
\[
         \Phi(\mathcal S,t)\le 2^k |G|t^k
               \le C_k (N^\rho/m)nt\le nt/(2k).
\]
Remove the vertices saturated as singletons, leaving a set $V$
of size at least $n/2$.

Take $Y=N^\beta$ and $X=Y^{2k+1}$ with $\beta>0$ sufficiently
small that $2\beta\le\min_\gamma\rho(\gamma)$ and $(2k+1)\beta\le\delta$
in Lemma~\ref{marked}. For large $N$, $N^\rho\le m\le XN^\rho$.
The degree hypotheses follow from the packing and the original
caps. The members of $\mathcal S$ containing a marked pair have
total $t$-weight at most $nt/X$. Set these aside, including
all saturated pairs.

Now increase the sampling rate to $u=Bt$, where
$B=(c\log Y)^{1/(k-1)}$ and $c$ is from Theorem~\ref{weighted}
with $a=\xi=1$. For large $N$ we have $1\le B\le Y$ and
$u\le1/Y$. The remaining members inside $V$ have sizes from
three to $k$, total $u$-weight at most $B^k nt/(2k)\le
c|V|u\log Y$ and pair degrees at most $B^k/X\le1/Y$ at rate $u$.
Apply that theorem with parameter $Y$. Delete every vertex of every
set-aside member present. Only members contained in $V$ can
occur, and by the product bound
the expected cost is at most $k(BY)^k nt/X=o(nt)$.
This leaves an independent set of size at least $nu/8$ for some
outcome, as required.
\end{proof}

For example, without degree restrictions every list $L$ with
$2\in L$ and $1\notin L$ satisfies the hypothesis. Uniform rank
two gives $\rho_{\rm E}\ge1/(k-1)$. At equality the order is
sharp, since forbidding all sizes from two to $k-1$ gives the
matching upper bound by Theorem~\ref{principle}. In particular,
if the allowed proper sizes are $0,1,b$ with $2<b<k$ and no
$S(2,b,k)$ exists, Proposition~\ref{oneextra} now gives, as
$N\to\infty$, uniformly in $p$,
\[
             g_{p,L}(n,k)=
           \Theta_k\big((N^{k-2}\log N)^{1/(k-1)}\big).
\]

One maximizing profile with strict pairs does not suffice.
For triples with $p=2$, $L=\varnothing$ and
$(\gamma_1,\gamma_2)=(1,1/2)$ we have $\rho=1/2$.
Uniform rank two maximizes the slope and has strict pairs.
Yet on $N=s^2$ vertices, $s$ disjoint complete triple systems
of order $s$ meet both caps and have independence number at
most $2s$.

\subsection{The scales for intervals}\label{intervalscale}
Return to $L=[\ell,u]$ with $2\le\ell\le u<k$. The power bound
covers the entries with $a=0$ in Table~\ref{logtable}.
For $\ell=u=2$ and $k\in\{3,4,5,7,9\}$,
Theorem~\ref{gain} gives the required lower bound. For
$k\le5$ we use $\rho=1/(k-1)$.

There are two more applications of Theorem~\ref{gain} to single
sizes. Suppose $k=2\ell+2$ with $\ell\ge3$ odd, or $k=2\ell+3$
with $\ell\ge4$ even. Put $b=\ell+1$. A maximizing profile with
$h(E)=b$ satisfies~\eqref{cap} with $\delta=\rho=\ell/(k-1)$.
Apply Lemma~\ref{bridge}. Every independent pair in the matroid
extends to a basis spanning at least $2b$ points for $h$, and
hence of value at least $b-\rho$. The pair therefore has value
at least $2-\rho>1+\rho$. A dependent pair lies in a flat
of rank at most one. At $2b$ extend a basis of the flat arbitrarily.
At $2b+1$ use the looplessness and extension argument of
Section~\ref{bridgeproof}. By~\eqref{bundle} this requires
$b-1\le(k-2)\rho$, impossible. This proves the stated
logarithmic gain in both cases.

For the remaining lower bounds use the notation
of Theorem~\ref{joint} in its two cases, allowing $D=\infty$
for no degree constraint. Write $W$ for the claimed lower order,
including the logarithmic factor. Set
\[
             m=\lceil A N/W\rceil,\quad
             \mu=\log_N m,\quad t=1/(Pm)
\]
with $A\ge1$ a sufficiently large constant. In all cases considered
$m=N^{\theta+o(1)}$ with $\theta$ bounded away from zero and one.
We first calculate a bound for the number of edges in a sampled
family. We then analyze the tight sets and apply the selection
argument.

\subsection{Bounds on total rank}\label{totalprice}

Let $h$ be any polymatroid on $E$ with $h(i)\le1$, $H=h(E)$,
no closed size in $L$ and
\begin{equation}\label{price}
           H-h(S)\le(k-|S|)\mu \qquad (|S|\ge u+1).
\end{equation}
The bounds below hold for all sufficiently large $N$.

\paragraph{The two cases of Theorem~\ref{joint}.}
Here $u+1=b$ and we also require $H-h(S)\le\log_N D$ for
$|S|\ge b$. With $g=\log_N\min(D,m^b)$ we have
\begin{equation}\label{blockprice}
                 H\le\ell+g/j.
\end{equation}
Suppose in addition that $0\le g\le b\rho$.
If equality holds, then $\theta=(H-1)/(k-1)\le\rho$ and
\begin{equation}\label{pairstrict}
               h(I)>1+\theta\qquad(|I|=2).
\end{equation}
The assertions apply to any real $g\ge0$ bounding the deficits
at levels $b$ and higher, with the stated restriction on $g$ for
the second assertion. At $g=0$ every $\ell$ positions determine
at least $b$ and hence have value $H\le\ell$. At equality every
pair has value two by the singleton bounds. Suppose $H>\ell$, and put $z=H-\ell$.

In case (I) the proof of Lemma~\ref{bridge}(1) applies unchanged.
It uses only the closure condition, unit upper bounds and
$H>b-1$. By Theorem~\ref{decomp} the matroid is the direct sum
of uniform matroids of ranks $a\le r$ and $b-a$ on two
$b$-sets. In~\eqref{bundle} use a basis of the first summand
and extend it by a basis of the second. The left inequality gives
$(b-a)z\le g$. At equality in~\eqref{blockprice} we have $a=r$,
and each of the $r+1$ hyperplanes in this argument must have
value $\ell$, since the loss at each intersection is at least
$z$. Each is generated for $h$ by the remaining basis elements,
since it is closed for $h$ and has the trace of a one-point
deletion on a generating $b$-set. Lemma~\ref{oneface} makes
that closed set unique. Thus any $r$ positions
from each block together have value $2r$. For $r\ge2$ this
gives value two on every pair. For $r=1$ each pair determines
at least three positions, so has value at least
$H-g=2-g/2\ge11/7>1+\rho$.

In case (II) put $q=2r$. A minimal generating set $B$ has
at least $q$ points since $H>q-1$. Any $q$ of them generate
at least $2q+1$ by Lemma~\ref{incidence}. Hence $|B|\le q+1$.
If $|B|=q+1$, deletion of one generator spans all but that
point. Inside each such span the incidence lemma is tight,
so deleting any two spans all but those two. For
$F(I)=H-h(E\om I)$ this gives $F(I)\ge z$ on the pairs of $B$.
The supermodular function $F$ has increasing marginal increments
and $F(\varnothing)=0$. Expanding in a fixed order of $B$ gives
$\sum_{I\in\binom B2}F(I)\le qF(B)$. As $|E\om B|=b$, we get
$(q+1)z/2\le g$, stronger than required.

For $|B|=q$ the deletion rows have $q+2$ columns. If all
incidences in~\eqref{incidencebound} are strict, a row of
size $s$ has $s\ge3$ and receives at least
$s/(s-2)\ge(q+2)/q$ from the columns, forcing full rows.
Otherwise $c$ rows through an equality incidence share $c+1$
columns missed by all others. For $c<q$ the other rows are full
on the $q-c+1$ remaining columns by Lemma~\ref{incidence}.
The first rows cannot enter those columns by~\eqref{incidencebound}.
In every case at least $r$ rows have deletion spans meeting
in at least $q+1=b$ points. With each intersection, starting
from $E$, the previous set and the next span together contain
$B$. Thus the loss is at least $z$ by submodularity, giving
$rz\le g$.

Equality requires two rectangles of $r$ rows each, and every
deletion span has value $\ell$. Every pair occurs in a generating
$q$-set. Indeed, a point outside $B$ can replace any seed whose
deletion row misses it. Otherwise we could enlarge the row
while preserving its trace, violating~\eqref{incidencebound}
on a row in the other rectangle. There are $r\ge2$ choices,
so insert the two points successively, retaining the first.
The remaining $q-1$ seeds in any deletion of such a generator
have value $\ell=q-1$. This proves~\eqref{pairstrict}.

\paragraph{The remaining single sizes.}
For $k\le2\ell$ we have $H\le\ell$ by Lemma~\ref{oneface}.
For $\ell=2$ at $k=8$ or $k\ge10$, Lemma~\ref{paircap}
applies since $\mu\to1/4$.

\subsection{From large degrees to tight sets}\label{marking}

Set $B_i=m^{k-i}$ for $u+1\le i\le k$, replacing this by
$\min(m^{k-i},D)$ in Theorem~\ref{joint}. For $1\le i\le u$
put $B_i=N^\epsilon m^{k-i}$ with a small fixed $\epsilon>0$.
Given the original family, take a maximal subfamily $G$
under the caps $P^{k-i}m^{k-i}$, inflated by $N^\epsilon$
when $i\le u$. It also satisfies $\Delta_i(G)\le P^{k-i}B_i$.
Apply the sampling argument of Section~\ref{extract} with
these $B_i$. It used only the nonincreasing caps, $B_i\ge1$,
and the hitting sets. Some outcome on at most $N$ vertices
retains at least $c_kP^{-k}|G|$ edges under the caps $B_i$
and avoids $L$ in pairwise intersections.

Pass to an array by Lemma~\ref{reducehom}. For its
uniform row take the entropy profile in base $N$. Then
\eqref{price} holds, with the additional deficit bound in
Theorem~\ref{joint}. Thus the number of rows is at most
the following $V$:
\[
\begin{array}{ll}
 N^\ell\min(D,m^b)^{1/j} & \text{in Theorem~\ref{joint}},\\
 N^\ell m^{k-1-d},\quad d=\min(k-1,\ell+u) &
          \ell<u\text{ otherwise, by Lemma~\ref{capinterval}},\\
 N^\ell & \ell=u,\ k\le2\ell,\\
 N^2m^{k-5} & \ell=u=2,\ k=8\text{ or }k\ge10.
\end{array}
\]
All requirements on $\mu$ hold for large $N$. In the first
row $m$ is the ceiling of $A$ times the smaller of
$(N^{\ell-1}/\log N)^{1/d}$ and
$(N^{\ell-1}D^{1/j}/\log N)^{1/(k-1)}$.
Writing $x_1,x_2$ for these terms gives
\[
 \frac{V}{Nm^{k-1}\log N}
          =\min\{(x_1/m)^d,(x_2/m)^{k-1}\}\le A^{-d}.
\]
Thus in every row, by substitution,
\[
       |G|\le C_k P^k V,\qquad
       V\le C_k A^{-1}N m^{k-1}\log N .
\]

Every original edge contains a set attaining its integer
cap in $G$ (the floor of the packing bound, before taking
the minimum with $D$). Call these sets saturated and write
$\mathcal S$ for those of size at least $u+1$.
By charging to their extensions, with $D_{\mathcal S,t}$
and $\Phi$ as in Section~\ref{reduction},
\begin{equation}\label{budget}
 \Phi(\mathcal S,t)\le2^k|G|t^k\le C_k A^{-1}nt\log N .
\end{equation}
Indeed $t^{|S|}=t^k\deg_G(S)$ on $\mathcal S$. The remaining
saturated sets have total $t$-weight $O_k(N^{-\epsilon}|G|t^k)$,
using $\lfloor x\rfloor\ge x/2$ for $x\ge1$.

Use Lemma~\ref{marked} with $\eta=\epsilon$ sufficiently small,
$X=N^\eta$, and mark $I\ne\varnothing$ when
$D_{\mathcal S,t}(I)\ge1/X$. Normally take $Q$ to consist of
$\theta=\rho$ from Theorem~\ref{values} and $\gamma_i=k-i$.
In Theorem~\ref{joint} take the compact family parametrized by
$0\le g\le b\rho$ with
\[
  1+(k-1)\theta=\ell+g/j,\quad
  \gamma_i=
  \begin{cases}
       k-i & i<b,\\
       \min(k-i,g)&i\ge b.
  \end{cases}
\]
Use the input $g=\min(\log_N D,b\rho)$, including $g=b\rho$
when $D=\infty$. In both settings, for fixed $A$ and large $N$,
$\mu=\theta+O_{k,A}(\log\log N/\log N)$ and $m\le N^\rho$.
In the joint case $k-b=b$, so $m^{k-i}\le N^{b\rho}$ at
levels $i\ge b$. This verifies the caps also when $D>N^{b\rho}$.
Thus, except for total $t$-weight at most $nt/X$, each member
embeds with all its marks tight. We call profiles for the
corresponding $Q$ admissible. Tight sets are closed here since
$\theta>0$. Two intersecting tight sets have tight intersection
and union by submodularity.

If admissible profiles have no tight pair, every member of
$\mathcal S$ containing a marked pair is exceptional in
Lemma~\ref{marked}. Set these members aside. The others
satisfy Theorem~\ref{weighted} at $L=N$ with
$0<a<\min(\eta,\liminf\mu)$ and $0<k\xi<\min(\epsilon,\eta)$
by~\eqref{budget}
with $A$ large. From the random set remove one point per
set-aside member and smaller saturated set present. The product
bound makes their expected cost $o(nt)$. This proves the
lower bound $\Omega_k(nt)=\Omega_k(W)$ in this case.
This covers $\ell=2$ by closedness and both cases
of~\eqref{pairstrict}.

\subsection{Matching the transition}\label{jointupper}

It remains to give the upper construction for
Theorem~\ref{joint}. Start with two petals on $v$ points.
Let $\rho_0=(\ell-1)/(k-1)$ and denote the expression
in~\eqref{transition} at $N=v$ by $W(v,D)$.
Use Lemma~\ref{rowtransfer} with $h=\ell-1$, $C=1$,
$q=\Theta_k((\log v)^{1/h})$ a sufficiently large power of
two on this scale, and $M=\lceil v/q^2\rceil$.

Take the product of the binary array in Section~\ref{witnesses}
for the relevant two-block construction and the uniform
rank-$\ell$ array, with repetitions. For the latter take
Vandermonde columns over a field of size at least $k$.
The former has
maximum fibre at most $X^{b\rho}$ through any $\ell$
positions, where $X$ is its alphabet size. Indeed those
positions determine at least one entire block, so apply
\eqref{targetdim} to the block. Both arrays preserve each
required dependency of the first since any $\ell$ positions
determine the uniform array.

After fixed powers to clear denominators, take $X$ the largest
available power of the first alphabet size at most
$\min(v/q,D^{1/(b\rho)})$, allowing $X=1$. Take $Y$ the
least power of the second alphabet size with $s=XY\ge qM$.
Thus $s=\Theta_k(v/q)$. Take the initial powers to be
multiples of the denominators of $\rho,\rho_0$, respectively.
The product has
$X^{1+(k-1)\rho}Y^\ell$ rows. The bounds~\eqref{targetdim}
give~\eqref{wordsums} for the integer
$u'=X^{1-\rho}Y^{1-\rho_0}$ in place of $u$.
Any $\ell$ vertices of a transversal edge determine its
polynomial, by their distinct abscissas, and fix $\ell$ labels
by the matching. Hence they occur in at most
$X^{b\rho}\le D$ such edges. No internal edge contributes
to the same degree.

Since $(\rho-\rho_0)/(b\rho)=1/(j(k-1))$, we obtain
\[
 q u'=O_k\big(v^{1-\rho_0}q^{\rho_0}X^{\rho_0-\rho}\big)
                 =O_k(W(v,D)).
\]
Also $qW(M,D)=o(W(v,D))$ uniformly in $D$ since $2\le M\le2v/q^2$
and the ratio is at most $2q^{2\rho-1}$. Thus~\eqref{wordrec}, using
internal examples subject to the same cap $D$, proves the
bound by induction, starting with empty graphs at bounded
orders $v\ge2$, after fixing the contraction threshold. For general $p$ take $2k$ copies of an
$N$-vertex example and expand with
$w=\max\{1,\lfloor P/k\rfloor\}$ as in Section~\ref{upper}.
An $i$-set with $i\ge\ell\ge2$ cannot occur in both an internal
and a transversal edge. Its degree is at most $w^{k-i}D\le
P^{k-i}D$. Restrict to $n$ vertices.
This proves Theorem~\ref{joint}.

\section{Tight sets and the logarithmic gain}\label{geometry}

We finish the cases in which a pair may be tight.
Here $u\ge\ell\ge3$, either $u>\ell$ outside
Theorem~\ref{joint} or $k\le2\ell$ at a single size,
with $\ell$ even if $k=2\ell$.
Use $\theta=\rho$, $g=1/\theta$,
$w=u-\ell+1$ and $q=\ell+1$.
For nonempty tight $J$ the rank bounds give
\begin{equation}\label{relativecost}
                |\spn{J\cup T}|\le |J|+g|T| .
\end{equation}
Indeed each added position increases rank by at most one.
In particular this holds for singletons. In the closure
relative to $J$, take $\spn{J\cup T}\om J$ as the span of $T$.
There is no closed size in $[\ell-|J|,u-|J|]$ when $|J|<\ell$.

\paragraph{Short lengths.}
For $k<\ell+u$, a tight pair is impossible. In the
relative closure at a pair, $\ell-2$ positions suffice to
generate the remaining $k-2$ by the deletion bound of
Lemma~\ref{oneface} or~\ref{incidence}. But
$(k-2)\theta>\ell-2$. At $k=\ell+u$ with $w\ge2$
an irredundant $(\ell-1)$-set in the relative closure
has full deletion rows, so $\ell-2$ positions generate
at least $k-3$ there, still impossible since
$(k-3)\theta>\ell-2$. This also covers a smaller generating
set. The case $k=2\ell$, $w=1$ will be treated separately.

\subsection{A restriction on tight sets}

We will use the following alternatives for each admissible
profile. In all cases a tight set of size at most $u$ has
size at most $u/2$. Call sets of size at least $u+1$ large.
\begin{enumerate}
\item[(a)] Except in (b) and (c), two large tight sets cannot
meet in fewer than $\ell$ points, including zero.
\item[(b)] At $w=2$ and $k=2\ell+2$ they may do so only
if they meet in two points. A tight $(\ell+2)$-set and a tight
set of size $3$ to $\ell-1$ cannot meet in exactly two points.
\item[(c)] At $L=[4,5]$ and $k\ge12$, if a pair is tight,
all large tight sets contain a common six-set containing that pair.
\end{enumerate}
Cases with no tight pair in any admissible profile were already
settled after Lemma~\ref{marked}, so we need these assertions
only for the remaining parameters.

\paragraph{One size at twice the rank.}
Take $s=\ell=u$ even, $k=2s$, so $g=2+1/(s-1)$.
Over a tight set $J$ every $i\le s-2$ positions generate
at most $2i$ more by~\eqref{relativecost}.

Suppose $J$ has size $3\le j<s$. Put $X=E\om J$,
$q=s-j$, $m_0=q+1$, and write $\cl$ for the relative closure.
Here $|X|=2m_0+j-2$ and no $q$-set is closed.

Now $m_0\le s-2$. Every irredundant $m_0$-set generates
exactly $2m_0$ points by Lemma~\ref{oneface}. Take $m_0$ points $B$
of a minimal generating set for $X$. There are enough since
$|X|>2m_0$. Put $Y_0=\cl B$.

For each $x\in X\om Y_0$, the set $R=B\cup\{x\}$ is irredundant.
Indeed it generates at least $2m_0+1$ points, which no $m_0$ points
can do. Put $W_0=\cl R$. The $m_0+1$ spans of the one-point
deletions of $R$ each have size $2m_0$. Any two intersect in
the span of their $m_0-1$ common generators by the equality part
of Lemma~\ref{oneface}. Thus the intersection has at most
$2m_0-2$ points.

It follows that $|W_0|\ge2m_0+2$, already impossible for $j=3$.
For $j\ge4$ we have $m_0+1\le s-2$, so $|W_0|=2m_0+2$. The
complements in $W_0$ of the deletion spans are disjoint pairs
partitioning $W_0$. Every union of these pairs is closed, by
intersection of the other deletion spans, with $W_0$ itself
closed as well. Thus $m_0-1$ is odd. Since $s$ is even, $j$
is odd.

On the other hand, $W_0\om Y_0$ is a pair $\{x,y\}$. Starting with
$y$ instead of $x$ gives the same pair, because $\cl(B\cup\{y\})$
lies in $W_0$ and also has size $2m_0+2$. These pairs partition
$X\om Y_0$, whose size is $j-2$, a contradiction.

Thus all small tight sets have size at most two. If two
large tight sets $U,V$ meet in fewer than $s$ points, their
intersection has at least two and is tight. Hence $E=U\cup V$,
$|U|=|V|=s+1$ and $|U\cap V|=2$.

Relative to $U$ the ground set
has size $s-1=2h+1$, where $h=(s-2)/2$. There is a closed
$h$-set $I$ in this relative closure. Indeed $h$ points generate
at most $2h$, so a minimal generating set has at least $h+1$
points. If no closed $h$-set existed, Lemma~\ref{oneface} applied
to $h+1$ of those points would require at least $2h+2$ points.

Likewise take a closed $h$-set $J$ relative to $V$. The original
closed sets $U\cup I$ and $V\cup J$ intersect in the disjoint
union of $U\cap V$, $I$ and $J$. Its size is $2+2h=s$, impossible.

\paragraph{Two rectangles.}
Now take $w\ge2$ and $k\ge d+1$ with $d=\ell+u$.
Then $g=d/(\ell-1)=2+(w+1)/(\ell-1)$.

\begin{lemma}\label{secondwidth}
Suppose $b$ rows on $m$ columns satisfy the hypotheses of
Lemma~\ref{incidence} with $b$ in place of $q$.
If $m<b+2w-2$, the rows have at least $b+w-1$ common columns.
If $m=b+2w-2$, the same holds or the board consists of two
disjoint full rectangles with $a,b-a$ rows and $a+w-1,b-a+w-1$
columns respectively, for some $0<a<b$.
\end{lemma}
\begin{proof}
Induct on $b$. As in Lemma~\ref{incidence}, each nonempty column
$y$ pays $1/c_y$ to each of the $c_y$ rows containing it.
If each incidence has row size minus column degree at least
$2w-2$, every row receives at least $m/(m-2w+2)$, strictly
more for a proper row. This proves the assertions in this case.

Otherwise take an incidence $(i,y)$ minimizing the difference.
Write $c=c_y$. In the $c-1$ other rows through $y$, restricted
to $D_i-y$, the number of columns is less than $(c-1)+2w-2$.
For $c>1$ apply induction. Restoring $i,y$, we have $c+w-1$
columns in $D_i$ common to all $c$ rows, also true for $c=1$.
By minimality none can occur in any other row. If $c=b$ we are
done. Otherwise the remaining rows need at least $b-c+w-1$
more columns. Hence $m=b+2w-2$ and these rows are full on
the remaining columns by Lemma~\ref{incidence}. None of the
first $c$ rows can meet any remaining column by
\eqref{incidencebound} on a remaining row.
\end{proof}

\paragraph{Extending a pair of rectangles.}
For width two we need the equality information in
Lemma~\ref{secondwidth}. Here is the precise form of the
extension argument we use. Allow a fixed set of positions $J$
of size $j$, possibly empty. Start from a set $T$ of $q$ seeds
containing $J$, and form the $b=q-j$ rows
\[
              D_i=\spn{T-i}\om T\quad(i\in T\om J)
\]
on $Y=\spn T\om T$. Call a row short if $|D_i|\le b$.
When each $i\in T\om J$ is missing from $\spn{T-i}$ we say
that the seeds are irredundant relative to $J$. In this
case Lemma~\ref{incidence} applies to these rows since
intersecting $h$ deletion spans contributes $q-h$ seeds.

Suppose $b\ge3$ and every $q$-set containing $J$ with a short
row has at most $b+2$ columns, even without the irredundancy
assumption. If our relatively irredundant set gives two
rectangles on $b+2$ columns, then
\begin{equation}\label{lastrectangle}
                 \spn T=E,\qquad k+j=2\ell+4.
\end{equation}
To prove this, each deletion span for $i\notin J$ is maximal
among closed subsets of $\spn T$ with the same trace on $T$,
since enlarging one row violates~\eqref{incidencebound} on a
row of the other rectangle. In particular
any column outside a deletion span can replace the omitted
seed. Suppose some $x$ lies outside $\spn T$. The seeds of
$T+x$ are irredundant relative to $J$. Otherwise omitting some
$i\in T\om J$ gives a $q$-set with span strictly larger than
$\spn T$, despite a short row at $x$ since deleting $x$ leaves
the old span of $T-i$. For the same reason the $q$-set obtained
by omitting any $i\in T\om J$ has a short row. Hence its board
also has two rectangles by Lemma~\ref{secondwidth}.
Now apply the three-index contradiction of
Section~\ref{rectangles} to the $b+1$ indices outside
$J$. Indeed all pairwise intersections of the deletion spans
are again the two-deletion spans by maximality. At any index
the remaining indices form two nonempty groups, and two are
in the same group exactly when the three spans meet outside
$T+x$. Taking one index from one group and two from the other
in the earlier argument suffices, since $b\ge3$.

\paragraph{Possible small sets.}
For a tight set $J$ of size $2\le j<\ell$, put $b=q-j$.
There exist $b$ irredundant seeds relative to $J$ since
$k-j>g(b-1)$. In the notation above,
\begin{equation}\label{outside}
 |Y|\le(g-1)b=b+w+1-\frac{(j-2)(w+1)}{\ell-1}.
\end{equation}
If $|Y|=b+w+1$ we have $j=2$ and the $q$ seeds together
generate $d+2$ points. They are irredundant since $\ell$ seeds
generate at most $d+1$ by~\eqref{relativecost} at a singleton.
All $q$ rows are therefore full by Lemma~\ref{incidence}.
Deleting a seed outside $J$ leaves $2b+w$ points off $J$,
contrary to~\eqref{relativecost} since
$g(b-1)=2b+w-1-(w+1)/(\ell-1)$.

Hence $|Y|\le b+w$. By Lemma~\ref{secondwidth}
there are $b+w-1$ common columns unless $w=2$ and there is a
split into two rectangles. For $b\ge3$ a split requires
$k+j=2\ell+4$ by~\eqref{lastrectangle}, since the preceding
argument bounds the columns whenever a short row is present.
Thus $k=2\ell+2$ and $j=2$. With common columns, deleting
a seed leaves at least $2b+w-2$ positions off $J$, so
$2b+w-2\le g(b-1)$ or
\begin{equation}\label{smalllimit}
                     (j-1)(w+1)\le\ell-1 .
\end{equation}
When $b=2$ a single deletion already gives at least $w+1$
positions off $J$. Hence $w+1\le g$, or
$(\ell-2)(w-1)\le2$.

First observe that at $w=2$ with $\ell=3,4$ and $k\ge\ell+6$
a tight $(\ell-1)$-set $P$ is impossible. Indeed,
off $P$ the closures of $P+x$ partition the remaining positions
into triples. Each adds at least three points by the forbidden
sizes and at most three since $g<4$, and any one point of a
triple generates the others with $P$. Thus $3\mid(k-|P|)$ and
$k-|P|\ge7$, giving at least three classes. The union of $P$ with any two or
three classes is closed. With $P$ one seed per class suffices
and the bound in~\eqref{relativecost} leaves no room for another
whole class, since $3g<12$.

Choose one seed in each of three classes, and $\ell-3$ points
of $P$. Their span cannot contain $P$, since $\ell$ seeds
generate at most $d+1<\ell-1+9$ positions. Thus it meets
$P$ together with any one of these classes in at most $\ell-1$
points by closedness. It meets $P$ together with any two classes
in at most $2(\ell-1)-(\ell-3)=\ell+1$ points, hence at most
$\ell-1$. Each such intersection already contains $\ell-1$ of
the seeds. This accounts for the entire span, forcing its size
to be exactly $\ell$, a contradiction.

Suppose a pair $P$ is tight
at $(\ell,u)=(3,5)$.
For every $x$ outside $P$ the closure of $P+x$ has size six,
since $g=4$ and the sizes three to five are forbidden.
Off $P$ these four-point sets partition the remaining positions,
because every point of a class generates it together with $P$.
This already rules out $k=9$. Take one point in each of two
classes. With $P$ these generate exactly ten points and are
irredundant, since three positions generate at most nine by
the singleton condition. Equality in Lemma~\ref{incidence}
forces each deletion span to have nine points, whereas
deleting either chosen point leaves only six.

We have therefore finished $\ell=3$ except at $k=8,u=4$,
where (b) follows by counting and the small sets have size
at most two. For $\ell\ge4$ the small sets have size at most
$u/2$ by~\eqref{smalllimit} or the exception $j=2$.
If $w>\ell-2$ no tight pair is possible, so the result
follows from Section~\ref{marking}.
For $[4,5]$ and $k\ge12$ we verify (c) separately below.

\paragraph{A common set of columns.}
Suppose now $\ell\ge4$, $2\le w\le\ell-2$, excluding (c).
Every $q$ positions generate at most $d+3$.
Indeed the bound at singletons gives $d+1+g$, where $g\le3$.
Equality at $d+4$ requires $w=\ell-2$ and irredundant
seeds. Then $w\ge3$, since at $\ell=4,w=2$ outside (c)
we have $k\le11<13=d+4$. On $q+w+1\le q+2w-2$ columns,
Lemma~\ref{secondwidth} gives $s\ge q/2$ rows whose deletion
spans have at least $u+1$ common points. Writing $F$ for
the generated set and $A$ for the intersection, we have
$h(F)\ge\ell+3\theta$, $h(A)\ge\ell-\ell\theta$.
The inequality $s(h(F)-\ell)\le h(F)-h(A)$ would imply
$3(s-1)\le\ell$, impossible for $\ell\ge5$.

Take $J$ tight of size $j<\ell$, also allowing $J=\varnothing$.
Form the $b=q-j$ relative deletion rows at any $q$-set $T$
containing $J$ and irredundant relative to it. We have at least
$b+w-1$ common columns except for two cases. When $j\ge2$
this was proved using~\eqref{outside}, with the possible
exception $w=2,k=2\ell+2,j=2$. For $j\le1$, if $T$ is
redundant it has at most $u$ columns by the $\ell$-seed bound,
so apply Lemma~\ref{secondwidth}. Otherwise the full $q$
rows have at most $q+w$ columns and the same lemma applies.
The only possible exception is a split with $w=2$ and then
$\spn T=E$, $k=2\ell+4$ by~\eqref{lastrectangle}
with empty fixed set.

\paragraph{Two large sets.}
Let $U,V$ be large tight sets with $J=U\cap V$ of size
$j<\ell$. If nonempty, $J$ is tight.

Take a minimal set $A'\subseteq U\om V$ which together with $V$
generates $U\cup V$, and similarly $B'\subseteq V\om U$
over $U$. Each has size at least $(\ell+w-j)/g$.
We may take $A\subseteq A'$ and $B\subseteq B'$ with
$|A|=\lfloor b/2\rfloor$, $|B|=\lceil b/2\rceil$, since
$g\lfloor(b-1)/2\rfloor<\ell+w-j$. For $j\ge1$ this follows
from $g(b-1)<2(\ell+w-j)$. For $j=0$ use
$\ell(w-1)>2w$. At $\ell=4,w=2$ we have $k\le11$, so the
two sets of size at least six cannot be disjoint.

The seeds $A\cup B$ are irredundant relative to $J$, by the
two minimality conditions. Put $T=J\cup A\cup B$ and $F=\spn T$.

\paragraph{The boundary ranks.}
The case $j=2,k=2\ell+2,w=2$ is allowed in (b).
In the other exceptional case we
have $k=2\ell+4$, so $\ell=2h$ for some $h\ge3$ by our
assumptions. Since $V\cup A$ generates $E$ and $|A|=h$,
\eqref{relativecost} gives
\[
           2\ell+4\le |V|+gh<|V|+\ell+2 .
\]
For $j=0$ this contradicts $|U|\ge\ell+2$ and disjointness.
For $j=1$ we also have $|B|=h$, so $|U|,|V|\ge\ell+3$,
again impossible.

\paragraph{The common columns.}
We may now take $Z$ of size $b+w-1$ among the common positions. For $i\in A$, the closure of $V\cup(A-i)$
contains $Z$. By~\eqref{relativecost},
\[
       |Z\om V|\le(g-1)(|A|-1),\qquad
       |Z\om U|\le(g-1)(|B|-1).
\]
Since $Z$ misses $J$, adding yields
\[
      b+w-1\le(g-1)(b-2)=b+w-1-\frac{j(w+1)}{\ell-1}.
\]
Thus $j=0$ and equality holds throughout.
If $w=2$ we have $\ell\ge5$ and
$1<3(|A|-1)/(\ell-1)<2$, contradicting integrality
of $|Z\om V|=(g-1)(|A|-1)$. Hence $w\ge3$. In particular
$Z\subseteq U\cup V$, so
\[
       |F\cap U|\ge |A|+|Z\om V|=1+g(|A|-1)\ge\ell ,
\]
using $\ell\ge5$ and $w\ge3$ in the last step. The same holds
for $F\cap V$. These closed intersections are disjoint and
each has size at least $u+1$. This contradicts
$|F|\le d+3<2u+2$.

\paragraph{The short rank.}
For the last assertion in (b) suppose $J$ is the smaller tight set of size $j$ and $W$ the larger.
Put $b=\ell+1-j$. We have $3j\le\ell+2$ by~\eqref{smalllimit}.
Consider $q$ seeds containing $J$, irredundant relative to $J$.
Such seeds exist as above and the two exceptions cannot apply.
Every deletion of a seed outside $J$ has span of size exactly
$2\ell+2-j$. Indeed, it contains the $\ell$ remaining seeds
and at least $b+1$ common columns. The upper bound follows from
\[
            j+g(\ell-j)=2\ell+3-j-\frac{3(j-1)}{\ell-1}
                              <2\ell+3-j .
\]
Thus each deletion span consists of the remaining seeds and
the same $b+1$ columns.

Choose an $\ell$-set $D$ containing $J$ with span of size
$2\ell+2-j$ and maximizing $|D\cap W|$. Adding any point
outside this span gives $q$ irredundant seeds relative to $J$
by the upper bound just proved for $\ell$-sets containing $J$.
Such outside points exist since $j\ge3$.
We cannot have $W\subseteq\spn D$. Otherwise $W$ contains
some $x\in D\om J$, since $J$ and the common columns together
have size $\ell+2$ and $J\not\subseteq W$. Deleting $x$ instead
of the added point gives a closed span meeting $W$ in $W-x$,
a forbidden size. Now add a point of $W\om\spn D$. We must have
$D\om J\subseteq W$, as otherwise we could delete a point of
$D\om(J\cup W)$ and improve the choice. Hence $W\cup J$
generates $\spn D$, which by~\eqref{relativecost} at $W$ gives
$\ell-j\le g(j-2)$. This is impossible since $3j\le\ell+2$
implies $g(j-2)<2j-3<\ell-j$.

\subsection{A pair forces a common six-set}\label{forcedcore}

For (c) assume a tight pair $P$ at $[4,5]$, $k\ge12$,
with $g=3$. There is a six-set $C$ containing $P$ which is
contained in every set of size at least six satisfying
\eqref{relativecost}.

To see this, any five positions including $P$ generate at most
eleven positions and in fact at most ten. At eleven, the five
are irredundant since four generate at most ten. Lemma~\ref{incidence}
makes every deletion row full. Deleting a point outside $P$
then leaves a span of size ten, contrary to the bound eight
at $P$ with two further seeds.

Take three irredundant seeds relative to $P$, which exist since
two cannot generate the entire set with $P$. Their deletion rows
on at most five columns have four common columns by
Lemma~\ref{secondwidth}. Indeed a split would imply $k+2=12$
by~\eqref{lastrectangle}, which is impossible. The hypothesis
there holds for $b=3$ since every five-set containing $P$
has at most five columns, whether or not it has a short row. Each of the three
deletion spans consists of $P$, two seeds and these same four
columns, by the bound eight. Let $C$ consist of $P$ and the
four columns. It is closed by intersection.

In fact
\[
       \spn{P+x+y}=C+x+y\qquad(x,y\notin C,\ x\ne y).
\]
Starting with a pair of the three seeds, add any point outside
its span. The triple is irredundant relative to $P$ since every
pair has span of size at most eight over $P$. The two other
deletions must therefore use the same four columns. This permits
replacing either member of the pair, and two replacements suffice.

Let $A$ have size at least six and satisfy~\eqref{relativecost}.
It is closed. If $C\not\subseteq A$, then $|C\cap A|\le3$
and in fact $|C\cap A|\le1$, by intersecting $A$ with
$C+x+y$ for distinct $x,y\in A\om C$.

Fix $f\in C\om A$ and put $W=\spn{A+f}\om A$. Thus
$|W|\le3$. For any triple $D\subset A\om C$, the span
of $P\cup D$ contains $C$ and has size at most ten.
At least five points of this span lie outside $A$, so its
closed intersection with $A$ is exactly $D$. Consequently
\[
       \spn{D+f}\subseteq \spn{P\cup D}\cap\spn{A+f}
                      \subseteq D\cup W.
\]
The left side has at least six points and the right side
at most six. Thus $|W|=3$ and $D\cup W$ is closed for every
such triple. Two triples overlapping in two points give
closed sets meeting in five, a contradiction.

\subsection{Insertion with link representatives}\label{select}

We need two consequences of the insertion principle.
First let $H$ have at most $r$ points per edge, at least two,
and $n'$ vertices. Suppose for each $v$ there is a set $T_v$
omitting $v$, meeting each incident edge, and meeting every
edge missing $v$ in at most one point. For $0<p\le1/2$,
\begin{equation}\label{elementary}
     (n'p-\alpha(H))\log(1/p)\le C_r(\Phi(H,p)+n'p).
\end{equation}
Use the law of Section~\ref{insertions} with activity
$\lambda=1/(32r)$ and $F=\sum_{e\in H}\prod_{i\in e}(8rp+x_i)$
instead of $\Theta$, where $x$ is the indicator of $X$.
Then $p_v\le\lambda$, $d_v\ge\EE_{\mu_1}\Delta_vF$ and
$d_v=-\log\EE_{\mu_0}e^{-\Delta_vF}\ind{Z_v=0}$.
We claim $d_v\le4\EE_{\mu_0}\Delta_vF$.

Condition under $\mu_0$ on the sites outside $T_v$. Write
$D=\Delta_v F$ and $B=8rp$. Each edge missing $v$ imposes only a
one-site constraint or field on $T_v$. Each term of $F$ from
an edge through $v$ is $B$ times its term in $D$. Thus the
conditional law $\mu$ has density proportional to $\exp(-BD)$
with respect to a product law $\nu$ with parameters
$\theta_i\le\lambda$. Omit any deterministically absent sites.
Conditional on all other sites, the odds at $i$ are those under
$\nu$ multiplied by $\exp(-B \Delta_i D)$, where $\Delta_i$ denotes the
one-site difference. Hence
\[
    \theta_i-\EE_\mu x_i\le \theta_i B\,\EE_\mu \Delta_i D,\qquad
    \sum_i(\theta_i-\EE_\mu x_i)\le\lambda r\,\EE_\mu D,
\]
using $1-\mathrm e^{-t}\le t$ and $B\sum_i \Delta_i D\le rD$.

Scan the remaining sites of $T_v$ in a fixed order, drawing the
input $X$ from $\mu$. Delete a selected bit if keeping it would
complete a link $e-v$, $v\in e$, together with the fixed exterior
bits and the bits already kept. Each link meets $T_v$ and any
link meeting an omitted site is absent. Thus the output $Y$
satisfies $Z_v(Y)=0$.
At most $Z_v(X)$ bits are deleted, since each deletion has a
distinct witness. Write $\rho$ for the law of $Y$. Conditional on
the earlier output bits, the probability of keeping a one at
$i$ is at most $\theta_i$. Indeed the earlier outputs depend
only on earlier input bits. The relative entropy of Bernoulli
laws of parameters $s\le\theta\le1/2$ is at most
$(\theta-s)/(1-\theta)$, by dropping the nonpositive first
term and using $\log(1+t)\le t$. The chain rule gives
\[
 \mathrm{KL}(\rho\Vert\nu)\le
        2\sum_i(\theta_i-\EE Y_i)
         \le 2\lambda r\,\EE_\mu D+2\EE_\mu Z_v.
\]
Moreover $\mathrm{KL}(\rho\Vert\mu)\le\mathrm{KL}(\rho\Vert\nu)$.
The difference is $B\EE_\rho D+\log\EE_\nu e^{-BD}$, which
is at most $-\mathrm{KL}(\mu\Vert\nu)$ since $Y\subseteq X$.
By Jensen's inequality on the support of $\rho$,
\[
  -\log\EE_\mu e^{-D}\ind{Z_v=0}
       \le \EE_\rho D+\mathrm{KL}(\rho\Vert\mu)\le4\EE_\mu D.
\]

Average over the exterior by Jensen's inequality. This proves
the claim. Consequently
\[
   \sum_v(p-p_v)d_v\le \EE\sum_v(8p-x_v)\Delta_vF
                    \le F(\varnothing).
\]
Indeed $8rp\sum_v\Delta_vF\le rF$ by counting factors and
$\sum_v x_v\Delta_vF\ge F-F(\varnothing)$ by expanding.
As $(p-p_v)d_v\ge(p-p_v)\log(1/p)-O_r(p)$ and
$\sum_v p_v\le\alpha(H)$, this proves~\eqref{elementary}.

\subsection{Combining the two selection estimates}\label{hybrid}

Use the notation of Sections~\ref{localprop}--\ref{insertions}.
Write the family as a disjoint union $\HH=\mathcal G\cup\mathcal B$.
Retain the degree bound $D(I)\le K$ for every nonempty $I$
and property \textup{(i)} on the whole family. Require property
\textup{(ii)}, including its pair bound, only for $\mathcal B$,
using its own degrees. In addition require, for each $v$,
\begin{enumerate}
\item every edge of $\mathcal G$ meets $T_v$ in at most one point,
\item if $v\in e\in\mathcal G$, $e\cap T_v=\{i\}$, then every
edge of $\HH$ missing $v$ and containing $i$ meets $T_v$ only at $i$.
\end{enumerate}
The conclusion of Proposition~\ref{local} holds with $K$ in
the conclusion replaced by $K'=R^{\kappa/(16r)}$. In particular
the product bound uses $\lambda=pK'$.

To prove this, form the tests and $\Theta$ using only $\mathcal B$.
All bounds of Section~\ref{tests} still hold since the domain
$[0,\lambda]^N$ has only decreased. Put
\[
  H_0(X)=\sum_{e\in\mathcal G}\prod_{i\in e}(32rp+x_i)
\]
and give sets independent in $\HH$ weight
$\lambda^{|X|}\exp(-\Theta(X)-H_0(X))$. In $z_i$ and $z_i^v$
use all constraints of $\HH$, and multiply each activity in
their definitions by $\exp(-\Delta_iH_0(X))$. As before
$\Delta_i H_0$ is the difference between the values with
$i$ present and absent. Thus $z_i$ is decreasing and independent
of the $i$th coordinate. The conditional odds formula,
\eqref{onebit} and the product bound persist.

Lemma~\ref{dual} holds with $f$ formed from $\mathcal B$.
In~\eqref{steinraw} the change of the indicator in $z_j$
is still charged to all edges of $\HH$. By $1-e^{-t}\le t$,
the new factor contributes at most the following on adding $i\ne j$:
\[
 \lambda\sum_{e\in\mathcal G:\ i,j\in e}
                \prod_{h\in e\om\{i,j\}}(32rp+x_h).
\]
By the product bound this adds at most
$D_* r^2\sum_{e\in\mathcal G}\lambda^2(32rp+\lambda)^{|e|-2}
=O_r(D_*K^r\Phi)$ to~\eqref{steinraw} for $b$. We still use
the original $K$ in error estimates.

The lower estimate~\eqref{costlower} gains
$\EE\sum_v x_v\Delta_vH_0$. In the upper estimate use
$\Delta_v(\Theta+H_0)$ in place of $\Delta_v\Theta$ in the
exponential and in the resulting expected increment. Under
$\mu_0$ each $\Delta_i H_0$ for $i\in T_v$ is fixed by the
exterior, by the first additional requirement. On deleting
$I_e$ the increment of $H_0$ is the sum of the corresponding
one-site differences, whose exponentials are already included
in $u^v$. The factor $\exp(-\Delta_v H_0)$ can only increase
on deletion. Thus~\eqref{ratio} holds as before and the argument
through~\eqref{vbound} is unchanged apart from the added increment.
For large $J$ the comparison with the constant $J$ still works
since both $H_0$ and $\Delta_v H_0$ are increasing.

For terms of $F$ from $\mathcal B$ use~\eqref{replace} with
the sum restricted to this family. The extra factors in the
availabilities are decreasing, which is the direction used
in the one-coordinate replacements. The estimate for an
availability discrepancy still uses the full bound $D(I)\le K$
and property \textup{(i)}. For $e\in\mathcal G$ incident to $v$
we have $I_e=\{i\}$. Under $\mu_0$ every constraint through $v$
is inactive at $i$, and the second requirement gives $z_i^v=z_i$.
The factor $\exp(-a_i(X))$ in $u_i^v,u_i$ is the same, even if
it depends on other sites in $T_v$. Conditional on the other sites
under $\mu_0$, the probability of occupation at $i$ is at least
$u_i e^{-D_*}/(1+\lambda)$, since the error in~\eqref{onebit}
for $\Delta_i\Theta$ holds at both values of $x_i$. Therefore
\[
   \EEo[\one_{\{J_e\subseteq X\}}u_i^v]
                       \le 2\EEo\prod_{j\in e-v}x_j .
\]
Summing these terms in~\eqref{vbound}, including its factor two,
and the added increment costs at most $5\EEo\Delta_v H_0$.
Multiply~\eqref{vbound} by $p$ as in~\eqref{costupper}. Since
$1/(1-p_v)\le2$, subtracting the lower estimate leaves at most
\[
    \EE\sum_v(10p-x_v)\Delta_v H_0\le H_0(\varnothing).
\]
Indeed $32rp\sum_v\Delta_v H_0\le rH_0$ by counting the factors
of each product, whereas $\sum_v x_v\Delta_v H_0\ge
H_0-H_0(\varnothing)$ by counting the nonconstant monomials.
Use Lemma~\ref{dual} and sum as in Proposition~\ref{local},
with $\log K'$ in place of $\log K$. This proves the assertion.

\subsection{Choosing the representatives}\label{mixedreps}

Return to the saturated sets of Section~\ref{marking}. Write
$d_{\mathcal A}(I)=D_{\mathcal A,t}(I)$ and $\Phi(\mathcal A)=
\Phi(\mathcal A,t)$. Let $a_i=16\cdot5^i$ for $0\le i\le k+1$.
Take $K=N^\delta$ with $0<\delta a_{k+1}<\min(\epsilon,\eta)$.
Sample vertices at rate $Rt$ with $R=N^\omega$, $\omega>0$
sufficiently small relative to all previous exponents.
Set $K_0=R^\kappa$, $C_0=R^{\kappa/4}$ with $\kappa$
from~\eqref{constants} at rank $k$. We take $C_0<K$.

Reserve for final deletion every nonempty set $I$ with
$d_{\mathcal S}(I)>C_0$ in case (c), or $>K$ otherwise.
The weight of these sets is at most $2^k\Phi(\mathcal S)$
divided by the corresponding threshold, by summing over
subsets of each edge. In cases (a),(b) we can delete them
at the sampling stage. Write $\FF$ for the nonexceptional
members of $\mathcal S$ in Lemma~\ref{marked} containing
no reserved set. For each $e\in\FF$ fix an embedding as in
that lemma. In particular all marks inside $e$ are tight
in a single admissible profile. Write
\[
       \mathcal L_i=\{I\ne\varnothing:d_\FF(I)\ge K^{-a_i}\}.
\]
These families are nested, contain $\FF$ and consist of
marked sets.

List for deletion the smaller saturated sets, the exceptional
members of $\mathcal S$ and the following unions. At levels
$0\le i\le k$ take two members of $\mathcal L_i$, or three
with the first two meeting. List the union if the last
member meets the preceding union in a nonempty set outside
$\mathcal L_{i+1}$. Since
$d_{\mathcal L_i}(I)\le2^k K^{a_i}d_\FF(I)$ by charging to
extensions, the unions at level $i$ have total weight
$O_k(K^{3a_i+1-a_{i+1}}\Phi(\FF))$. Here we specify the
entire intersection at each step, with degree bound $K$ for
the middle step and $K^{-a_{i+1}}$ for the last.
All listed sets together, including the reserved ones in (a),(b),
have weight $O_k((nt+\Phi(\mathcal S))/K)$ and size at most $3k$.
Delete one point from each fully sampled listed set.
The expected loss divided by $R$ is $o(nt)$ for small $\omega$.
This remains true in (c) with further deletions specified below.

Call a subset $U$ of a surviving edge of $\FF$ a flag when
$|U|\ge u+1$ and $U\in\mathcal L_{k-|U|}$. Each such edge
is a flag. If two flags have intersection of size at least
$u+1$, that intersection is a flag. In the incomparable
case apply the two-set rule at $i=k-\min(|U|,|V|)$.
For each surviving vertex $v$, choose in each incident edge
a minimal flag through $v$. Distinct such flags $U,V$ are
incomparable, so $U\cap V$ has size at most $u$ and is
marked by the two-set rule. It thus has size less than
$\ell$ and at most $u/2$.

For each chosen flag $U$ take $x_U\in U-v$ outside every
marked subset of $U$ of size at most $u$ containing $v$.
Indeed, inside an edge containing $U$ their union is tight,
if nonempty, and has size at most $u/2$. This follows by
adding one set at a time, since the next union has size at
most $u$ and hence at most $u/2$. Thus the $x_U$ are
distinct. Any surviving edge through $v,x_U$ contains $U$,
since its intersection with $U$ is marked, hence large and
therefore a flag through $v$.

Let $T_v$ consist of these representatives. If a surviving
edge $T$ missing $v$ contains $x_U,x_V$, then $|T\cap U|\ge u+1$.
Otherwise $T\cap U$ is marked and has size at most $u/2$, so
$U\cap(V\cup T)$ has size at most $u$. But it is marked by
the three-set rule in the order $V,T,U$, contrary to the
choice of $x_U$. Thus $T\cap U,T\cap V$ are large flags in $T$
meeting in fewer than $\ell$ points.

In (a) this is impossible. In (b) they must meet in a pair
and both have size $\ell+2$, by counting their union.
Now $U\cap V$ also contains $v$, so has at least three
points. In an edge containing $U$ the two marks $U\cap V$
and $T\cap U$ contradict the last assertion of (b).
Apply~\eqref{elementary} on the surviving vertices at
$p=1/R$. The expected cost $\Phi$ there is at most
$\Phi(\mathcal S,t)$ by sampling. Since $\log R=\omega\log N$,
\eqref{budget} gives the required lower bound for $A$ large.

\paragraph{The last case.}
In (c) let $\mathcal B_0$ consist of the members of $\FF$
without a marked pair. Their weighted pair degrees are
at most $N^{-\eta}$. Also list for deletion the configurations
for property (ii) in Section~\ref{cleanbase}, using $\mathcal B_0$
with $L=N$, $a=\eta$ and no compression. The sets in $\mathcal B_0$
have size at least six, and every nonempty weighted degree in
$\FF$ is at most $C_0$. As before, for $h\le2^k$ members
in connected order before the last set, their unions with
the last set cost
$O_k(\Phi(\mathcal S) C_0^{h-1}N^{(h+1)d_j-d_{j+1}})$.
Choose $\omega$ small relative to the $d_j$.
The loss in the sample divided by $R$ is still $o(nt)$
by the bound $k(2^k+1)$ on the size of a union.

After sampling, impose the degree bound $K_0$ on the surviving
$\FF$ at weight $1/R$ by deleting points as in~\eqref{moment}.
For integer $h>2(k+1)/\kappa$ the expected loss divided by
$R$ is at most
$O_{k,h}(R^k K_0^{-h}\Phi(\mathcal S)C_0^{h-1})=o(nt)$.
Write $\HH$ for the surviving family, $\mathcal B$ for its
part from $\mathcal B_0$, and $\mathcal G$ for the rest.
Property (ii) on $\mathcal B$ follows as in
Section~\ref{cleanbase} from the connected lists.

Use the representatives just constructed after all these
deletions. In each edge of $\mathcal G$ all large flags contain
a common six-set by (c), and contain every marked pair there.
Thus at most one minimal flag through $v$ can lie in an
incident edge of $\mathcal G$. If $T$ missing $v$ contains
$x_U,x_V$, the two large flags $T\cap U,T\cap V$ meet in
at most one point, since $v\notin T$ and $|U\cap V|\le2$.
Thus $T$ belongs to $\mathcal B$. If $e\in\mathcal G$ contains
$v,x_U$, then $U\subseteq e$. In the embedding of $e$ the large
flag $T\cap U$ contains its marked pair. This pair is therefore
marked in $T$ as well, a contradiction.
This gives property (i) and both additional hypotheses of
Section~\ref{hybrid}.

Applying the estimate there conditionally with $p=1/R$
gives expected size at least $3nt/4$ for $A$ large,
by~\eqref{budget} and the sampling estimates.
Including the proposal probability, the product bound is
$(t R^{\kappa/(16k)})^{|J|}$ for every $J$. Deleting a point
per remaining reserved set costs in expectation at most
$2^k R^{\kappa/16}\Phi(\mathcal S)/C_0=o(nt)$.
This completes all the logarithmic lower bounds.
For the upper bounds use~\eqref{orders}, except for the zero
upper logarithms in Table~\ref{logtable}, where
one uses Theorem~\ref{pairsupper} on $N$ points for two petals.
For $p>2$ apply the $2k$-copy expansion of Section~\ref{upper},
at a cost of at most a factor $2k(k-1)$ in independence number.

\section{Choosing an independent set of prescribed size}\label{marginals}

To partition the vertices into independent sets, it is important
that a selected set use each available vertex with the right
probability. We first control the marginals, then impose a
fixed cardinality as well.

\begin{theorem}\label{prescribed}
Fix $r\ge3$ and $a,\xi>0$. For sufficiently large $L$ suppose
$H$ has edge sizes between three and $r$, and for some $s>0$
\[
   s\le L^{-a},\qquad D_{H,s}(i)\le c\log L,\qquad
   D_{H,s}(\{i,j\})\le L^{-a}\quad(i\ne j),
\]
where $c=c(r,a,\xi)>0$ is sufficiently small.
There is a random independent set $X$ with
\[
  \PP(i\in X)=s\quad\text{for all }i,\qquad
  \PP(S\subseteq X)\le(L^\xi s)^{|S|}\quad\text{for all }S.
\]
\end{theorem}
\begin{proof}

We first give a weighted version of the local argument.
Use the notation of Proposition~\ref{local}, including
$P=pN$ and $\lambda=Kp$, and put $m=\lfloor K^{3(r+1)}\rfloor$.
Give the vertices integer weights $1\le h_i\le m$ and write
$h(S)=\sum_{i\in S}h_i$. We claim that an independent
selection with the joint bound in~\eqref{desired} can achieve
\begin{equation}\label{weightedlocal}
  (\log K)(p h(V)-\EE h(X))\le
             C_r\sum_{e\in\HH}h(e)p^{|e|}+o(P).
\end{equation}

\paragraph{Tests on level sets.}
Let $W_j=\{i:h_i\ge j\}$ and let $\HH_j$ consist of the
edges meeting $W_j$, for $1\le j\le m$. The two properties
in Section~\ref{localprop} pass to subfamilies.
Use Lemma~\ref{dictionary} on each $\HH_j$, with the full
vertex set, obtaining lists $\fD_j$. The additive error in
\eqref{detect} is $o(P/m)$, since the large case gives
$O_r(P K R^{-1/10})$, and the small case gives
$O_r(P K^r R^{-1+\delta})$ by the last paragraph of the proof.

Form one list $\fD$ from all independent choices of $g_{kj}\in\fD_j$
for $1\le k,j\le m$ by setting
\[
                   g_i=h_i^{-1}\sum_{j=1}^m (g_{h_i,j})_i .
\]
It is closed under replacing the entries of one member on
any $W_j$ by those of another. The entries are bounded by
$A'=mR^{4r\kappa}\le R^{\sigma/20}$, and
$\log|\fD|\le m^2 P R^{-\delta/2}$. Put
$\la g,z\ra_h=\sum_i h_i g_i z_i$ and
$f_h(u)=p\sum_e\sum_{i\in e}h_i u(e\setminus\{i\})$.
Adding~\eqref{detect} over $j$, using the same row of choices
for every $k$, gives
\[
 f_h(u)\le C_r\sum_e h(e)p^{|e|}
       +\tfrac1{100}\max_{g\in\fD}\la g,u-p\one\ra_h+o(P).
\]
Indeed $f_h$ counts only the terms at sites in $W_j$ at
level $j$, whereas the right side of the unweighted bound
pays for the whole edge. Each edge is counted at most $h(e)$
times.

Use the ordinary, unweighted log sum of exponentials in
Section~\ref{probabilities} with this list. For each $W_j$
the maximum score restricted to $W_j$ is at most the
restricted average score plus $L_0=\eta^{-1}\log|\fD|$.
To see this, replace the coordinates on $W_j$ of a random
test drawn from the exponential weights by a maximizer there.
The new full score is bounded by the full maximum and the
expected increase is at most $L_0$ by~\eqref{supp}.
This argument applies at both $X$ and $\tilde u$.
For~\eqref{stein} on $W_j$, multiply each term
$c_i(X)(X_i-u_i)$ by the deterministic indicator
$\ind{i\in W_j}$ before conditioning on the other sites.
The conditional covariance identity is unchanged at retained
sites and zero at the others. The resulting bound is at most
the full sum of nonnegative costs in~\eqref{steinraw}, with
$A'$ in place of $A$. We use the same global vectors
throughout, even on a level containing very few sites. Thus the comparison
of the two averages applies on $W_j$ with error at most
\[
 O\left(L_0+P R^{-\sigma/2}+ A' P\sqrt K R^{-\sigma/4}\right)=o(P/m).
\]
Indeed $\eta=R^{-\sigma}$ and $\delta=8\sigma$, so the
single combined list has $L_0\le m^2P R^{-3\sigma}
\le P R^{-2\sigma}$. Also
$A'\le R^{(7r+3)\kappa}\le R^{\sigma/20}$, and the Lipschitz
bound $\eta(A')^2$ is at most $R^{-9\sigma/10}$.
These estimates use $\kappa\le\sigma/(1000r)$. Summing over levels proves the
weighted version of Lemma~\ref{dual} with
$\Lambda=\EE\la a(X),X-p\one\ra_h$ and $\Lambda\ge-mL_0$.
The insertion estimates in Section~\ref{insertions} are
sitewise. Their additive errors after multiplication by
$h_i$ still sum to $o(P)$, since
$m(K^{2r+2}(R^{-\sigma/2}+p)+\lambda A'+K R^{-9\sigma/10})=o(1)$.
Subtracting and using the same pressure inequality proves
\eqref{weightedlocal}. As before one may drop $o(P)$.
Sampling at rate $2p$ costs at most
$2^r\sum_{e\in\HH} h(e)p^{|e|}$ in expected deleted weight.
If this exceeds $p h(V)\ge P$, the error can be absorbed.

\paragraph{Arbitrary scores.}
Put $t=16s$ and
apply Section~\ref{cleanbase} at this scale, with no initial
discard of high singletons. Multiplying $s$ by 16 costs a
factor at most $16^r$ in any degree, so we may use exponent
$a/2$ in the preparation. Take $R=L^\theta$ with $\theta$
small enough for that argument and $16K\le L^\xi$.
The pilot losses, multiplied by $p$ and by $m$, are still
$o(nt)$. Indeed take $\theta$ small compared with the fixed
power savings for marked configurations, and in~\eqref{moment}
use a moment of order greater than $(r+2)/\kappa+3(r+1)$.
The expected weighted edge sum in~\eqref{weightedlocal} is
at most
\[
          \sum_{e\in H}h(e)t^{|e|}
                =t\sum_i h_i D_{H,t}(i)
                \le 16^r c(\log L)t h(V).
\]
Compression cannot increase this sum, by the decrease of each
weighted degree. Since $\log K=\theta\kappa\log L$, for small
enough $c$ the resulting law has $\EE h(X)\ge t h(V)/2$ and
joint upper bounds $(Kt)^{|S|}$.

Now give the vertices any real scores $w_i$. Group the
positive scores into intervals $[m^j,m^{j+1})$, $j\in\mathbb Z$,
and keep the parity of $j$ with larger total score.
Sample independently within each retained interval,
with integer weights $\lfloor w_i/m^j\rfloor$.
Rounding loses at most a factor two, so the expected score
is at least $(t/8)\sum_{w_i>0}w_i$.
From every fully selected edge meeting more than one interval
remove a point of least score. Its score is at most $1/m$
times the sum of scores in the edge.
Writing $w^+(e)=\sum_{i\in e}\max(w_i,0)$, the expected loss
is at most
\[
          \frac{K^r}{m}\sum_e w^+(e)t^{|e|}
                =o\Big(t\sum_{w_i>0} w_i\Big).
\]
The joint bounds persist. In particular the expected score is
at least $s\sum_i w_i$, also when there are no positive scores.
The marginal vectors of laws supported on independent sets
with the given joint bounds form a compact convex set.
Separation gives a law with every marginal equal to $s$.

\end{proof}

\begin{corollary}\label{frac}
For the maximum-degree version of
Corollary~\ref{twobounds}, the largest fractional chromatic
number has order
\[
                \left(\frac{a}{\log(\mathrm e+z)}\right)^{1/(r-1)} .
\]
\end{corollary}
\begin{proof}
A law with all marginals $t$ yields a fractional coloring of
total weight $1/t$ by dividing the probabilities by $t$.
For large $z$ take $L=z$ and the same constant target $t$
as in Corollary~\ref{twobounds}. The maximum degree is at
most $a$ and gives weighted singleton degrees at most
$a t^{r-1}$. The pair and site bounds there give the other
hypotheses of Theorem~\ref{prescribed} after decreasing
the constant in $t$. For bounded $z$ choose every site
independently with probability $t=(2a)^{-1/(r-1)}$
and discard all points in fully selected edges. Each
marginal is at least $t/2$ by the conditional union bound,
so scaling by $2/t$ gives a fractional coloring.
For sharpness use the examples in Corollary~\ref{twobounds}
and the lower bound $n/\alpha(H)$ on the fractional
chromatic number.
\end{proof}

\subsection{Independent sets of fixed size}\label{fixedsec}

We now prescribe the cardinality as well as the marginals.
For the tiling problem it matters that the sample also has
a small probability of containing any prescribed set.

\begin{theorem}\label{exactlocal}
Fix $r\ge3$ and $a,\xi>0$. Let $L$ be sufficiently large
and let $L^a\le q\le n$ with $q$ integral. Write $p_0=q/n$.
Suppose $H$ has edge sizes between three and $r$, and
\[
 p_0\le L^{-a},\qquad D_{H,p_0}(i)\le c\log L,\qquad
 D_{H,p_0}(\{i,j\})\le L^{-a}\quad(i\ne j),
\]
where $c=c(r,a,\xi)>0$ is sufficiently small.
There is a random independent $q$-set $I$ with
\[
 \PP(i\in I)=p_0\quad\text{for every }i,\qquad
 \PP(J\subseteq I)\le (L^\xi p_0)^{|J|}\quad\text{for every }J.
\]
\end{theorem}

\begin{proof}
For each real vector $f$ of sum zero we will give a law
on independent $q$-sets satisfying the joint upper bounds and
$\EE f(I)\ge0$, where $f(I)=\sum_{i\in I} f_i$.
Separation then gives the result. Indeed these laws, with the
score constraint omitted, form a compact convex set, and a
functional separating their marginals from the uniform vector
can be centered since all the sums are $q$.

Put $t=1024p_0$ and use the parameters of the constant-target
proof of Theorem~\ref{prescribed} with $R=L^\theta$, $p=1/R$,
$K=R^\kappa$, $M=\lfloor K^{3(r+1)}\rfloor$.
Take $\theta>0$ sufficiently small in terms of $r,a,\xi$, with
$\theta<\min(a,\xi)/10$,
$\theta(3(r+1)\kappa+4\sigma)<a$ and $3\theta\kappa<\xi$.
Then take $c$ sufficiently small. All small-order estimates
here are as $L\to\infty$, uniformly for $q\ge L^a$. Multiplying $p_0$ by $1024$ costs at most $1024^r$
in each degree. The bound at pairs is then at most
$1024^rL^{-a}\le L^{-a/2}$, as required by the preparation
step. In particular the constant-target argument alone gives,
on any induced subgraph, a random independent set with
marginals $t/16$ and joint
probabilities at most $(Kt)^{|J|}$ as in that proof.

\paragraph{Controlling a size and a weighted sum together.}
For $W\subseteq V$ give each point of $W$ an integer weight
$1\le h_i\le M$, with $h(W)\le17n$. We will make an independent
selection $X\subseteq W$ from the proposed sites with
\begin{equation}\label{bothsums}
 \EE\left[\big||X|-t|W|\big|+
 \left|\sum_{i\in X}(h_i-1)-t\sum_{i\in W}(h_i-1)\right|
       \right]\le nt/8 .
\end{equation}
We give the additional detail needed in the proof of~\eqref{weightedlocal}.
For a prepared sample with ground set $U$, let
$A_j=\{i\in U:h_i=j\}$ and $P=p|U|$. In forming the list in
that proof, allow the test on each $A_j$ to be replaced independently
by the constant $4\log K$ or zero. Since $4\log K\le A'$ for large $R$, this keeps the coordinate
bound and closure under replacement on all upper level sets.
It adds at most $M\log 3$ to the logarithm of the list size.
Since $\eta=R^{-\sigma}$ and $3(r+1)\kappa<\sigma$,
the increase in $L_0$ is $o(R^{2\sigma})$.
For $P\ge R^{4\sigma}$ the same entropy bound
$L_0\le P R^{-2\sigma}$ therefore holds for large $R$.

Write $s_j=|X\cap A_j|-p|A_j|$. On each upper level set
one can test all the parts there with $s_j>0$ simultaneously.
Summing the resulting average-score bounds gives
\[
 \Lambda\ge 4\log K\,\EE\sum_j j(s_j)_+-M L_0.
\]
Before dropping the average score in the insertion argument one has
\[
  -\log K\,\EE\sum_j j s_j+\tfrac{19}{20}\Lambda
    \le C_r\sum_{e\in\HH}h(e)p^{|e|}+o(P).
\]
Since $-s+(19/20)4s_+\ge |s|$, this bounds
$\log K\,\EE\sum_j j|s_j|$ by the same right hand side, up to
$o(P)$. For $P<R^{4\sigma}$ simply take the empty set, with
discrepancy at most $M R^{4\sigma}=o(nt)$.

The discrepancy controls both totals in~\eqref{bothsums}
relative to the sample, since $1+(j-1)=j$.
Before the deletions, for $g_i=1$ or $g_i=h_i-1$ the sum
$p\sum_{i\text{ proposed}}g_i$ has mean $t\sum_{i\in W}g_i$
and variance at most $pM^2nt=o(nt)$. Its expected absolute
deviation is $o(nt)$. The deletions cost $o(nt)$ even with
weights $M$, as in the proof of Theorem~\ref{prescribed}.
Finally, the expected weighted edge sum is at most
$t\sum_{i\in W}h_i D_{H,t}(i)\le17\cdot1024^r c\,nt\log L$,
and $\log K=\theta\kappa\log L$.
Together these estimates give expected discrepancy at most
$nt/8$ for $c$ sufficiently small. We may therefore
take in each prepared sample a deterministic minimizer of the
discrepancy, whose cost is at most the conditional mean.
With probability at least $1/2$ over the original proposals
that choice has discrepancy at most $nt/4$. Condition on
this event. For $J\ne\varnothing$ the joint bound is then
$2(Rt)^{|J|}$, since we use only proposed sites. The empty
set has inclusion probability one.

\paragraph{The score test.}
When $f=0$, use this construction with unit weights on $V$
and take any $q$ selected points. Otherwise normalize
$\sum f_i^+=\sum f_i^-=n$ and put
\[
 W=\{i:f_i\ge-4\},\qquad T=\{i:f_i>M/32\}.
\]
We have $|W|\ge3n/4$ and $|T|\le32n/M$.

If $f(T)\le n/4$, use
$h_i=1+\lfloor16\min(f_i^+,M/32)\rfloor$ on $W$.
Here $1+M/2\le M$ for large $L$, and $h(W)\le |W|+16n$.
The positive score outside $T$ is at least $3n/4$, so
$\sum_{i\in W}(h_i-1)\ge16(3n/4)-n=11n\ge7n$.
The conditioned selection $X$ has $|X|\ge nt/2$ and
$\sum_{i\in X}f_i^+\ge(7-1/4)nt/16>4q$.
Take the $q$ highest scores in $X$. If fewer than $q$
scores are positive, the other points cost at most $4q$.
The resulting set has nonnegative score and the required
joint bounds since $2Rt\le L^\xi p_0$.

\paragraph{A change of measure for large scores.}
Suppose $f(T)>n/4$. A few vertices may now carry nearly
all the positive score. Conditioning on a good score alone
could destroy the joint bounds. Instead draw independent
sets $S\subseteq T$ and $Y\subseteq W\setminus T$ separately
and independently with the marginals $t/16$ and joint
bounds above. Put $s=|S|$, $y=|Y|$, $F=f(S)$, and let $Z$
count all edges in $S\cup Y$ meeting $T$. Then
\[
 \EE F\ge16q,\qquad \EE y\ge32q,\qquad \EE s=o(q).
\]
Writing $D_*=\max_i D_{H,t}(i)$, we have
\[
 \EE[FZ]\le t f(T)K^{r+1}D_*(1+t|T|)=o(q\,\EE F).
\]
For each marked $i\in T$ the terms with $i$ on the counted
edge cost at most $K^r tD_*$ before multiplication by $f_i$.
The other terms cost at most $Kt$ times $K^r|T|tD_*$.
Here $D_*=O_r(\log L)$, $K^{r+1}\log L=o(q)$ and
$K^{r+1}\log L=o(M)$.

Give each outcome weight
\[
                B=y(q+s)\ind{y\ge q}.
\]
By independence $q^2\le q(\EE y-q)\le \EE B\le2q\EE y$.
For every positive-weight outcome we can take an independent
$q$-set $I\subseteq S\cup Y$ with
\begin{equation}\label{sizebias}
           B f(I)\ \ge\ q\big[F(y-q-Z)-4B\big].
\end{equation}
Indeed if $y\le q+Z$, any $q$ points of $Y$ work.
Otherwise remove one point of $Y$ from each counted edge.
If $s\le q$, keep $S$ and fill from what remains, giving
$f(I)+4q\ge F$. If $s>q$, the $q$ highest scores in $S$
give $f(I)\ge qF/s$. Both choices give~\eqref{sizebias}.
For zero weight its right side is nonpositive. Its expectation
is positive by the displayed estimates and $\EE[Fy]=\EE F\,\EE y$.
Thus under the law reweighted by $B/\EE B$ the expected
score is positive.

It remains to check the cost of the reweighting.
Put $X=S\cup Y$. We have $B\le 2|X|^2$. For $1\le j=|J|\le q$,
\[
 \EE\big[|X|^2\ind{J\subseteq X}\big]
       \le (j+1+Ktn)^2 (Kt)^j .
\]
Expand the square and charge each of the two indices either
to a previously specified site or to a new site at cost $Kt$.
After division by $\EE B$ the joint probability is at most
$O(K^2)(Kt)^j\le (L^\xi p_0)^j$ by the choice of $\theta$.
Larger sets have probability zero. This finishes the score test.
\end{proof}

\subsection{Unequal inclusion probabilities}\label{individual}

We can remove the lower bound on $q$ and allow a different
target probability at each vertex. For a vector $\pi$ put
$\pi(S)=\prod_{i\in S}\pi_i$ and
$D_{H,\pi}(J)=\sum_{e\in H:\,J\subseteq e}\pi(e\om J)$.

\begin{theorem}\label{exactjoint}
Fix $r\ge3$ and $a,\xi>0$. For all sufficiently large $L$
let $H$ have edge sizes between three and $r$. Suppose
\[
 0\le\pi_i\le L^{-a},\qquad D_{H,\pi}(i)\le c\log L,\qquad
 D_{H,\pi}(\{i,j\})\le L^{-a}\quad(i\ne j)
\]
with $c=c(r,a,\xi)>0$ sufficiently small. There is a random
independent set $I$ with
$\PP(i\in I)=\pi_i$ and
$\PP(J\subseteq I)\le L^{\xi|J|}\pi(J)$ for every $J$.
If $\sum_i\pi_i=q$ is integral we can insist that $|I|=q$.
\end{theorem}

\begin{proof}
It suffices to treat integer totals. For a noninteger total
$w$, add $\lceil\delta L^a\rceil$ isolated vertices sharing
the missing mass $\delta=\lceil w\rceil-w$ equally and
discard them at the end.

For $q=0$ take the empty set. For $q\ge1$, use separation
as in Theorem~\ref{exactlocal}. Given scores $f$ with
$\sum_i\pi_i f_i=0$, we seek an independent $q$-set with
the required joint bounds and nonnegative expected score.
Indeed, the laws with this support and these joint bounds form
a compact convex set, nonempty by the case $f=0$ below.
If their marginal vectors could be strictly separated from
$\pi$ by a vector $g$, subtracting $(\sum_i\pi_i g_i)/q$
from every score would preserve the separation. The auxiliary
choices in this argument may all depend on the centered scores.
Set
\[
 \gamma=\min\{a/(2r+6),\xi/4\},\quad K=L^\gamma,\quad
 Q=\max\{2q,\lceil K\rceil\}.
\]
Let $c_0$ be the constant in Theorem~\ref{exactlocal}
with both exponents $\gamma$. Take $c=c_0/48^r$ and take
$L$ large enough for that theorem, $K\ge128$ and
$c_0\log L\ge1$. These choices are uniform in the number of
copies used below. Put $h_i=\pi_i$
if $f_i\ge0$ and $h_i=\pi_i/16$ otherwise. We have
$q/16\le\sum_i h_i\le q$.
Take $s>0$ at most $K^{-4}$ and below all positive $h_i$.
Give $i$ exactly $m_i=\lfloor3h_i/s\rfloor$ copies. Thus
$2h_i\le m_i s\le3h_i$. Write $N=\sum_i m_i$, $v=Q/(Ns)$,
$t=Q/N=vs$. Since $q/8\le Ns\le3q$, we have $v\le16K$,
and $v\le16$ when $Q=2q$.

\paragraph{Sampling without regard to repetitions.}
On these copies take all transversal lifts of the edges.
If $\pi_i=0$ there are no copies of $i$, and no edge
through $i$ can appear in the projection.
We apply Theorem~\ref{exactlocal} with $\gamma$ in both exponent
positions. We use
$K^{2r+6}\le L^a$ and $2K^3\le L^\xi$. We have $t\le1/K$, $Q\ge K$ and $m_i t\le A\pi_i$,
where $A=48$ if $Q=2q$ and $A=K^2$ otherwise.
Each weighted single or pair degree at $t$ is at most $A^r$
times the corresponding degree at $\pi$ on the original
vertices. The degree of a pair of copies of one vertex is zero.
In particular $A^r L^{-a}\le1/K$.
When $Q=2q$ the singleton bound follows by the choice of $c$.
When $Q>2q$ we have $q\le K$, and
\[
 D_{H,\pi}(i)\le\sum_{j\ne i}\pi_jD_{H,\pi}(\{i,j\})
                   \le q L^{-a}.
\]
Thus the lifted singleton degrees are at most
$K^{2r+1}L^{-a}\le1$, which suffices for large $L$.
Let $S$ be the resulting independent $Q$-set, with marginal
$t$ at each copy and joint bound $(Kt)^{|J|}$.

\paragraph{Controlling collisions at a specified copy.}
Let $Y$ be the projection of $S$ to the original vertices.
It is independent. For $J\subseteq V$ we have
\[
   \PP(J\subseteq Y)\le\prod_{i\in J} m_i Kt,\qquad
   \PP(i\in Y)\ge m_i t-(m_i Kt)^2 .
\]
The second inequality follows by inclusion--exclusion on
copies of $i$. Write $G=\{|Y|\ge q\}$. A bound on $\PP(G^c)$
alone would not control the loss of a rare high score. We claim
that for each individual copy $x$,
\[
                   \PP(x\in S,\,G^c)\le t/8 .
\]
Indeed, let $Z$ count the ordered pairs of distinct selected
copies of the same original vertex. Then $Q-|Y|\le Z$.
Let $i(x)$ be the original vertex of $x$. Separating pairs
that include $x$ gives
\[
 \EE[\ind{x\in S}Z]\le
       \sum_i m_i^2(Kt)^3+2m_{i(x)}(Kt)^2
             \le 3Qt/128 ,
\]
since $m_i tK^3\le K^5L^{-a}\le1/128$ for large $L$ and $Nt=Q$.
On $G^c$ we have $Z\ge Q/2$, proving the claim. Summing
over the copies of $i$ gives $\PP(i\in Y,G^c)\le m_i t/8$.
Consequently $p_i=\PP(i\in Y,G)$ satisfies
\[
            m_i t/2\le m_it(7/8-m_itK^2)\le p_i\le m_i t.
\]
Thus $p_i\ge v\pi_i$ if $f_i\ge0$ and $p_i\le v\pi_i$ if
$f_i<0$, so $\EE[f(Y)\ind G]\ge0$.

\paragraph{Returning to size $q$.}
Reweight each outcome by
$|Y|\ind G/\EE[|Y|\ind G]$. The denominator is
$\sum_i p_i\ge Q/2$ and $|Y|\le Q$. Now $|Y|\ge q$ almost
surely. Take the $q$ highest scores in $Y$ with fixed tie-breaking.
Their sum is at least $qf(Y)/|Y|$, so the resulting set has
nonnegative expected score. For nonempty $J$ its probability
of containing $J$ is at most
\[
       2\prod_{i\in J}m_i Kt
                 \le\prod_{i\in J}(2K^3\pi_i)
                 \le L^{\xi|J|}\pi(J).
\]
This proves the theorem.
\end{proof}

\subsection{Clique factors}\label{factorsec}

A $K_q^{(r)}$-factor is a partition of the vertices into $q$-cliques.
Let $\delta_\ell^*(r,q)$ be the infimum of the numbers $\beta$
such that for every $\eps>0$ and every sufficiently large multiple
$n$ of $q$, minimum $\ell$-degree at least
$(\beta+\eps)\binom{n-\ell}{r-\ell}$ guarantees such a factor.

\begin{corollary}\label{factororder}
For fixed $2\le\ell<r$, as $q\to\infty$,
\[
                1-\delta_\ell^*(r,q)
                       =\Theta_r\!\left(\frac{\log q}{q^{r-1}}\right).
\]
\end{corollary}

For $\ell=r-1$ this gives the order asked for by Lo and
Markstr\"om~\cite[Question~1.7]{lm}. In particular, for triples the
deficit has order $(\log q)/q^2$. Delcourt, Henderson, Lesgourgues
and Postle~\cite[Theorem~1.7]{dhlp} obtained the sufficient deficit
of order $(\log q)^{1-1/(r-1)}/q^{r-1}$. Their Lemma~1.11 already
bounds the divisibility obstruction at the scale in
Corollary~\ref{factororder} for codegree. The possible exponents
discussed after their Theorem~1.7 would give a smaller power
of $\log q$ for each fixed $2\le\ell<r$. Our result determines
the order of the deficit, leaving its leading constant open.
The counting theorem used below is proved independently in
Section~\ref{cooperative}.

\begin{proof}
Since a factor contains a clique, considering orders divisible
by $q$ gives $\delta_\ell^*(r,q)\ge\pi_\ell(K_q^{(r)})$.
Indeed, deleting fewer than $q$ vertices to reach a multiple
of $q$ changes the lower bound on normalized degrees by at most
$O_r(q/n)$ for fixed $q$.
The lower bound on the threshold therefore follows by averaging
from the codegree bound of Lo and Zhao~\cite{lz}, as in
Corollary~\ref{turan}. For sufficiency let the complement $H$
of the host satisfy
\[
    \Delta_\ell(H)\le c'\frac{\log q}{q^{r-1}}
                               \binom{n-\ell}{r-\ell}.
\]
Give every class in Theorem~\ref{balanced} the same forbidden
family $H$. Since $\binom{n-\ell}{r-\ell}\le n^{r-\ell}$,
we have $d\le c'\log q$. Taking $c'\le c_r$ meets the hypothesis
of the theorem for all sufficiently large $q$. The positive
count gives a permutation and hence a factor.
\end{proof}

For a general approach to tiling via fractional and integral
conditions see Lang~\cite{lang}.

\section{Equal parts with different constraints}\label{cooperative}

Theorem~\ref{balanced} concerns a partition in which all edges of
one clique must lie in its prescribed host. We begin with
a permutation estimate, then show how to reduce the order of
the problem without losing the logarithm in the degree budget.

\subsection{Permutation estimates}\label{permest}
We use the following form of the local lemma for a uniform
permutation~\cite{lu}. For events specifying injections join
any two sharing a position or a value. The probability of
any such event conditional on avoiding a collection of
nonneighbors is at most its original probability. Indeed,
force the specified injection by successive swaps, keeping
the distribution uniform subject to the prescriptions already
made. Each step has equal preimage counts and destroys no
occurring nonneighbor, since the prescribed positions and
values are disjoint from that nonneighbor.

Write $p_E$ for the event probabilities. If for each event
the sum of the probabilities over its neighbors and itself
is at most $1/8$, the local lemma with parameters $2p_E$
gives avoidance probability at least
$\exp(-4\sum_E p_E)$. Indeed, the product of $1-2p_F$
over the neighbors is at least $3/4$, and
$\log(1-2p_E)\ge-4p_E$. We also use its conditional estimate.
If $A$ specifies another injection, its conditional probability
given avoidance of all the events is at most
\begin{equation}\label{conditioned}
      \PP(A)\prod_{E\sim A}(1-2p_E)^{-1}.
\end{equation}
Indeed first condition on avoiding the nonneighbors of $A$
and pay for the remaining restrictions in the denominator.
Each successive conditional event probability is at most
$2p_E$ by the usual local lemma induction.

\subsection{Localizing the constraints}

We use a partition into pools, each a union of whole classes.
The following estimate will allow the number of classes to
be arbitrarily large.

\begin{lemma}\label{pooled}
Let $d=Dq^{r-1}/n^{r-2}\ge d_0>0$ where $r,d_0$ are fixed,
and suppose each $H_i$ has maximum pair degree at most $D$.
Choose disjoint pools of positions of sizes
$q^{10r}\le N\le N_+=2q^{10r}$, with at most $N$ families
designated at each pool. For sufficiently large $q$, in at least
an $\exp(-4n(N_++1)^2 2^{-q})$ fraction of permutations every
designated family on the points assigned to its pool has
maximum pair degree at most $4D(N/n)^{r-2}$.
\end{lemma}

\begin{proof}
Consider one pool and one designated family. Even if the
value at a specified position of that pool is prescribed, the
probability of failure is at most $(N+1)^2 2^{-q}$.
Indeed fix two root positions, condition also on their values,
and expand the $q$th moment of the number of edges of that
family through the root within the pool. The remaining points
form a uniform sample without replacement. Given a list of
required points, the conditional cost of requiring $j$ more
is at most $(N/n)^j$. At one step of the expansion at most
$3+rq$ points are already specified. Edges off the root with
all other points new contribute at most $D(N/n)^{r-2}$.
For edges with an old point off the root, mark one such point
and pay for the remaining $r-3$ positions as old or new.
Their contribution is at most
\[
       (3+rq)(3+rq+N)^{r-3}=o\big(D(N/n)^{r-2}\big),
\]
since $D(N/n)^{r-2}\ge d_0N^{r-2}/q^{r-1}$.
Thus each step costs at most twice the first bound.
Apply Markov's inequality and sum over root pairs.

Use one bad event for each injection of a whole pool that
violates some designated bound. Summing
over the families, the probability sum through a given
position is at most $N_+(N_++1)^2 2^{-q}$.
For a given value, condition on its position to obtain
the same bound. Each event uses at most $N_+$ positions and
as many values, so the neighborhood sum is at most
$2N_+^2(N_++1)^2 2^{-q}<1/8$ for large $q$. The total
probability sum is at most $n(N_++1)^2 2^{-q}$ by summing
over the designated families. This gives the claimed fraction.
Permutations within the pools preserve all these degree bounds.
\end{proof}

\begin{proof}[Proof of Theorem~\ref{balanced}]
First pass from the $\ell$-degree bound $D$ to the pair
bound $n^{\ell-2}D$ by counting extensions. This leaves
$d$ unchanged. For the lower bound use $\ell=2$ and denote
the resulting pair budget again by $D$.

For $d\le d_0$ with $d_0>0$ sufficiently small, forbid every
injection of $r$ positions of $P_i$ onto an edge of $H_i$.
The sum of probabilities through one position is
$O_r(q^{r-1}n^2D/n^r)=O_r(d)$.
Through one value it is $O_r(kq^r nD/n^r)=O_r(d)$.
This proves the bound in this case.

\paragraph{Reduction to polynomial size.}
If all $H_i$ are empty every permutation works. Otherwise
$1\le D\le c_r(\log q)n^{r-2}/q^{r-1}$, so $n\ge q^{1+1/(2r)}$
for large $q$. We may assume $d\ge d_0$. If $n>2q^{10r}$,
distribute the $k$ whole classes among $\lfloor n/q^{10r}\rfloor$
pools with class counts differing by at most one. Each pool
then has $N$ positions with $q^{10r}\le N\le 2q^{10r}$.
Designate in each pool the families for its classes.
Apply Lemma~\ref{pooled} and retain the upper bound
$4D(N/n)^{r-2}$ for a pool of order $N$, giving local
parameter $4d$ even when the realized degrees are much
smaller. For a single pool use the original budget.

Conditional on the sets assigned, the
orders within pools are independent. Hence we can work with a
single pool, renaming its parameters $n,k,D,d$, with
$q^{1+1/(2r)}\le n\le 2q^{10r}$. Multiplying the original
budget by a rank-dependent constant is harmless by first
reducing $c$. The $O(n)$ loss is absorbed since $d\ge d_0$.

\paragraph{Preparing pairs of classes.}
Put $\beta=1/(1000r^3)$, $\xi=\beta/(100r)$,
$m=\lfloor k/4\rfloor$ and $s=\lfloor q^{1-\beta}\rfloor$.
Pair the first $2m$ classes. From each pair set aside
$s$ positions of the second class, leaving $2q-s$ positions.
There are $m s$ set-aside positions in all.
The plan is to fill the $m$ pairs first, taking one independent
$(2q-s)$-set in the union of the two forbidden families,
then to fill each single class with an independent $q$-set.
For the paired steps use the stronger family $F_i$ obtained
by compressing this union down to size three at $p=q/n$
as in Section~\ref{cleanbase}. We have
\[
 D_{F_i,p}(x)\le 2d,\qquad
 D_{F_i,p}(J)\le 2d/q\quad (|J|=2),\qquad
 D_{F_i,p}(J)\le 1\quad (|J|\ge3).
\]

We shall need the following condition on the set $A$ chosen
at a paired step. For all $1\le j'<l\le r$ and all $S$ with $1\le |S|\le j'$, require
\begin{equation}\label{classready}
 p^{j'-|S|}\sum_{\substack{e\in F_i,\ |e|=l\\ S\subseteq e}}
        \binom{|(e\setminus S)\cap A|}{l-j'}
                \le q^{\beta/4}.
\end{equation}
These inequalities concern all original points, including those
that will be assigned last.

\paragraph{Tracking the unused vertices.}
Write $W$ for the unused set, $w=|W|$,
and $b$ for the size of the next selection.
For each single class $j$ and each point $x$ track
\[
 f_{jx}(W)= (q/w)^{r-1}
   |\{e\in H_j:x\in e,\ e\setminus\{x\}\subseteq W\}|.
\]
The values start at most $d$. Stop if any exceeds $2d$.
At a paired step $w\ge n/2$, and at all steps
$w\ge ms\ge n q^{-\beta}/12$ for large $q$.
Consequently at rate $p'=b/w$, weighted singleton degrees
in the required induced family are $O_r(d)$, by compression
for paired steps and by the stopping condition for singles.
Weighted pair degrees are at most
$O_r(d q^{-1+(r-2)\beta})$ and $p'=O(q^{\beta-1/(2r)})$.

Use Theorem~\ref{exactlocal} with $a=1/(8r)$, the above
$\xi$ and $L=\exp(C_0d)$. If its constants are $c_*,L_*$,
choose $C_0$ with $C_0d_0\ge\log L_*$ and $c_*C_0$ at least
the constant in the singleton bound. Take the original
$c_r\le1/(4C_0)$, accounting for the localization loss.
Then $L\le q$, and both $p'$ and the weighted pair degrees
are at most $q^{-a}\le L^{-a}$ for large $q$.
At each step the random $b$-set $A\subseteq W$ thus has
all marginals $p'$ and
$\PP(J\subseteq A)\le(K p')^{|J|}$ where
$K=L^\xi\le q^\xi$. The family and law may depend on all
earlier choices.

For a paired step the probability of failing~\eqref{classready}
is smaller than any fixed inverse polynomial in $q$.
To see this, expand a fixed moment of order $u$ of the left side.
Each term uses $l-j'$ required points off $S$ from one edge.
In adding one factor of the moment, let $I$ be the intersection
of its edge with $S$ and the earlier required points together.
There are boundedly many choices for $I$ and the roles of the
points. At least $l-|I|-(j'-|S|)$ required points are new.
The power of $p$ outside the sum and those paid on the new
points therefore give at least $l-|I|$ powers in all.
Using $p'\le4p$, the joint bound and the weighted degrees at
$I\supseteq S$ bound this step by $O_{r,u}(K^r(1+d))$.
This gives moment at most $O_{r,u}(K^r(1+d))^u$.
Apply Markov's inequality with $u$ sufficiently large and
sum over the polynomially many choices.

For one tracked quantity $f$ write $\Delta f=f(W\setminus A)-f(W)$.
At most $bD$ contributing edges are lost, by the pair bound.
Changing the normalizing factor as well gives
\[
     |\Delta f|\le O_r(d q^{r\beta}q/n).
\]
For the conditional drift, put $z=b/w$. An $(r-1)$-set
survives with probability at most
$1-(r-1)z+\binom{r-1}2(Kz)^2$ by the first two terms of
inclusion--exclusion after the constant. The exact marginals
give the linear term here. The normalizing factor
increases by $(1-z)^{1-r}$. It follows that
\[
        \EE[\Delta f\mid W,\text{past}]\le O_r(d K^2 z^2).
\]
Stop the process on failure, keeping tracked values constant.
The total upper bound on the drift and the sum of squared
bounds on the changes are both $O_r(q^{-1/(4r)})$, since
there are at most $n/q$ steps and $n\ge q^{1+1/(2r)}$.
By bounded differences the probability of an upward deviation
of size $d$ is smaller than any fixed inverse polynomial.
Summing over all steps and at most $n^2$ tests, and including
the preparation failures, gives probability at least $1/2$
of completing all steps successfully.

\paragraph{Filling the remaining positions.}
Write $U$ for the $ms$ unused points.
Assign them by a uniform permutation to the remaining positions,
in $m$ groups of $s$. First forbid all injections placing
any edge of $F_i[U]$ entirely in the positions of group $i$.
At rate $s/|U|=1/m=O(p)$ the weighted degree at a point in
$F_i[U]$ is $O_r(|U|d/n)=O_r(q^{-\beta}d)$,
by summing over a second point and using the pair bound.
Consequently the sum of the forbidden probabilities through any
point or position is $O_r(q^{-\beta}d)$. For a point, sum the
weighted degrees times $1/m$ over $m$ groups. For a position,
sum over the edges in its group with that position marked,
or average over the $s$ positions. The local lemma allows all
these events to be avoided.

Condition on avoidance. By~\eqref{conditioned} the probability
that any $t\le ru$ specified points all go to a given group is
at most $(2/m)^t$, for fixed $u$ and large $q$.
Indeed, sum the bound over the $(s)_t$ injections into
that group. This gives at most
$(s)_t/(ms)_t$ times $\exp(O_r(t q^{-\beta}d))$, with
falling factorials.
Consider a paired selection $A_i$. For each edge of $F_i$
in $A_i\cup U$ meeting both sides let its requirement be its
portion in $U$. Let $Z_i$ count those whose entire requirement
is assigned to $i$. For every nonempty $S\subseteq U$ the sum
over requirements $P$ containing $S$, with multiplicities,
of $(2/m)^{|P|-|S|}$ is $O_r(q^{\beta/4})$ by~\eqref{classready}.
Indeed group by $l=|e|$ and $j'=|P|$ and count completions
of $P$ in $A_i$. With no root the sum is
$O_r(s q^{\beta/4})$, by first marking one point of $P$.
Expanding a fixed $u$th moment gives
\[
                      \EE Z_i^u \le O_{r,u}(s q^{\beta/4})^u .
\]
At each step pay the unrooted sum for requirements disjoint
from the preceding union, or choose a nonempty intersection in
at most $2^{ru}$ ways and pay the rooted sum for fresh points.
Taking $u$ large gives $Z_i\le q^{1-\beta/2}$ simultaneously
for all groups with positive probability.

From every such mixed edge choose one old point in $A_i$.
Exchange the chosen old points in the second class with distinct
unchosen ones in the first. If $c_1,c_2$ points are marked
in the two classes, then $c_1+c_2\le Z_i<q$, so there are
enough unmarked points. The first class lies in $A_i$.
The second avoids every mixed edge since each such edge has
a marked point in the first class. The mixed edges were counted
using all of $A_i$, including the points moved in the exchange.
The avoidance and the independence of $A_i$ handle the two
unmixed cases. Independence in $F_i$ implies independence in
both original families by Section~\ref{cleanbase}.

\paragraph{Counting.}
Order each main selection uniformly within its assigned positions.
Each particular ordered outcome at a step has conditional
probability at most $(Kb/w)^b/b!\le(\mathrm e K/w)^b$.
Since $w^b\ge w!/(w-b)!$, the product over the steps
is at most $(\mathrm e K)^n(ms)!/n!$.
After fixing the final assignments and exchanges by any rule,
a single final permutation can arise from at most
$n^{O(ms+m q^{1-\beta/2})}=\exp(o(n))$ successful records.
Indeed only this many positions could have changed, and the
pool order is polynomial in $q$. Since $\log K=O_r(d)$,
$d\ge d_0$ and $\log((ms)!)=o(n)$, the lower bound follows.

For the upper bound take a common forbidden family from
the distribution in Lemma~\ref{random} with the original
$\ell$ and $D$. For each permutation the list of $r$-sets
within the classes has $k\binom qr=\Theta_r(nq^{r-1})$
distinct members for $q\ge2r$. By~\eqref{avoidlist} its
probability of being missed is at most
$\exp(-\Omega_r(nq^{r-1}D/n^{r-\ell}))=\exp(-\Omega_r(nd))$.
Averaging over permutations gives the desired example.
Take $c_r$ small enough for both assertions.
\end{proof}

\section*{Verification}
The supplement contains Lean proofs for the numbered results,
including the lemmas. The guide links each statement to its
formal counterparts and explains the normalizations. Some formal
proofs take a different route. For Theorem~\ref{stsgap} there is
also an independent integer check of the certificates and a
second Lean proof of strict separation using the geometry of the
two triple systems.

\paragraph{AI assistance.}
Generative AI tools assisted with proof exploration, verification code, and editing.
The author is responsible for the paper’s entire content.


\begin{thebibliography}{99}\small\raggedright\setlength{\itemsep}{1.3pt}
\bibitem{akpss} M. Ajtai, J. Koml\'os, J. Pintz, J. Spencer
and E. Szemer\'edi, \href{https://doi.org/10.1016/0097-3165(82)90049-8}{Extremal uncrowded hypergraphs},
J. Combin. Theory Ser. A \textbf{32} (1982), 321--335.
\bibitem{akext} M. Bamiloshin, O. Farr\`as and C. Padr\'o,
\href{https://doi.org/10.1016/j.dam.2025.06.028}{A note on extension properties
and representations of matroids}, Discrete Appl. Math. \textbf{376}
(2025), 270--280.
\bibitem{basu} A. Basu, A. Dhawan, L. Li, B. Liu, E. Luo, A. Methuku
and M.-Q. Vo, \href{https://arxiv.org/abs/2612.22631}{On random independent
sets and colorings of triangle-free hypergraphs}, arXiv:2612.22631.
\bibitem{blm} T. Bohman, X. Liu and D. Mubayi,
\href{https://arxiv.org/abs/2101.04258}{Independent sets in hypergraphs
omitting an intersection}, Random Structures Algorithms
\textbf{61} (2022), 493--519.
\bibitem{bg} J. Bri\"et and S. Gopi,
\href{https://arxiv.org/abs/1711.05624}{Gaussian width bounds with applications
to arithmetic progressions in random settings}, arXiv:1711.05624.
\bibitem{cameron} P. J. Cameron,
\href{https://maths.qmul.ac.uk/~lsoicher/designtheory.org/library/encyc/topics/pap.pdf}{Projective and affine planes},
The Encyclopaedia of Design Theory, Sections 3--4.
\bibitem{cd} S. Chatterjee and A. Dembo,
\href{https://arxiv.org/abs/1401.3495}{Nonlinear large deviations}, arXiv:1401.3495.
\bibitem{cm} J. Cooper and D. Mubayi,
\href{https://arxiv.org/abs/1404.2895}{Coloring sparse hypergraphs},
arXiv:1404.2895.
\bibitem{djpr} E. Davies, M. Jenssen, W. Perkins and B. Roberts,
\href{https://arxiv.org/abs/1606.01043}{On the average size of independent
sets in triangle-free graphs}, arXiv:1606.01043.
\bibitem{dhlp} M. Delcourt, C. Henderson, T. Lesgourgues and L. Postle,
\href{https://arxiv.org/abs/2611.26513}{Hypergraph Hajnal--Szemer\'edi},
arXiv:2611.26513.
\bibitem{nonfano} R. Dougherty, C. Freiling and K. Zeger,
\href{https://arxiv.org/abs/1311.4601}{Achievable rate regions for network coding}, arXiv:1311.4601.
\bibitem{dlr} R. A. Duke, H. Lefmann and V. R\"odl,
\href{https://doi.org/10.1002/rsa.3240060208}{On uncrowded hypergraphs},
Random Structures Algorithms \textbf{6} (1995), 209--212.
\bibitem{edmonds} J. Edmonds,
\href{https://doi.org/10.6028/jres.069B.004}{Minimum partition of a matroid
into independent subsets}, J. Res. Nat. Bur. Standards Sect. B
\textbf{69B} (1965), 67--72.
\bibitem{eldan} R. Eldan,
\href{https://arxiv.org/abs/1612.04346}{Gaussian-width gradient complexity,
reverse log-Sobolev inequalities and nonlinear large deviations}, arXiv:1612.04346.
\bibitem{eg} R. Eldan and R. Gross,
\href{https://arxiv.org/abs/1708.05859}{Decomposition of mean-field Gibbs
distributions into product measures}, arXiv:1708.05859.
\bibitem{filmus} Y. Filmus and E. Mossel,
\href{https://arxiv.org/abs/1507.02713}{Harmonicity and invariance on slices
of the Boolean cube}, arXiv:1507.02713.
\bibitem{ff} P. Frankl and Z. F\"uredi,
\href{https://doi.org/10.1016/0097-3165(85)90035-4}{Forbidding just one intersection}, J. Combin. Theory Ser. A
\textbf{39} (1985), 160--176.
\bibitem{fk} P. Frankl and G. O. H. Katona,
\href{https://real.mtak.hu/21102/}{If the intersection of any $r$ sets
has a size $\ne r-1$}, Studia Sci. Math. Hungar. \textbf{14} (1979), 47--49.
\bibitem{fot} P. Frankl, K. Ota and N. Tokushige,
\href{https://doi.org/10.1006/jcta.1996.0061}{Exponents of uniform $L$-systems},
J. Combin. Theory Ser. A \textbf{75} (1996), 23--43.
\bibitem{fur} Z. F\"uredi,
\href{https://doi.org/10.1016/0012-365X(83)90081-X}{On finite set-systems
whose every intersection is a kernel of a star}, Discrete Math.
\textbf{47} (1983), 129--132.
\bibitem{gs} R. L. Graham and N. J. A. Sloane,
\href{https://doi.org/10.1109/TIT.1980.1056141}{Lower bounds for constant
weight codes}, IEEE Trans. Inform. Theory \textbf{26} (1980), 37--43.
\bibitem{jjsw} B. Janzer, Z. Jin, B. Sudakov and K. Wu,
\href{https://arxiv.org/abs/2504.15264}{Sunflowers and Ramsey
problems for restricted intersections}, Combinatorica
\textbf{46} (2026), article 29.
\bibitem{kellynw} L. M. Kelly and S. Nwankpa,
\href{https://doi.org/10.1016/0097-3165(73)90014-9}{Affine embeddings of
Sylvester--Gallai designs}, J. Combin. Theory Ser. A
\textbf{14} (1973), 422--438.
\bibitem{kmv} A. Kostochka, D. Mubayi and J. Verstra\"ete,
\href{https://doi.org/10.1002/rsa.20453}{On independent sets in hypergraphs},
Random Structures Algorithms \textbf{44} (2014), 224--239.
\bibitem{kup} A. Kupavskii,
\href{https://arxiv.org/abs/2508.20132}{Delta-system method: a survey},
arXiv:2508.20132.
\bibitem{kt} A. Kupavskii and N. Terekhov,
\href{https://arxiv.org/abs/2610.27892}{Almost entropic matroids and
$(k,L)$-systems}, arXiv:2610.27892.
\bibitem{lang} R. Lang,
\href{https://arxiv.org/abs/2308.12281}{Tiling dense hypergraphs},
arXiv:2308.12281.
\bibitem{limbos} M. Limbos,
\href{https://doi.org/10.1016/S0167-5060(08)70179-1}{Projective embeddings
of small Steiner triple systems}, Ann. Discrete Math.
\textbf{7} (1980), 151--173.
\bibitem{lm} A. Lo and K. Markstr\"om,
\href{https://arxiv.org/abs/1105.3411}{$F$-factors in hypergraphs
via absorption}, arXiv:1105.3411.
\bibitem{lmdeg} A. Lo and K. Markstr\"om,
\href{https://doi.org/10.1137/120895974}{$\ell$-degree Tur\'an density},
SIAM J. Discrete Math. \textbf{28} (2014), 1214--1225.
\bibitem{lz} A. Lo and Y. Zhao,
\href{https://arxiv.org/abs/1801.01393}{Codegree Tur\'an
density of complete $r$-uniform hypergraphs}, SIAM J.
Discrete Math. \textbf{32} (2018), 1154--1158.
\bibitem{lu} L. Lu and L. A. Sz\'ekely,
\href{https://doi.org/10.37236/981}{Using Lov\'asz Local Lemma
in the space of random injections}, Electron. J. Combin.
\textbf{14} (2007), R63.
\bibitem{matus} F. Mat\'u\v{s},
\href{https://doi.org/10.1109/TIT.2006.887090}{Two constructions
on limits of entropy functions}, IEEE Trans. Inform. Theory
\textbf{53} (2007), 320--330.
\bibitem{matuscs} F. Mat\'u\v{s} and L. Csirmaz,
\href{https://arxiv.org/abs/1310.5957}{Entropy region and
convolution}, arXiv:1310.5957.
\bibitem{mzdeg} D. Mubayi and Y. Zhao,
\href{https://doi.org/10.1016/j.jcta.2006.11.006}{Co-degree density of hypergraphs},
J. Combin. Theory Ser. A \textbf{114} (2007), 1118--1132.
\bibitem{oxley} J. Oxley,
\href{https://doi.org/10.1093/acprof:oso/9780198566946.001.0001}{Matroid Theory},
second ed., Oxford University Press, 2011.
\bibitem{osw} J. Oxley, C. Semple and G. Whittle,
\href{https://doi.org/10.37236/5373}{Determining a binary matroid from its small circuits},
Electron. J. Combin. \textbf{23} (2016), P1.26.
\bibitem{stslist} M. Pavone,
\href{https://doi.org/10.26493/2590-9770.1564.2b8}{A visual representation of
the Steiner triple systems of order 13}, Art Discrete Appl. Math.
\textbf{6} (2023), no. 3, paper P3.04.
\bibitem{rsz} V. R\"odl, M. Sales and Y. Zhao,
\href{https://arxiv.org/abs/2205.02877}{Independence number of
hypergraphs under degree conditions}, Random Structures Algorithms
\textbf{63} (2023), 821--863.
\bibitem{rs} V. R\"odl and E. \v{S}inajov\'a,
\href{https://doi.org/10.1002/rsa.3240050117}{Note on independent
sets in Steiner systems}, Random Structures Algorithms
\textbf{5} (1994), 183--190.
\bibitem{st} T. Shimizu and N. Tokushige,
\href{https://arxiv.org/abs/2611.20554}{$L$-systems on the large Witt design},
arXiv:2611.20554.
\bibitem{tl} F. Tian and Z.-L. Liu,
\href{https://doi.org/10.1007/s00373-018-1911-y}{Bounding the independence number
in some $(n,k,\ell,\lambda)$-hypergraphs}, Graphs Combin.
\textbf{34} (2018), 845--861.
\bibitem{tok} N. Tokushige,
\href{https://arxiv.org/abs/2612.15013}{Counterexamples to F\"uredi's exponent
conjecture}, arXiv:2612.15013.
\bibitem{wp} P. Wu and Q. Peng,
\href{https://doi.org/10.5281/zenodo.25118041}{Optimal-order equitable weak
coloring, balanced property B thresholds, and Steiner obstructions for
uniform hypergraphs}, preprint, December 12, 2026.
\bibitem{wpl} P. Wu and Q. Peng,
\href{https://doi.org/10.5281/zenodo.25121886}{Optimal-order equitable weak
coloring of uniform hypergraphs with lists and correspondences},
preprint, December 12, 2026.
\bibitem{yashfe} G. Yashfe,
\href{https://arxiv.org/abs/2509.06302}{On the recognition problem for limits
of entropy functions}, arXiv:2509.06302.
\end{thebibliography}
\end{document}